\documentclass[a4paper,12pt]{article}  
       
\usepackage{amsmath,amsfonts,amsthm,amssymb}
\usepackage[utf8]{inputenc}
\usepackage[T1]{fontenc}
\usepackage{graphicx}
\usepackage[hidelinks]{hyperref}
\hypersetup{breaklinks=true}
\usepackage{setspace}

\usepackage[style=numeric,sorting=nyt,doi=true,maxnames=99,minnames=99,url=false,citestyle=numeric-comp,isbn=true,eprint=true,backend=biber]{biblatex}
\usepackage{adjustbox}
\usepackage{txfonts}
\usepackage{geometry}
\usepackage{caption}
\usepackage{booktabs}
\usepackage{array}

\newtheorem{theorem}{Theorem}[section]
\newtheorem{proposition}[theorem]{Proposition}
\newtheorem{corollary}[theorem]{Corollary}
\newtheorem{lemma}[theorem]{Lemma}
\newtheorem{remark}[theorem]{Remark}

\newcommand{\Surfarea}[1]{\frac{2\pi^{#1/2}}{\Gamma(#1/2)}}

\title{Probabilistic Geometric Degeneracies in Sampled Data}

\author{Netzer Moriya}
\date{}
                
\begin{document}
\maketitle
                
\noindent
siOnet - Applied Modeling Research, Edison, NJ, USA\\
Corresponding author: \texttt{netzer@si-o-net.com}

\begin{abstract}
Geometric degeneracies, such as near-collinear, coplanar, or nearly spherical
point configurations, can destabilize geometric algorithms. Under ideal
continuous sampling they are rare, but acquired data are shaped by scene
structure, measurement noise, and discretization. We develop a
probabilistic framework showing that the sampling law can change both the
frequency and the asymptotic regime of geometric degeneracies.
For continuous sampling, we prove an unconditional Poisson limit, with total
variation rate $O(1/N)$, for near-collinear triples in the plane under the
absolute strip-width predicate, and establish a general Chen--Stein criterion
for minimal affine degeneracies together with a necessary dimensional
condition for its overlap condition. Under sampling with a structured component,
degeneracy counts exceed the continuous baseline by large factors; with
bounded measurement noise, amplification is governed by the noise level
rather than the detection tolerance. Under lattice quantization, exact
collinear and coplanar configurations, which have probability zero before
discretization, occur at polynomial rates. We determine sharp expected
counts for collinear triples in two and three dimensions, establish a
lower bound for coplanar quadruples, and establish the single-event scaling
and a structured-sampling comparison for near-spherical degeneracies.
On an airborne LiDAR point cloud, the amplification follows the predicted
dependence on the noise level, and the noisy structured model reproduces the
observed near-coplanarity probabilities once points are separated beyond the
correlation length of the surface relief.
Within explicit sampling models, data acquisition emerges as a
quantitative determinant of degeneracy rates.
\end{abstract}

\section{Introduction}
\label{Introduction}

Geometric degeneracies are a persistent source of instability in geometric computation. 
Near-collinear, coplanar, or nearly co-spherical point configurations can compromise predicates and optimization 
steps that underlie tasks such as smallest enclosing sphere computation, convex-hull construction, and 
triangulation~\cite{badoiu2003coresets,de_Berg2008,blelloch2020randomized,Shewchuk1997}. In the classical continuous 
setting, however, exact affine degeneracies are generic probability-zero events, and approximate degeneracies become 
rare as the tolerance shrinks~\cite{Solomon1978GeometricProbability}. 
This contrast between geometric worst cases and probabilistic rarity motivates a law-dependent viewpoint: degeneracy 
is not determined by geometry alone, but also by the mechanism that generates the data.
That distinction matters in modern sensing pipelines. LiDAR, photogrammetry, and Unoccupied Aerial System (UAS) 
acquisition do not produce ideal continuous samples: they are affected by quantization, discretization, noise, 
and scene regularity. In structured environments, planar facades, corridors, edges, and repeated surfaces can create 
point sets with many nearly affine or nearly spherical subconfigurations. UAS-LiDAR surveys of nearly planar natural
surfaces such as beaches provide an example of such regularity~\cite{gomez2024uas}; degenerate scene geometry is known
to make SLAM and LiDAR-inertial pipelines ill-conditioned~\cite{Zheng2023,Lee2025GenZICP}, and it is the subject of
recent systematic studies and benchmarks of degeneracy-aware registration and localization~\cite{Tuna2025,Chen2026,Wu2025}.
Learning-based registration methods
likewise exploit local geometric descriptors such as planarity and omnivariance precisely because geometric regularity 
strongly influences downstream robustness~\cite{Slimani2024LoGDesc}. In other words, the same geometric regularity that 
is beneficial for perception and reconstruction can also create ill-conditioned local configurations for downstream 
geometric inference.

The literature surrounding degeneracy is broad but fragmented. In computational geometry, degeneracy has been studied 
mainly through robust predicates, symbolic perturbation, exact computation, and implementation-level 
safeguards~\cite{BurnikelMehlhornSchirra1994,Edelsbrunner1990,YapSharma2008Robust,LiPionYap2005}.
In numerical analysis, the probability that a randomly perturbed input is ill-conditioned has been
bounded through the volume of tubes around the set of ill-posed inputs~\cite{Burgisser2008}.
In finite and combinatorial geometry, one asks how many collinear or coplanar configurations can occur in highly 
structured sets, including lattice-like sets and permutation 
constructions~\cite{CooperSolymosi2005,CooperHyatt2025}.
Snap-rounding and related 
discretization schemes further show that lattice effects are algorithmically consequential rather than merely 
cosmetic~\cite{Hershberger2011}. These directions are essential, but they address different questions: how to make 
algorithms robust in the presence of degeneracy, how large degeneracy counts can be in extremal finite constructions, 
or how discretization changes geometric predicates in practice. What they do not yet provide is a unified probabilistic 
comparison of degeneracy counts across explicit acquisition laws.
That comparison is the focus here. We study geometric degeneracy as a rare-event counting problem whose asymptotic 
regime depends on the sampling law. Our aim is not to replace the algorithmic or combinatorial viewpoints, but to 
complement them with a probabilistic framework that distinguishes what is universal from what is acquisition-dependent. 
On the probabilistic side, the main background is Poisson approximation via Stein's method, especially the Chen--Stein 
framework developed by Barbour, Holst, and Janson and the Arratia--Goldstein--Gordon inequality for locally dependent 
indicator sums~\cite{BarbourHolstJanson1992,Arratia1990Poisson}. In geometric probability, Silverman and 
Brown~\cite{SilvermanBrown1978} established Poisson limits for U-statistics with applications to planar clustering and 
collinearity. For the scale-invariant angle criterion, Kendall and Kendall~\cite{KendallKendall1980}
derived the asymptotic mean and variance of the number of triangles whose largest angle exceeds
$\pi-\epsilon$, Schulte and Th\"ale~\cite{SchulteThaele2016} proved a Poisson process limit for the
rescaled deficits $\pi-\theta$ of the largest angles, with rate $O(1/N)$ for its order statistics, and
Pinelis~\cite{Pinelis2018} identified the limit law of the smallest such deficit in a convex body.
For triangle areas, Grimmett and Janson~\cite{GrimmettJanson2003} proved that the smallest areas
among $N$ random points in the plane, rescaled by $N^3$, converge to a Poisson process.
Theorem~\ref{thm:direct-poisson-unordered-planar} treats near-collinear triples
through the intrinsic strip-width predicate of Section~\ref{sec:definitions}, an absolute width
condition (the minimal strip width of a triangle equals twice its area divided by its longest
side), under the sparse scaling
$N^3\epsilon_N\to\tau$, with a self-contained Chen--Stein proof, a total variation rate $O(1/N)$, and an explicit 
limiting mean expressed through the mean interpoint distance in the unit square. More recent work has broadened
Poisson and point-process approximation in stochastic geometry, including U-statistic and stabilizing 
settings~\cite{PianoforteSchulte2021,DecreusefondSchulteThaele2016,BobrowskiSchulteYogeshwaran2022,PianoforteTurin2023}. 
Those results provide important methodological context, but they do not address the comparison that drives the present 
paper: continuous sampling, structured-mixture sampling, and lattice-quantized sampling lead to different 
degeneracy-count regimes even for the same underlying geometric predicate.
We therefore analyze three explicit models. The first is continuous i.i.d.\ sampling from a bounded domain, which 
provides the ambient sparse baseline. The second is a structured-mixture law with positive mass on a lower-dimensional 
affine set, intended as a tractable abstraction of planar walls, linear edges, or other structured scene components. 
The third is coordinatewise lattice quantization, which models the discretization step that turns continuous 
measurements into digital coordinates. Together, these models let us compare rarity, amplification, and 
quantization-induced exact incidence within one framework rather than across unrelated examples.
Section~\ref{sec:real-example} examines the models on an airborne LiDAR point cloud, and
Section~\ref{sec:limitations} discusses which features of operational acquisition these models represent and
which lie outside their scope.

For continuous sampling, we formulate a Chen--Stein theorem for a technically stable anchor-regular ordered count, 
denoted $W_N$, of minimal affine degeneracies. The theorem isolates the single-event scaling and separates the 
model-dependent overlap term as an explicit hypothesis. The intrinsic unordered count remains the natural geometric 
observable, and in the planar minimal case it can in fact be handled directly: the Appendix proves an 
unconditional Poisson limit for the unordered count of near-collinear triples under the sparse scaling 
$N^3\epsilon_N\to\tau\in(0,\infty)$, and separately verifies the overlap condition needed for the ordered-count 
formulation in the same planar regime. In this way, the ordered observable serves as the general Chen--Stein vehicle, 
while the intrinsic unordered observable is recovered directly in the most natural planar case.
The overlap condition is confined to dimensions with $d(m+1)\le m(2m+3)$
(Proposition~\ref{prop:A2prime-obstruction}); for collinear triples, this is
precisely the planar case treated in the Appendix.

For structured sampling, we prove rigorous amplification relative to the continuous baseline in an explicit mixture 
model. In particular, for collinear triples and coplanar quadruples in $\mathbb{R}^3$, the expected counts exceed the 
continuous sparse baseline by factors of order at least $\epsilon_N^{-2}$ and $\epsilon_N^{-1}$, respectively.
The point is not that every structured environment obeys this model, but that an explicit and analyzable law already
produces a different asymptotic regime. This provides a mathematically controlled counterpart to the reported
difficulty of plane-dominated and corridor-dominated scenes for registration and localization~\cite{Tuna2025,Chen2026}.
A noisy version of the model, in which structured points lie within distance $\sigma$ of the affine
set, yields amplification of exact order $\sigma^{-(d-m)}$; it interpolates between the exact structured model and
the ambient baseline.

For quantized sampling, we show that discretization creates exact affine incidences that are absent in the underlying 
continuous model. In two dimensions, coordinatewise lattice quantization generates exact ordered collinear triples with 
expected count of exact order $N^3\Delta^2\log(1/\Delta)$, with limiting constant $18/\pi^2$.
In three dimensions, exact ordered collinear triples have expected count of exact order
$N^3\Delta^3$, with limiting constant $3(\zeta(2)/\zeta(3)-1)$, and exactly coplanar non-collinear ordered
quadruples have expected count at least of order $N^4\Delta^3$; the coplanar result is a lower bound based on an
explicit lattice subfamily.

We also treat near-spherical degeneracy in the Appendix. There, for the minimal case $k=d+2$, we 
establish the single-event scaling and a structured-mixture comparison showing that spherical structure amplifies 
near-spherical counts relative to the ambient continuous baseline. The Poisson-limit problem for near-sphericity 
remains open.

The contributions of the paper are the following.
\begin{enumerate}
\item A unified comparison of degeneracy counts under continuous, structured-mixture,
noisy structured, and lattice-quantized sampling, for the same geometric predicates.
\item For continuous sampling, a Chen--Stein framework for minimal affine degeneracies,
together with a necessary dimensional condition for its overlap condition
(Proposition~\ref{prop:A2prime-obstruction}); in the plane, an unconditional Poisson
limit for the absolute strip-width predicate, with total variation rate $O(1/N)$ and an
explicit limiting mean, which complements the angle-based and area-based results cited above.
\item Quantitative amplification laws: a lower bound of order $\epsilon_N^{-(d-m)}$ for
exact structured mixtures, and the exact order $\sigma^{-(d-m)}$ for structured points
with bounded noise.
\item For lattice quantization, exact single-sum formulas for the expected number of
collinear triples in two and three dimensions, whose leading constants are
$18/\pi^2$, recovering the classical enumeration of Guy and
Kelly~\cite{GuyKelly1968}, and $3(\zeta(2)/\zeta(3)-1)$, respectively; for coplanar
quadruples in three dimensions, a lower bound of order $N^4\Delta^3$.
\item An empirical examination on a public airborne LiDAR point cloud: exact
incidences occur in the stored integer coordinates, the amplification follows
the predicted $\sigma^{-1}$ scaling, and the noisy structured model reproduces
the observed near-coplanarity probabilities for point configurations whose
mutual separations exceed the correlation length of the surface relief.
\end{enumerate}

The main message is that, within the models considered, the sampling law determines the counting regime of
geometric degeneracies: under
continuous sampling, minimal degeneracies are sparse rare events, whereas under structured or quantized acquisition
the same geometric predicates enter different counting regimes. Table~\ref{tab:results-summary} lists the results
together with their status. A result is labeled an \emph{unconditional theorem} when it is proved under the stated
model assumptions alone, and a \emph{theorem under (A2$'$)} when it additionally assumes the aggregate-overlap
condition of Section~\ref{sec:chen-stein}. \emph{Sharp asymptotics} means that the leading term, including its
constant, is determined; \emph{lower bound} means that only the order from below is established.
\emph{Empirical examination} refers to the measured point cloud of Section~\ref{sec:real-example}.

\begin{table}[h!]
\centering
\caption{Summary of results and their status.}
\label{tab:results-summary}
\small
\setlength{\tabcolsep}{4pt}
\begin{tabular}{>{\raggedright\arraybackslash}p{5.0cm}>{\raggedright\arraybackslash}p{3.4cm}>{\raggedright\arraybackslash}p{3.2cm}>{\raggedright\arraybackslash}p{3.1cm}}
\toprule
\textbf{Result} & \textbf{Setting} & \textbf{Status} & \textbf{Location} \\
\midrule
\multicolumn{4}{l}{\emph{Continuous sampling}} \\
Single-event scaling $p_N\asymp\epsilon_N^{d-m}$
  & minimal affine, $1\le m<d$ & Unconditional theorem
  & Prop.~\ref{prop:A1_verification_main} \\
Poisson limit for $W_N$
  & minimal affine, $d(m+1)\le m(2m+3)$ & Theorem under (A2$'$)
  & Thm.~\ref{thm:conditional-chen-stein-main} \\
Necessary condition for (A2$'$)
  & minimal affine, $1\le m<d$ & Unconditional theorem
  & Prop.~\ref{prop:A2prime-obstruction} \\
Verification of (A2$'$); Poisson limit for $W_N$
  & $d=2$, $m=1$ & Unconditional theorem
  & Cor.~\ref{cor:unconditional-poisson-2d-main}, Prop.~\ref{prop:A2prime_2d} \\
Poisson limit for the unordered count $W$
  & $d=2$, $m=1$ & Unconditional theorem
  & Thm.~\ref{thm:direct-poisson-unordered-planar} \\
\midrule
\multicolumn{4}{l}{\emph{Structured sampling}} \\
Amplification of order at least $\epsilon_N^{-(d-m)}$
  & exact structured mixture & Unconditional theorem
  & Thm.~\ref{thm:comparison-random-vs-structured-main} \\
Amplification of exact order $\sigma^{-(d-m)}$
  & mixture with bounded noise & Unconditional theorem
  & Thm.~\ref{thm:noisy-structured} \\
\midrule
\multicolumn{4}{l}{\emph{Lattice quantization}} \\
Collinear triples: $\frac{18}{\pi^2}(N)_3\Delta^2\log(1/\Delta)$
  & $d=2$ & Sharp asymptotics
  & Prop.~\ref{prop:quantization-2d-exact}; cf.~\cite{GuyKelly1968} \\
Collinear triples: $3\bigl(\frac{\zeta(2)}{\zeta(3)}-1\bigr)(N)_3\Delta^3$
  & $d=3$ & Sharp asymptotics
  & Prop.~\ref{prop:quantization-3d-collinear-exact} \\
Coplanar quadruples: at least of order $N^4\Delta^3$
  & $d=3$ & Lower bound
  & Thm.~\ref{thm:quantization-3d-rigorous} \\
Exact count versus Monte Carlo
  & $d=2$ & Numerical cross-check
  & App.~\ref{sec:sm-numerics} \\
\midrule
\multicolumn{4}{l}{\emph{Near-spherical degeneracies}} \\
Single-event scaling $\asymp\delta_N$
  & $k=d+2$ & Unconditional theorem
  & Prop.~\ref{prop:spherical-single-event} \\
Structured-mixture amplification
  & points on a sphere & Unconditional theorem
  & Thm.~\ref{thm:spherical-comparison} \\
\midrule
\multicolumn{4}{l}{\emph{Airborne LiDAR point cloud}} \\
Exact incidences; noise-governed amplification; effect of separation
  & $d=3$, $m=1,2$ & Empirical examination
  & Sec.~\ref{sec:real-example} \\  
\bottomrule
\end{tabular}
\end{table}

Section~\ref{sec:definitions} defines the degeneracy events and the counts $W$ and $W_N$.
Section~\ref{sec:probabilistic-framework} derives the single-event scaling under continuous sampling, and
Section~\ref{sec:structured-sampling} motivates the structured models and compares them qualitatively with random
sampling. Sections~\ref{sec:chen-stein}, \ref{sec:comparison-main}, and~\ref{sec:quantization} contain the
Chen--Stein theorem, the structured-mixture comparison theorems, and the quantization results, respectively.
Section~\ref{sec:real-example} examines the models on an airborne LiDAR point cloud,
Section~\ref{sec:limitations} discusses the scope of the models, and
Section~\ref{Conclusions} concludes. The Appendix contains the planar overlap verification, the direct planar
Poisson theorem, the exact evaluation and numerical cross-check of the quantization count, and the near-spherical
results.

\section{Definitions and Degeneracy Conditions}
\label{sec:definitions}
Let $P = \{p_1, p_2, \ldots, p_N\} \subset \mathbb{R}^d$ denote a set of $N$ points in $d$-dimensional Euclidean space. 
A subset $P_k = \{p_1,\dots,p_k\} \subset P$ with $|P_k| = k$ is termed $\epsilon$-\emph{degenerate} 
if there exists a proper affine subspace $M \subset \mathbb{R}^d$ with $\dim(M) < d$ such that:
\begin{equation}
\max_{1 \le i \le k} \operatorname{dist}(p_i,M) < \epsilon.
\end{equation}
Equivalently, $P_k$ is $\epsilon$-\emph{degenerate} relative to $M$ whenever
$\max_{1\le i\le k}\operatorname{dist}(p_i,M) < \epsilon$.
Here $\epsilon > 0$ is a small length tolerance. This intrinsic formulation remains well-defined even when points 
coincide or an ordered tuple fails to determine the affine subspace uniquely.
The theorems below use the non-strict form $\le\epsilon$. For the events
analyzed under continuous sampling, the boundary case of equality has
probability zero, so the strict and non-strict forms give the same
probabilities.
\begin{itemize}
    \item \textbf{Collinear Points:} A subset $P_k \subset P$ ($k \ge 3$) is $\epsilon$-\emph{collinear} if its 
	points lie 
	within a distance $\epsilon$ of a common one-dimensional affine subspace (a line) $L \subset \mathbb{R}^d$. 
	For three 
	points $\{p_1, p_2, p_3\} \subset \mathbb{R}^3$, this means that there exists a line $L$ such that
    \begin{equation}
    \max\bigl\{\operatorname{dist}(p_1,L),\operatorname{dist}(p_2,L),\operatorname{dist}(p_3,L)\bigr\}<\epsilon.
    \end{equation}
    If $p_1 \neq p_2$, one may choose $L=\operatorname{aff}(p_1,p_2)$; the resulting anchored condition, 
	which is sufficient for $\epsilon$-collinearity, is expressed as
    \begin{equation} \label{eq:collinearity_3d_example}
    \frac{\|(p_2 - p_1) \times (p_3 - p_1)\|}{\|p_2 - p_1\|} < \epsilon.
    \end{equation}
    This quotient is the perpendicular distance from $p_3$ to the line through $p_1$ and $p_2$. The converse does not 
	hold at the same tolerance, since the intrinsic definition admits a better-fitting line.
	The hypothesis $p_1 \neq p_2$ is essential; if $p_1=p_2$ the quotient is undefined and the intrinsic formulation 
	applies.
    \item \textbf{Coplanar Points:} A subset $P_k \subset P$ ($k \ge 4$) is $\epsilon$-\emph{coplanar} if its points lie 
	within a distance $\epsilon$ of a common two-dimensional affine subspace (a plane) $M \subset \mathbb{R}^d$. 
	For four points $\{p_1, p_2, p_3, p_4\} \subset \mathbb{R}^3$, this means that there exists a plane $M$ such that
    \begin{equation}
    \max\bigl\{\operatorname{dist}(p_1,M),\operatorname{dist}(p_2,M),\operatorname{dist}(p_3,M),\operatorname{dist}(p_4,M)\bigr\}<\epsilon.
    \end{equation}
    If $p_1,p_2,p_3$ are not collinear, one may choose $M=\operatorname{aff}(p_1,p_2,p_3)$; the resulting anchored 
	condition, which is sufficient for $\epsilon$-coplanarity, is written as
    \begin{equation} \label{eq:coplanarity_3d_example}
    \frac{|\det(\vec{p_1 p_2}, \vec{p_1 p_3}, \vec{p_1 p_4})|}{\|\vec{p_1 p_2} \times \vec{p_1 p_3}\|} < \epsilon.
    \end{equation}
    This expression is the perpendicular distance from $p_4$ to the plane through $p_1, p_2, p_3$. 
	The converse does not hold at the same tolerance, since the intrinsic definition admits a better-fitting plane.
    The hypothesis that $p_1,p_2,p_3$ are not collinear is essential; otherwise the denominator vanishes and the 
	intrinsic formulation applies.
\item \textbf{Nearly Spherical Points:} A subset $P_k \subset P$
      ($k \ge d+1$) is $\delta$-\emph{nearly spherical} if there exists a
      sphere $S \subset \mathbb{R}^d$ with center $c$ and radius $r>0$ such
      that all $p_i \in P_k$ satisfy $|\|p_i - c\| - r| \leq \delta$. This
      poses non-linear constraints, with $\delta > 0$ defining the radial
      tolerance. Note that the non-trivial probabilistic regime begins at
      $k \ge d+2$: any $d+1$ points in general position already lie exactly on
      a unique circumsphere, so $k = d+1$ is trivially degenerate and carries
      no probabilistic content. The rigorous single-event scaling and
      structured-mixture comparison for the minimal case $k = d+2$ are proved
      in Appendix~\ref{SM:Near_Spherical}.
\end{itemize}

Let $W = \sum_{S} I_S$ be the total number of degenerate subsets,
where $I_S$ is the indicator variable for event $A_S$, 
and the sum runs over all $\binom{N}{k}$ possible subsets $S$. 
Let $p_S := \mathbb{E}[I_S]$ denote the probability that a fixed $k$-subset $S$ is $\epsilon$-degenerate,
and let $\lambda := \mathbb{E}[W] = \binom{N}{k} p_S$.
In Section~\ref{sec:chen-stein}, we develop the general sparse-regime framework for the
anchor-regular ordered count $W_N$, while the planar minimal case also admits a direct Poisson theorem for the
intrinsic unordered count $W$; see Appendix~\ref{SM:direct_poisson_unordered_2d}.
For rare-event counts with weak local dependence, the Chen--Stein method provides a route to Poisson approximation. 
The paper therefore uses Chen--Stein in two complementary ways: a general ordered-count framework for $W_N$,
and, in the planar minimal case, a direct Poisson theorem for the intrinsic unordered count $W$~\cite{BarbourHolstJanson1992,Arratia1990Poisson}.
Since the points are sampled independently, indicators of disjoint subsets
are independent, so dependence among the events $A_S$ arises only through
overlapping subsets. The method bounds the total variation distance
$d_{TV}(\mu,\nu):=\sup_A|\mu(A)-\nu(A)|$ between the law of such a count and a
Poisson law with the same mean in terms of these overlaps. A Poisson limit
therefore requires a sparse regime, in which $\lambda$ stays of order one,
together with explicit control of the overlapping pairs.

In what follows, we verify the required single-event scaling for minimal affine degeneracies
and formulate a Chen--Stein criterion in terms of an explicit aggregate overlap condition on the dependence graph.
This separates the geometric tube-probability estimate, proved in Proposition~\ref{prop:A1_verification_main},
from the global overlap summability condition required by Chen--Stein, which is treated here as a model-dependent 
hypothesis enabling modular analysis.
For the planar minimal case $d=2$, $m=1$,
that aggregate-overlap condition is fully verified in Appendix~\ref{SM:A2prime_verification_2d}, yielding the
unconditional result of Corollary~\ref{cor:unconditional-poisson-2d-main}. The minimal number of points required
for a degeneracy ($k_{\text{min}}$) is 3 for collinearity and 4 for coplanarity, and these minimal cases are
the ones treated in the sparse-regime theorem (see Sec.~\ref{sec:chen-stein}).
The count $W$ defined above sums over unordered subsets $S$ and carries no
regularity restriction. Section~\ref{sec:chen-stein} works instead with an
anchor-regular count $W_N$ over index-ordered $k$-tuples, in which the anchor
simplex has $m$-dimensional volume at least $\eta>0$ and lies in
$[\rho,1-\rho]^d$; this lower bound keeps the affine hull of the anchors well
conditioned in the tube-volume argument. In the planar minimal case
$(d,m,k)=(2,1,3)$, the intrinsic count $W$ is treated directly in
Appendix~\ref{SM:direct_poisson_unordered_2d}.

\section{Probabilistic Framework for Random Data}
\label{sec:probabilistic-framework}
The rigorous scaling arguments in this section concern i.i.d.\ uniform sampling
on $[0,1]^d$; the Poisson and comparison results referenced below are proved in
Sections~\ref{sec:chen-stein} and~\ref{sec:comparison-main}.

We consider $N$ points $P = \{p_1,\ldots,p_N\}$ sampled uniformly and
independently from $[0,1]^d \subset \mathbb{R}^d$. If $L \subset \mathbb{R}^d$
is an affine subspace of dimension $m$, then its $\epsilon$-tube within a
bounded domain has volume of order $\epsilon^{d-m}$, with a constant depending
on the ambient dimension, the affine dimension, and the domain size; the precise 
bound is established in Lemma~\ref{lem:tube-volume-upper-bound-main}.

Consequently, the probability for a single uniformly sampled point to fall
within the $\epsilon$-tube of a fixed $m$-dimensional affine subspace is
proportional to $\epsilon^{d-m}$. More general manifolds require additional
regularity assumptions for a rigorous tube formula and are not needed here.

For $k$ points to exhibit a degeneracy defined by an $m$-dimensional affine
subspace, $m+1$ points are minimally required to fix the subspace and each of
the remaining $k-(m+1)$ points must fall within its $\epsilon$-tube.
Accordingly, for an ordered $k$-tuple we consider the anchored event in which
the first $m+1$ points satisfy the anchor-regularity condition $G_\alpha$ of
Section~\ref{sec:chen-stein} and each of the remaining $k-(m+1)$ points lies
within distance $\epsilon$ of their affine hull. Conditionally on the anchors,
these $k-(m+1)$ points are independent, and the argument of
Proposition~\ref{prop:A1_verification_main} applies to each of them. Hence
there exist constants $0<c_{d,k}\le C_{d,k}<\infty$, depending only on $d$,
$k$, the density bounds and the anchor-regularity parameters, such that, for
all sufficiently small $\epsilon$,
\begin{equation}
c_{d,k}\,\epsilon^{(d-m)(k-(m+1))}
  \;\le\; P_k(\text{degenerate})
  \;\le\; C_{d,k}\,\epsilon^{(d-m)(k-(m+1))},
\end{equation}
where $P_k(\text{degenerate})$ denotes the probability of this anchored event.
This probability is independent of $N$ for a fixed $k$-tuple.

\begin{itemize}

\item \textbf{Collinearity} ($\dim(M)=1$): For $k\ge 3$ points uniformly
sampled in $[0,1]^d$, setting $m=1$ gives
\begin{equation}
P_k(\text{collinear}) = O\!\left(\epsilon^{(d-1)(k-2)}\right).
\end{equation}
The exponent $(d-1)(k-2)$ arises from $(k-2)$ points each falling into the
$(d-1)$-codimensional $\epsilon$-tube of the line defined by the first two
anchor points.

\item \textbf{Coplanarity} ($\dim(M)=2$): For $k\ge 4$ points uniformly
sampled in $[0,1]^d$, setting $m=2$ gives
\begin{equation}
P_k(\text{coplanar}) = O\!\left(\epsilon^{(d-2)(k-3)}\right).
\end{equation}
The exponent $(d-2)(k-3)$ arises from $(k-3)$ points each falling into the
$(d-2)$-codimensional $\epsilon$-tube of the plane defined by the first three
anchor points.

\item \textbf{Near-Sphericity}: For $k\ge d+2$ (the non-trivial regime; any
$d+1$ points already lie on a unique circumsphere), near-sphericity is rare in
genuinely random data~\cite{Solomon1978GeometricProbability}. Unlike the affine
case, the flat-tube bound of Lemma~\ref{lem:tube-volume-upper-bound-main} does not
apply to the curved shell $\{\|x-c\|=r\}$. However, the shell volume admits an
exact elementary formula: for $\delta\le r$, with $\omega_k$ denoting the
volume of the unit ball in $\mathbb{R}^k$,
\begin{equation}
  \mathrm{Vol}\!\bigl(\{x\in\mathbb{R}^d:|\|x-c\|-r|\le\delta\}\bigr)
  = \omega_d\!\left[(r+\delta)^d-(r-\delta)^d\right]
  \;\asymp\; 2d\,\omega_d\,r^{d-1}\,\delta,
\end{equation}
which scales as $\delta^1$ (codimension~1 in $\mathbb{R}^d$), independent of
Weyl's tube formula~\cite{Weyl1939TubeFormula}. This yields the two-sided
single-event scaling
\begin{equation}
  P_k(\text{nearly spherical}) \;\asymp\; \delta^{k-(d+1)}, \qquad k\ge d+2,
\end{equation}
for the corresponding anchored event. It is proved for the minimal case
$k=d+2$ in Proposition~\ref{prop:spherical-single-event}
(Appendix~\ref{SM:Near_Spherical}); for $k>d+2$, the same argument applied to
each of the $k-(d+1)$ conditionally independent test points gives the
two-sided bound. The structured-mixture comparison
(Theorem~\ref{thm:spherical-comparison}) shows that a spherically structured
acquisition model amplifies near-spherical degeneracy counts by a factor of
order $\delta_N^{-1}$ over the random baseline.

\end{itemize}

The expected number of $\epsilon$-degenerate $k$-subsets is
$\mathbb{E}[\text{degenerate subsets}_k] = \binom{N}{k}\cdot P_k(\text{degenerate})$.
Using $\binom{N}{k}\sim N^k/k!$ for large $N$, the expected collinear count in
$\mathbb{R}^3$ grows as $N^3\epsilon^2$ and the expected coplanar count as
$N^4\epsilon$, both offset by the small positive power of $\epsilon$ that
reflects the rarity of such alignments in random data.
For fixed $\epsilon$, these expected counts grow without bound as
$N\to\infty$; they remain of order one when $\epsilon$ decreases with $N$ at
the rate identified in Corollary~\ref{cor:sparse-scaling-main}. A rigorous
conclusion about $\mathbb{P}(W>0)$ requires additional control on the
dependence structure of these events, which is the subject of
Section~\ref{sec:chen-stein}.

\begin{corollary}[Three-dimensional minimal affine degeneracies]
\label{cor:3d-minimal-affine}
Consider the anchor-regular ordered count $W_N$ for minimal affine
degeneracies.
\begin{enumerate}
  \item For three-point collinearity in $\mathbb{R}^3$ ($d=3$, $m=1$), the
    single-event probability satisfies
    \begin{equation}
      p_N \asymp \epsilon_N^2.
    \end{equation}
    Consequently, the sparse nontrivial regime is
    $\epsilon_N \asymp N^{-3/2}$.
  \item For four-point coplanarity in $\mathbb{R}^3$ ($d=3$, $m=2$), the
    single-event probability satisfies
    \begin{equation}
      p_N \asymp \epsilon_N.
    \end{equation}
    Consequently, the sparse nontrivial regime is $\epsilon_N \asymp N^{-4}$.
  \item Let $X$ and $Y$ denote, respectively, the ambient and
    structured-mixture samples of Sec.~\ref{sec:comparison-main}.
    In case~(1), if the structured component is supported on an affine line,
    there exists $a_{\mathrm{col}}>0$ independent of $N$ such that
    \begin{equation}
      \frac{\mathbb{E}[W_N(Y)]}{\mathbb{E}[W_N(X)]}
      \;\ge\; a_{\mathrm{col}}\,\epsilon_N^{-2}.
    \end{equation}
    In case~(2), if the structured component is supported on an affine plane,
    there exists $a_{\mathrm{cop}}>0$ independent of $N$ such that
    \begin{equation}
      \frac{\mathbb{E}[W_N(Y)]}{\mathbb{E}[W_N(X)]}
      \;\ge\; a_{\mathrm{cop}}\,\epsilon_N^{-1}.
    \end{equation}
    Under the sparse scalings above, these amplification factors are bounded
    below by positive multiples of $N^3$ and $N^4$, respectively.
\end{enumerate}
\end{corollary}

\begin{proof}
The single-event scaling statements follow by specializing
Proposition~\ref{prop:A1_verification_main} and Corollary~\ref{cor:sparse-scaling-main}
to $(d,m)=(3,1)$ and $(d,m)=(3,2)$.
For the structured-mixture comparison, apply
Theorem~\ref{thm:comparison-random-vs-structured-main}:
Eq.~\eqref{eq:expected-count-comparison-main} with $d-m=2$ (collinearity) and $d-m=1$
(coplanarity) yields the stated bounds with
$a_{\mathrm{col}}=c_{\mathrm{str}}/C_{\mathrm{rand}}$ and
$a_{\mathrm{cop}}=c_{\mathrm{str}}/C_{\mathrm{rand}}$, respectively.
Substituting $\epsilon_N\asymp N^{-3/2}$ and $\epsilon_N\asymp N^{-4}$ gives
the lower bounds of order $N^3$ and $N^4$.
\end{proof}

\section{Structured Sampling: Motivation and Qualitative Comparison}
\label{sec:structured-sampling}
\subsection{Interpretive connection to structured sensing}

The discussion in this section is interpretive; the rigorous results are
established in Sections~\ref{sec:comparison-main} and~\ref{sec:quantization}.

In data from physical systems, degeneracies can arise not only by chance but
also from systematic effects of acquisition and scene structure. We model
collected points $p_i = s_i + \xi_i$, where
$s_i$ lie on an underlying structured set $S\subset\mathbb{R}^d$ and $\xi_i$
represents measurement noise. In many practically relevant cases $S$ is a
lower-dimensional affine subspace (e.g., a planar surface); more generally $S$
may be a lower-dimensional manifold (e.g., a spherical surface). The rigorous
comparison results proved here are formulated for the affine-subspace setting.

As a motivating approximation, the probability that all $k$ points of a subset
$P_k\subset P$ originate from the $\delta$-neighborhood of a structured set $S$
is approximated by
\begin{equation}\label{eq:pk_exp_general_k_power}
P_k^{\mathrm{approx}} \;\sim\;
\left(\frac{V_{\mathrm{structured}}}{V_{\mathrm{total}}}\right)^k,
\end{equation}
where $V_{\mathrm{structured}}$ is the measure of the $\delta$-neighborhood of
$S$ and $V_{\mathrm{total}}$ is the measure of the sampling domain $\Omega$.
The tolerance $\delta$ encapsulates effective thickness from measurement noise
and quantization; for instance, Gaussian noise
$\xi\sim\mathcal{N}(\mathbf{0},\sigma^2\mathbf{I})$ induces an effective
$\delta$ proportional to $\sigma$ (e.g., $z_\alpha\sigma$ for confidence level
$\alpha$). Section~\ref{sec:noisy-structured} makes the effect of measurement
noise rigorous for bounded noise.

Equation~\eqref{eq:pk_exp_general_k_power} is an occupancy heuristic: it
describes how often $k$ points fall jointly into a thin neighborhood of $S$.
The comparison theorems of Section~\ref{sec:comparison-main} analyze a
different mechanism, in which a positive fraction of the points is generated
on the structure itself. Each point is drawn, with probability
$\varrho\in(0,1]$, from a law supported on an affine subspace $M$, or on its
$\sigma$-neighborhood in the noisy model, and otherwise from an ambient law on
$\Omega$. Under this mixture law, $k$ points are generated by the structured
component with probability $\varrho^k$, independently of $\epsilon_N$. The
resulting amplification factor relative to ambient sampling is of order at
least $\epsilon_N^{-(d-m)}$ for every fixed $\varrho>0$ in the exact model, and
of exact order $\sigma^{-(d-m)}$ in the noisy model
(Theorem~\ref{thm:noisy-structured}).

\begin{itemize}
\item \textbf{Coplanarity for planar surfaces in $\mathbb{R}^3$:} For a planar
  surface $S$ with effective area $A_{\mathrm{plane}}$,
  $V_{\mathrm{structured}}\approx 2A_{\mathrm{plane}}\,\delta$, so
  \begin{equation}
    P_k(\text{coplanar}) \;\sim\;
    \left(\frac{2A_{\mathrm{plane}}\,\delta}{V_{\mathrm{total}}}\right)^k.
  \end{equation}
\item \textbf{Near-sphericity for spherical surfaces in $\mathbb{R}^d$:} For a
  spherical surface of radius $r$, the volume of the $\delta$-neighborhood
  satisfies
  \begin{equation}
    V_{\mathrm{nearly\,spherical}}\sim 2\delta\cdot\Surfarea{d}\,r^{d-1},
  \end{equation}
  so
  \begin{equation}
    P_k(\text{nearly spherical}) \;\sim\;
    \left(\frac{2\delta\cdot\Surfarea{d}\,r^{d-1}}{V_{\mathrm{total}}}\right)^k.
  \end{equation}
  The rigorous structured-mixture comparison theorem for this spherical model
  is Theorem~\ref{thm:spherical-comparison} in Appendix~\ref{SM:Near_Spherical}.
\end{itemize}

\subsection{Qualitative comparison of sampling laws}
\label{sec:qualitative-comparison}
Table~\ref{tab:comparative_insights} contrasts ambient random sampling with
structured acquisition at a qualitative level. The random-data column reflects
the single-event scaling of Section~\ref{sec:probabilistic-framework}; the
structured column summarizes the approximation in
Eq.~\eqref{eq:pk_exp_general_k_power}. The rigorous counterparts of the
structured column are the comparison theorems of
Section~\ref{sec:comparison-main} and the quantization results of
Section~\ref{sec:quantization}.

\begin{table}[h!]
\centering
\caption{Degeneracy properties under ambient random sampling and an
interpretive structured-sampling approximation. The random side reflects
theorem-supported sparse-regime scaling; the structured side is a qualitative
comparison only and is not a formal theorem-level model.}
\label{tab:comparative_insights}
\begin{adjustbox}{width=\textwidth}
\begin{tabular}{lll}
\toprule
\textbf{Aspect}
  & \textbf{Random Data}
  & \textbf{Structured Acquisition (interpretive approximation)} \\
\midrule
\textbf{Single-subset scaling}
  & $C\cdot\epsilon^{(d-m)(k-(m+1))}$
  & $(V_{\mathrm{structured}}/V_{\mathrm{total}})^k$ \\
\textbf{$N$-dependence ($P_k$)}
  & Independent of $N$ for fixed $k$-tuple
  & Independent of $N$ for fixed $k$-tuple \\
\textbf{Expected count}
  & $\frac{N^k}{k!}P_k(\mathrm{deg.})$ (polynomial in $N$)
  & $\frac{N^k}{k!}P_k(\mathrm{deg.})$ (polynomial in $N$) \\
\textbf{Dimensionality $d$}
  & Strong inverse power for $P_k$ (via codimension)
  & Weak direct dependence (via $V_{\mathrm{structured}}$) \\
\textbf{Tolerance ($\epsilon/\delta$)}
  & $P_k\sim\epsilon^{(d-m)(k-(m+1))}$
  & Linear effect on $V_{\mathrm{structured}}$ \\
\textbf{Mechanism}
  & Stochastic alignment (rarity)
  & Systematic bias (structure, noise, quantization) \\
\bottomrule
\end{tabular}
\end{adjustbox}
\end{table}

\section{A Chen--Stein Poisson Limit for Minimal Affine Degeneracies}
\label{sec:chen-stein}

We now establish the sparse-regime Poisson limit theorem for the
anchor-regular ordered degeneracy count $W_N$. The framework and proof are
self-contained; the verification of the aggregate-overlap
assumption~(A2$'$) for the planar case is given in
Appendix~\ref{SM:A2prime_verification_2d}. In the plane, the Poisson limit holds
unconditionally, both for $W_N$ (Corollary~\ref{cor:unconditional-poisson-2d-main})
and for the intrinsic unordered count of near-collinear triples, with total
variation rate $O(1/N)$ (Theorem~\ref{thm:direct-poisson-unordered-planar}); the
general framework below extends this planar result to minimal affine degeneracies
in higher dimensions under (A2$'$).

\subsection{Setup}

Fix integers $d\ge 2$ and $m\in\{1,\dots,d-1\}$, and set
\begin{equation}
  k := m+2.
\end{equation}
Let $X_1,\dots,X_N$ be i.i.d.\ random points in $\Omega=[0,1]^d$ with density
$f$ satisfying
\begin{equation}
  0 < f_{\min} \le f(x) \le f_{\max} < \infty
  \qquad\text{for all } x\in\Omega.
  \label{eq:density-bounds-main}
\end{equation}
For an index-ordered $k$-tuple
$\alpha = (i_0,\dots,i_{m+1})$ with $i_0<i_1<\dots<i_{m+1}$,
define the anchor plane
$L_\alpha := \operatorname{aff}(X_{i_0},\dots,X_{i_m})$.
Let $V_m(X_{i_0},\dots,X_{i_m})$ denote the $m$-dimensional volume of the
simplex generated by the anchor points. Fix $\rho\in(0,\tfrac{1}{2})$ and
$\eta\in(0,\eta_0)$, where $\eta_0=\eta_0(d,m,\rho)>0$ denotes the largest
$m$-dimensional volume of a simplex with vertices in $[\rho,1-\rho]^d$, and
define the anchor-regularity event
\begin{equation}
  G_\alpha :=
  \bigl\{V_m(X_{i_0},\dots,X_{i_m})\ge\eta\bigr\}
  \cap
  \bigl\{X_{i_0},\dots,X_{i_m}\in[\rho,1-\rho]^d\bigr\}.
\end{equation}
Since $V_m$ is continuous and $\eta<\eta_0$, the set of anchor configurations
in $([\rho,1-\rho]^d)^{m+1}$ with $V_m>\eta$ is a nonempty relatively open
subset of $([\rho,1-\rho]^d)^{m+1}$ and therefore has positive Lebesgue
measure. Hence, under Eq.~\eqref{eq:density-bounds-main}, there exists
$g_0>0$ such that $\mathbb{P}(G_\alpha) \ge g_0$ uniformly in $\alpha$ and $N$.
For a sequence $\epsilon_N\downarrow 0$, define the anchored degeneracy event
\begin{equation}
  E_\alpha^{(N)}
  := G_\alpha
     \cap \bigl\{\operatorname{dist}(X_{i_{m+1}},L_\alpha)\le\epsilon_N\bigr\},
  \label{eq:anchored-event-main}
\end{equation}
and let
$I_\alpha^{(N)}:=\mathbf{1}_{E_\alpha^{(N)}}$ and
$W_N := \sum_{\alpha\in\mathcal{I}_N} I_\alpha^{(N)}$,
where $\mathcal{I}_N$ is the set of all index-ordered $k$-tuples.
The index ordering assigns exactly one anchored configuration to each
$k$-subset of $\{1,\dots,N\}$. Consequently, distinct elements of
$\mathcal{I}_N$ have distinct index sets, $|\mathcal{I}_N|=\binom{N}{k}$, and
permutations of the anchor indices, which leave $E_\alpha^{(N)}$ unchanged,
are not counted separately.
Write $p_N := \mathbb{P}(E_\alpha^{(N)})$ and
$\lambda_N := \mathbb{E}[W_N] = |\mathcal{I}_N|\,p_N$.

\subsection{Assumptions and single-event scaling}

\begin{enumerate}
\item[(A1)] \emph{Single-event scaling.} There exist constants
  $0<c_1\le c_2<\infty$ such that for all sufficiently large $N$,
  \begin{equation}
    c_1\,\epsilon_N^{\,d-m} \;\le\; p_N \;\le\; c_2\,\epsilon_N^{\,d-m}.
    \label{eq:single-event-scaling-main}
  \end{equation}
\item[(A2$'$)] \emph{Aggregate overlap summability.}
  There exists $C_{\mathrm{ov}}<\infty$ such that
  \begin{equation}
    \sum_{\alpha\in\mathcal{I}_N}
    \sum_{\substack{\beta\in B_\alpha\\\beta\neq\alpha}}
    \mathbb{P}(E_\alpha^{(N)}\cap E_\beta^{(N)})
    \;\le\; \frac{C_{\mathrm{ov}}}{N}
    \label{eq:aggregate-overlap-main}
  \end{equation}
  for all sufficiently large $N$, where
  $B_\alpha := \{\beta\in\mathcal{I}_N : \beta\cap\alpha\neq\varnothing\}$.
\item[(A3)] \emph{Sparse nontrivial limit.}
  $\lambda_N \to \lambda \in (0,\infty)$ as $N\to\infty$.
\end{enumerate}

In words, (A1) states that a single anchored tuple is degenerate with probability of order $\epsilon_N^{d-m}$;
(A2$'$) states that the total probability that two overlapping tuples are both degenerate tends to zero, so that
degenerate tuples do not cluster; and (A3) fixes the sparse regime in which the expected number of degenerate
tuples converges to a finite positive limit. Assumption~(A2$'$) depends on the joint geometry of overlapping
tuples. It is verified for $d=2$, $m=1$ in Proposition~\ref{prop:A2prime_2d},
and it can hold only when $d(m+1)\le m(2m+3)$ (Proposition~\ref{prop:A2prime-obstruction}).

\begin{proposition}[Verification of (A1)]
\label{prop:A1_verification_main}
Under Eq.~\eqref{eq:density-bounds-main}, there exist constants
$0<c_1\le c_2<\infty$ depending only on $d$, $m$, $f_{\min}$, $f_{\max}$,
$\eta$, $\rho$, such that Eq.~\eqref{eq:single-event-scaling-main} holds for all
sufficiently large $N$.
\end{proposition}

\begin{proof}
Condition on all anchor points $X_{i_0},\dots,X_{i_m}$. On $G_\alpha$, these
determine the anchor plane $L_\alpha$.
By independence of $X_{i_{m+1}}$ from the anchors and
by Eq.~\eqref{eq:density-bounds-main},
\begin{equation}
  f_{\min}\,\mathrm{Vol}\!\left(T_{\epsilon_N}(L_\alpha)\cap\Omega\right)
  \;\le\;
  \mathbb{P}\!\left(\operatorname{dist}(X_{i_{m+1}},L_\alpha)\le\epsilon_N\mid
  X_{i_0},\dots,X_{i_m}\right)
  \;\le\;
  f_{\max}\,\mathrm{Vol}\!\left(T_{\epsilon_N}(L_\alpha)\cap\Omega\right).
\end{equation}
\textit{Upper bound.} The tube-volume estimate (Lemma~\ref{lem:tube-volume-upper-bound-main})
gives $\mathrm{Vol}(T_{\epsilon_N}(L_\alpha)\cap\Omega) \le c_{\mathrm{up}}\,\epsilon_N^{\,d-m}$.

\textit{Lower bound.} On $G_\alpha$, the simplex $\Sigma_\alpha$ with vertices
$X_{i_0},\dots,X_{i_m}$ lies in $[\rho,1-\rho]^d$ and has $m$-dimensional
volume at least $\eta$. For $\epsilon_N<\rho$, the tube
$T_{\epsilon_N}(\Sigma_\alpha)\subset\Omega$, and by Fubini,
\begin{equation}
  \mathrm{Vol}(T_{\epsilon_N}(\Sigma_\alpha))
  \ge \omega_{d-m}\,\epsilon_N^{\,d-m}\cdot\eta
  =: c_{\mathrm{low}}\,\epsilon_N^{\,d-m}.
\end{equation}
Taking expectations and using $\mathbb{P}(G_\alpha)\ge g_0>0$,
\begin{equation}
  g_0 f_{\min} c_{\mathrm{low}}\,\epsilon_N^{\,d-m}
  \;\le\; p_N
  \;\le\; f_{\max} c_{\mathrm{up}}\,\epsilon_N^{\,d-m},
\end{equation}
giving Eq.~\eqref{eq:single-event-scaling-main} with
$c_1=g_0 f_{\min}c_{\mathrm{low}}$ and $c_2=f_{\max}c_{\mathrm{up}}$.
\end{proof}

\subsection{Main theorem and sparse scaling}

\begin{theorem}[Chen--Stein Poisson limit]
\label{thm:conditional-chen-stein-main}
Under Eq.~\eqref{eq:density-bounds-main}, assume that (A1), (A2$'$), and (A3)
hold. Then $W_N \xrightarrow{d} \operatorname{Poisson}(\lambda)$, and there
exists $C<\infty$ independent of $N$ such that
\begin{equation}
  d_{TV}\!\bigl(\mathcal{L}(W_N),\operatorname{Po}(\lambda_N)\bigr)
  \;\le\; \frac{C}{N}
\end{equation}
for all sufficiently large $N$.
\end{theorem}

\begin{proof}
We apply the Arratia--Goldstein--Gordon Chen--Stein
bound~\cite{BarbourHolstJanson1992,Arratia1990Poisson}.

\medskip\noindent
\textbf{Step 1: Dependency graph.}
Since $I_\alpha^{(N)}$ depends only on the points indexed by $\alpha$,
if $\beta\notin B_\alpha$ the index sets are disjoint and $I_\alpha^{(N)}$
is independent of $I_\beta^{(N)}$. Since $k=m+2$ is fixed, there exists
$C_B<\infty$ such that
\begin{equation}
  |\mathcal{I}_N| = \binom{N}{k},
  \qquad
  |B_\alpha| \;\le\; C_B N^{k-1} = C_B N^{m+1}.
  \label{eq:neighbor-bound-main}
\end{equation}

\medskip\noindent
\textbf{Step 2: Chen--Stein quantities.}
The Chen--Stein bound (Theorem~1 in~\cite{Arratia1990Poisson}, whose total
variation norm is twice the distance used here) gives
\begin{equation}
  d_{TV}\!\bigl(\mathcal{L}(W_N),\operatorname{Po}(\lambda_N)\bigr)
  \;\le\; \min(1,\lambda_N^{-1})(b_1+b_2)+\min(1,1.4\,\lambda_N^{-1/2})\,b_3,
  \label{eq:CS-bound-main}
\end{equation}
where
\begin{align}
  b_1 &:= \sum_{\alpha\in\mathcal{I}_N}\sum_{\beta\in B_\alpha} p_N^2, \\
  b_2 &:= \sum_{\alpha\in\mathcal{I}_N}
           \sum_{\substack{\beta\in B_\alpha\\\beta\neq\alpha}}
           \mathbb{P}(E_\alpha^{(N)}\cap E_\beta^{(N)}), \\
  b_3 &:= \sum_{\alpha\in\mathcal{I}_N}
           \mathbb{E}\!\left|
           \mathbb{E}\!\left[
           I_\alpha^{(N)}-p_N
           \,\middle|\,
           \sigma\bigl(I_\beta^{(N)}:\beta\notin B_\alpha\bigr)
           \right]\right|.
\end{align}

\medskip\noindent
\textbf{Step 3: Estimate of $b_3$.}
For fixed $\alpha$, if $\beta\notin B_\alpha$ then $\alpha\cap\beta=\varnothing$,
so $I_\alpha^{(N)}$ is independent of
$\sigma(I_\beta^{(N)}:\beta\notin B_\alpha)$. Therefore
\begin{equation}
  \mathbb{E}\!\left[
  I_\alpha^{(N)}-p_N
  \,\middle|\,
  \sigma\bigl(I_\beta^{(N)}:\beta\notin B_\alpha\bigr)
  \right]
  = \mathbb{E}[I_\alpha^{(N)}-p_N] = 0
  \quad\text{a.s.,}
\end{equation}
hence $b_3=0$.

\medskip\noindent
\textbf{Step 4: Estimate of $b_1$.}
Using Eq.~\eqref{eq:neighbor-bound-main}, and since $\lambda_N=|\mathcal{I}_N|p_N$,
$|\mathcal{I}_N|\asymp N^k$, and $p_N=O(N^{-k})$ by (A3),
\begin{equation}
  b_1 \;\le\; C_B N^{k-1}\lambda_N p_N
      \;=\; O\!\left(N^{k-1}\cdot N^{-k}\right)
      \;=\; O(N^{-1}).
  \label{eq:b1-final-main}
\end{equation}

\medskip\noindent
\textbf{Step 5: Estimate of $b_2$.}
Assumption Eq.~\eqref{eq:aggregate-overlap-main} gives directly
\begin{equation}
  b_2 \;\le\; \frac{C_{\mathrm{ov}}}{N}
      \;=\; O(N^{-1}).
  \label{eq:b2-final-main}
\end{equation}

\medskip\noindent
\textbf{Step 6: Conclusion.}
Combining Steps~3--5 in Eq.~\eqref{eq:CS-bound-main}, and using
$\lambda_N\to\lambda\in(0,\infty)$,
\begin{equation}
  d_{TV}\!\bigl(\mathcal{L}(W_N),\operatorname{Po}(\lambda_N)\bigr)
  \;\le\; \frac{C}{N}.
\end{equation}
Since $\lambda_N\to\lambda$, the laws $\operatorname{Po}(\lambda_N)$ converge
in total variation to $\operatorname{Po}(\lambda)$, giving
$W_N\xrightarrow{d}\operatorname{Poisson}(\lambda)$.
\end{proof}

\begin{remark}
\label{rem:assumption-roles-main}
The roles of the three assumptions are distinct.
Assumption~(A1) is verified in Proposition~\ref{prop:A1_verification_main}.
Assumption~(A3) specifies the sparse nontrivial regime and requires a separate
asymptotic verification of $\lambda_N$ in concrete models. Assumption~(A2$'$)
is the remaining global dependence input; by Proposition~\ref{prop:A2prime-obstruction},
it can hold only when $d(m+1)\le m(2m+3)$, and
Theorem~\ref{thm:conditional-chen-stein-main} is a conditional framework
result for these pairs. For $d=2$, $m=1$, Assumption~(A2$'$) is fully
verified in Appendix~\ref{SM:A2prime_verification_2d}, and under the
additional planar hypotheses of Corollary~\ref{cor:unconditional-poisson-2d-main},
Assumption~(A3) is also verified, so the result is unconditional there for
$W_N$.
\end{remark}

\begin{corollary}[Sparse scaling]
\label{cor:sparse-scaling-main}
Under Eq.~\eqref{eq:single-event-scaling-main},
$\lambda_N\asymp 1$ if and only if
$\epsilon_N \asymp N^{-(m+2)/(d-m)}$.
This scaling is the unique order condition ensuring $\lambda_N$ remains
bounded away from both $0$ and $\infty$. In particular:
\begin{itemize}
  \item for $m=1$ (three-point collinearity),
    $\epsilon_N \asymp N^{-3/(d-1)}$;
  \item for $m=2$ (four-point coplanarity),
    $\epsilon_N \asymp N^{-4/(d-2)}$.
\end{itemize}
For $d=3$, these reduce to $\epsilon_N\asymp N^{-3/2}$ and
$\epsilon_N\asymp N^{-4}$, respectively; see
Corollary~\ref{cor:3d-minimal-affine} of Section~\ref{sec:probabilistic-framework}.
\end{corollary}

\begin{proof}
By Eq.~\eqref{eq:single-event-scaling-main}, $p_N\asymp\epsilon_N^{d-m}$. Since
$|\mathcal{I}_N|=\binom{N}{m+2}\asymp N^{m+2}$,
\begin{equation}
  \lambda_N = |\mathcal{I}_N|p_N \;\asymp\; N^{m+2}\epsilon_N^{\,d-m}.
\end{equation}
The condition $\lambda_N\asymp 1$ is therefore equivalent to
$N^{m+2}\epsilon_N^{d-m}\asymp 1$, giving
$\epsilon_N\asymp N^{-(m+2)/(d-m)}$.
\end{proof}

\begin{corollary}[Unconditional planar Poisson limit]
\label{cor:unconditional-poisson-2d-main}
Assume $X_1,\dots,X_N\overset{\mathrm{i.i.d.}}{\sim}\mathrm{Unif}([0,1]^2)$
and $N^3\epsilon_N\to\tau\in(0,\infty)$. Then assumptions (A1), (A2$'$), and
(A3) all hold, and consequently
\begin{equation}
  W_N \xrightarrow{d} \operatorname{Poisson}(\lambda),
\end{equation}
with $d_{TV}(\mathcal{L}(W_N),\operatorname{Po}(\lambda_N))\le C/N$ for some
$C<\infty$ and all sufficiently large $N$, and $\lambda=c_{\mathrm{pl}}\tau/6$
where $c_{\mathrm{pl}}=2\,\mathbb{E}[\mathbf{1}_{G_\alpha}\,\ell_\alpha]>0$
and $\ell_\alpha=\mathcal{H}^1(L_\alpha\cap[0,1]^2)$ is the chord length.
\end{corollary}

\begin{proof}
Since the sampling law is uniform, Eq.~\eqref{eq:density-bounds-main} holds with
$f_{\min}=f_{\max}=1$. Assumption~(A1) is verified in
Proposition~\ref{prop:A1_verification_main}. Since $N^3\epsilon_N\to\tau$
implies $\epsilon_N\asymp N^{-3}$, Assumption~(A2$'$) is verified in
Proposition~\ref{prop:A2prime_2d} (Appendix~\ref{SM:A2prime_verification_2d}).

For Assumption~(A3), by Lemma~\ref{lem:pn-asymptotic-2d},
$p_N=c_{\mathrm{pl}}\epsilon_N+O(\epsilon_N^2)$, so
\begin{equation}
  \lambda_N = \binom{N}{3}\bigl(c_{\mathrm{pl}}\epsilon_N+O(\epsilon_N^2)\bigr).
\end{equation}
Since $\binom{N}{3}/N^3\to 1/6$ and $N^3\epsilon_N\to\tau$, and since
$N^3\epsilon_N^2=(N^3\epsilon_N)\cdot\epsilon_N\to 0$,
\begin{equation}
  \lambda_N \;\to\; c_{\mathrm{pl}}\tau/6 \;\in\; (0,\infty).
\end{equation}
Thus (A3) holds with $\lambda=c_{\mathrm{pl}}\tau/6$. The conclusion follows by
applying Theorem~\ref{thm:conditional-chen-stein-main}.
\end{proof}

\subsection{A necessary condition for the aggregate-overlap condition}

The following proposition gives a necessary condition on the pairs $(d,m)$
for which (A2$'$) can hold. The mechanism is geometric: a test point within
$\epsilon_N$ of one anchor lies within $\epsilon_N$ of every affine
subspace through that anchor.

\begin{proposition}[Necessary condition for (A2$'$)]
\label{prop:A2prime-obstruction}
Assume Eq.~\eqref{eq:density-bounds-main} and
$\epsilon_N\asymp N^{-(m+2)/(d-m)}$, the sparse scaling of
Corollary~\ref{cor:sparse-scaling-main}, and set
\begin{equation}
  e(d,m) := 2m+2-\frac{d(m+2)}{d-m}.
\end{equation}
Then there exists $c>0$, independent of $N$, such that for all
sufficiently large $N$,
\begin{equation}
  \sum_{\alpha\in\mathcal{I}_N}
  \sum_{\substack{\beta\in B_\alpha\\\beta\neq\alpha}}
  \mathbb{P}\!\left(E_\alpha^{(N)}\cap E_\beta^{(N)}\right)
  \;\ge\; c\,N^{e(d,m)}.
  \label{eq:A2prime-lower}
\end{equation}
Consequently, Assumption~(A2$'$) can hold only when
$d(m+1)\le m(2m+3)$, and the quantity $b_2$ in the proof of
Theorem~\ref{thm:conditional-chen-stein-main} tends to zero only when
$d<2(m+1)$.
\end{proposition}

\begin{proof}
\textit{Counting.} Fix indices $u<s$ with $s-u-1\ge 2m$, and two
disjoint $m$-element subsets $A,B\subset\{u+1,\dots,s-1\}$. Let
$\alpha$ and $\beta$ be the index-ordered tuples with index sets
$\{u\}\cup A\cup\{s\}$ and $\{u\}\cup B\cup\{s\}$. In both tuples,
$u$ is an anchor and $s$ is the test index. Moreover,
$\alpha\cap\beta=\{u,s\}$, so $\beta\in B_\alpha$ and $\beta\neq\alpha$.
There are at least $N^2/16$ pairs $(u,s)$ with $s-u\ge N/2$ for large
$N$, and for each of them $A$ and $B$ can be chosen among at least
$\lfloor N/2\rfloor-1$ intermediate indices. Hence the number of such
ordered pairs $(\alpha,\beta)$ is at least $c'N^{2m+2}$ for some
$c'>0$ and all sufficiently large $N$.

\textit{Probability.} Let $D:=\{|X_s-X_u|\le\epsilon_N\}$. Since
$X_u\in L_\alpha\cap L_\beta$, on $D$ both
$\operatorname{dist}(X_s,L_\alpha)\le\epsilon_N$ and
$\operatorname{dist}(X_s,L_\beta)\le\epsilon_N$ hold. Hence
$E_\alpha^{(N)}\cap E_\beta^{(N)}\supset G_\alpha\cap G_\beta\cap D$.
Conditionally on $X_u=x$, the events $G_\alpha$, $G_\beta$ and $D$
depend on the disjoint families $(X_a)_{a\in A}$, $(X_b)_{b\in B}$ and
$X_s$, and are therefore independent. Write
$\gamma(x):=\mathbb{P}(G_\alpha\mid X_u=x)$, which also equals
$\mathbb{P}(G_\beta\mid X_u=x)$. If $\gamma(x)>0$, then
$x\in[\rho,1-\rho]^d$; for $\epsilon_N<\rho$, the ball
$B(x,\epsilon_N)$ lies in $\Omega$, and
$\mathbb{P}(D\mid X_u=x)\ge f_{\min}\,\omega_d\,\epsilon_N^{d}$.
By Jensen's inequality and $\mathbb{P}(G_\alpha)\ge g_0$,
\begin{equation}
  \mathbb{P}\!\left(E_\alpha^{(N)}\cap E_\beta^{(N)}\right)
  \;\ge\; f_{\min}\,\omega_d\,\epsilon_N^{d}\,
          \mathbb{E}\!\left[\gamma(X_u)^2\right]
  \;\ge\; f_{\min}\,\omega_d\,g_0^2\,\epsilon_N^{d}.
\end{equation}

\textit{Conclusion.} Combining both parts with
$\epsilon_N\asymp N^{-(m+2)/(d-m)}$ gives
Eq.~\eqref{eq:A2prime-lower}. The inequality $e(d,m)\le -1$ is
equivalent to $d(m+1)\le m(2m+3)$, which is therefore necessary for
(A2$'$). The inequality $e(d,m)<0$ is equivalent to $d<2(m+1)$, and the
left-hand side of Eq.~\eqref{eq:A2prime-lower} equals $b_2$.
\end{proof}

\begin{remark}[Scope of Theorem~\ref{thm:conditional-chen-stein-main}]
\label{rem:scope-chen-stein}
For collinear triples ($m=1$), the condition $d(m+1)\le m(2m+3)$ is
$d\le 2$; for coplanar quadruples ($m=2$), it is $d\le 4$. For example,
$e(2,1)=-2$, $e(3,2)=-6$ and $e(4,2)=-2$. In the remaining cases,
Eq.~\eqref{eq:CS-bound-main} and $b_1=O(N^{-1})$ show that
$W_N\xrightarrow{d}\operatorname{Poisson}(\lambda)$ holds whenever
$b_2\to 0$, with
$d_{TV}(\mathcal{L}(W_N),\operatorname{Po}(\lambda_N))=O(N^{-1}+b_2)$.
For $(d,m)=(3,1)$, where $e(3,1)=-1/2$, this is a natural direction for
further work. Adding the separation condition
$\min_{0\le j\le m}|X_{i_{m+1}}-X_{i_j}|\ge\eta$ to the anchored event
removes the mechanism of Proposition~\ref{prop:A2prime-obstruction}
and offers a possible route to Poisson limits for all pairs $(d,m)$.
A pairwise form of this condition is applied to measured data in
Section~\ref{sec:real-example}.
\end{remark}

\section{Random Versus Structured-Mixture Sampling}
\label{sec:comparison-main}

The interpretive discussion of Section~\ref{sec:structured-sampling} is now
made rigorous. We prove that under an explicit structured-mixture model with
positive mass on an affine $m$-plane, minimal affine degeneracy probabilities
strictly exceed the continuous random baseline by a factor
$\epsilon_N^{-(d-m)}\to\infty$. Section~\ref{sec:noisy-structured} extends the
comparison to structured points with bounded measurement noise.

\subsection{Setup}

Fix integers $d\ge 2$ and $m\in\{1,\dots,d-1\}$, set $k:=m+2$, let
$\Omega=[0,1]^d$, let $\epsilon_N\downarrow 0$, and fix $\rho$ and $\eta$ as in
Section~\ref{sec:chen-stein}. The objects $L_\alpha$, $G_\alpha$,
$E_\alpha^{(N)}$, and $W_N$ are defined as in Section~\ref{sec:chen-stein},
but for an arbitrary collection $Z_1,\dots,Z_N\in\Omega$ in place of
i.i.d.\ samples:
\begin{align}
  L_\alpha(Z) &:= \operatorname{aff}(Z_{i_0},\dots,Z_{i_m}), \notag \\
  G_\alpha(Z) &:= \{V_m(Z_{i_0},\dots,Z_{i_m})\ge\eta\}
    \cap\{Z_{i_0},\dots,Z_{i_m}\in[\rho,1-\rho]^d\}, \notag \\
  E_\alpha^{(N)}(Z) &:= G_\alpha(Z)
    \cap\{\operatorname{dist}(Z_{i_{m+1}},L_\alpha(Z))\le\epsilon_N\},
  \label{eq:comparison-anchored-event-main}\\
  W_N(Z) &:= \sum_{\alpha\in\mathcal{I}_N}\mathbf{1}_{E_\alpha^{(N)}(Z)}. \notag
\end{align}

\paragraph{Random ambient model.}
Let $X_1,\dots,X_N$ be i.i.d.\ in $\Omega$ with density $f$ satisfying
\begin{equation}
  0 < f(x) \le f_{\max} < \infty \qquad\text{for all }x\in\Omega.
  \label{eq:comparison-random-density-main}
\end{equation}
The lower bound on $f$ is not required here; only $f_{\max}$ is used in
the random ambient estimate below.

\paragraph{Structured-mixture model.}
Fix an affine $m$-plane $M\subset\mathbb{R}^d$ with $M\cap\Omega\neq\varnothing$.
Let $\nu$ be a probability measure supported on $M\cap\Omega$ and $\mu$ an
arbitrary probability measure on $\Omega$. Fix a mixture weight
$\varrho\in(0,1]$, and let $Y_1,\dots,Y_N$ be i.i.d.\ with law
\begin{equation}
  \varrho\,\nu + (1-\varrho)\mu.
  \label{eq:comparison-structured-mixture-main}
\end{equation}
Assume there exist Borel sets $B_0,\dots,B_m\subset M\cap[\rho,1-\rho]^d$ such that
\begin{equation}
  \nu(B_j)>0 \qquad\text{for each }j=0,\dots,m,
  \label{eq:comparison-positive-mass-main}
\end{equation}
and such that for every choice of points $u_j\in B_j$,
\begin{equation}
  V_m(u_0,\dots,u_m)\ge\eta.
  \label{eq:comparison-anchor-separation-main}
\end{equation}

\subsection{Tube-volume lemma}

\begin{lemma}[Tube-volume upper bound]
\label{lem:tube-volume-upper-bound-main}
There exists $C_{\mathrm{tube}}=C_{\mathrm{tube}}(d,m)<\infty$ such that for
every affine subspace $L\subset\mathbb{R}^d$ of dimension $r\le m$ and every
$\epsilon\in(0,1]$,
\begin{equation}
  \mathrm{Vol}\bigl(\{x\in\Omega:\operatorname{dist}(x,L)\le\epsilon\}\bigr)
  \;\le\; C_{\mathrm{tube}}\,\epsilon^{\,d-r}
  \;\le\; C_{\mathrm{tube}}\,\epsilon^{\,d-m}.
\end{equation}
\end{lemma}

\begin{proof}
If the set $\{x\in\Omega:\operatorname{dist}(x,L)\le\epsilon\}$ is empty,
there is nothing to prove. Otherwise, fix a point $y$ in it, and apply a rigid
motion that maps $L$ onto $\mathbb{R}^r\times\{0\}$ and the orthogonal
projection of $y$ onto $L$ to the origin. Rigid motions preserve volume. After
this motion, $|y|=\operatorname{dist}(y,L)\le\epsilon\le 1$, and since
$\Omega$ has diameter $\sqrt{d}$, the image of $\Omega$ lies in
$B(0,\sqrt{d}+1)$. Hence the image of the set satisfies
\begin{equation}
  \{x\in B(0,\sqrt{d}+1):\operatorname{dist}(x,\mathbb{R}^r\times\{0\})\le\epsilon\}
  \subset [-\sqrt{d}-1,\sqrt{d}+1]^r\times B_{d-r}(0,\epsilon),
\end{equation}
giving volume at most $(2\sqrt{d}+2)^r\omega_{d-r}\epsilon^{d-r}$. Since
$r\le m$ and $\epsilon\le 1$, we have $\epsilon^{d-r}\le\epsilon^{d-m}$, and
the bound follows with
$C_{\mathrm{tube}}:=(2\sqrt{d}+2)^m\max_{0\le r\le m}\pi^{(d-r)/2}/\Gamma((d-r)/2+1)$.
\end{proof}

\subsection{Comparison theorem}

\begin{theorem}[Random vs.\ structured-mixture comparison]
\label{thm:comparison-random-vs-structured-main}
Under the models above, there exist constants
$C_{\mathrm{rand}}<\infty$ and $c_{\mathrm{str}}>0$ such that for every
$N$ and every $\alpha\in\mathcal{I}_N$,
\begin{align}
  \mathbb{P}\!\left(E_\alpha^{(N)}(X)\right)
    &\le C_{\mathrm{rand}}\,\epsilon_N^{\,d-m},
    \label{eq:random-upper-main} \\
  \mathbb{P}\!\left(E_\alpha^{(N)}(Y)\right)
    &\ge c_{\mathrm{str}}.
    \label{eq:structured-lower-main}
\end{align}
Consequently,
\begin{equation}
  \frac{\mathbb{E}[W_N(Y)]}{\mathbb{E}[W_N(X)]}
  \;\ge\;
  \frac{c_{\mathrm{str}}}{C_{\mathrm{rand}}\,\epsilon_N^{\,d-m}}
  \;\to\; \infty
  \qquad\text{as } \epsilon_N\to 0.
  \label{eq:expected-count-comparison-main}
\end{equation}
\end{theorem}

\begin{proof}
\medskip\noindent
\textbf{Step 1: Random ambient model.}
Fix $\alpha=(i_0,\dots,i_{m+1})\in\mathcal{I}_N$ and condition on the anchor
points $X_{i_0},\dots,X_{i_m}$. On $G_\alpha(X)$, the simplex volume is at
least $\eta>0$, so $L_\alpha(X)=\operatorname{aff}(X_{i_0},\dots,X_{i_m})$
has dimension exactly $m$. By the density bound $f\le f_{\max}$ and
Lemma~\ref{lem:tube-volume-upper-bound-main},
\begin{align*}
  \mathbb{P}\!\left(E_\alpha^{(N)}(X)\mid X_{i_0},\dots,X_{i_m}\right)
  &= \mathbf{1}_{G_\alpha(X)}\,
     \mathbb{P}\!\left(\operatorname{dist}(X_{i_{m+1}},L_\alpha(X))\le\epsilon_N
     \mid X_{i_0},\dots,X_{i_m}\right) \\
  &\le f_{\max}\,\mathrm{Vol}\!\bigl(
     \{x\in\Omega:\operatorname{dist}(x,L_\alpha(X))\le\epsilon_N\}\bigr) \\
  &\le f_{\max}\,C_{\mathrm{tube}}\,\epsilon_N^{\,d-m}.
\end{align*}
Taking expectation gives Eq.~\eqref{eq:random-upper-main} with
$C_{\mathrm{rand}}:=f_{\max}C_{\mathrm{tube}}$.

\medskip\noindent
\textbf{Step 2: Structured-mixture model.}
Define
\begin{equation}
  F_\alpha := \{Y_{i_0}\in B_0,\dots,Y_{i_m}\in B_m\}
              \cap\{Y_{i_{m+1}}\in M\cap\Omega
              \text{ via the }\varrho\nu\text{-component}\}.
\end{equation}
Writing $C_j$ for the event that $Y_{i_j}$ is drawn from the $\varrho\nu$
component with $Y_{i_j}\in B_j$ (for $j=0,\dots,m$) and $C_{m+1}$ for the
event that $Y_{i_{m+1}}$ is drawn from the $\varrho\nu$ component, we have
$F_\alpha=C_0\cap\cdots\cap C_{m+1}$. By i.i.d.\ sampling,
\begin{equation}
  \mathbb{P}(F_\alpha)
  = \varrho^{m+2}\prod_{j=0}^{m}\nu(B_j)
  =: c_{\mathrm{str}} > 0.
\end{equation}
On $F_\alpha$, the anchor points $Y_{i_0},\dots,Y_{i_m}$ lie in
$M\cap[\rho,1-\rho]^d$ and satisfy $V_m(Y_{i_0},\dots,Y_{i_m})\ge\eta$ by the
anchor-separation condition, so $G_\alpha(Y)$ holds and
$L_\alpha(Y)=\operatorname{aff}(Y_{i_0},\dots,Y_{i_m})=M$;
and $Y_{i_{m+1}}\in M\cap\Omega$, so
$\operatorname{dist}(Y_{i_{m+1}},L_\alpha(Y))=\operatorname{dist}(Y_{i_{m+1}},M)=0\le\epsilon_N$.
Both conditions of $E_\alpha^{(N)}(Y)$ hold on $F_\alpha$, so
$F_\alpha\subset E_\alpha^{(N)}(Y)$ and therefore
\begin{equation}
  \mathbb{P}\!\left(E_\alpha^{(N)}(Y)\right)
  \;\ge\; \mathbb{P}(F_\alpha) = c_{\mathrm{str}},
\end{equation}
proving Eq.~\eqref{eq:structured-lower-main}.

\medskip\noindent
\textbf{Step 3: Comparison of expected counts.}
Since all ordered $k$-tuples have the same probability under each i.i.d.\
model,
\begin{equation}
  \mathbb{E}[W_N(X)] = |\mathcal{I}_N|\,\mathbb{P}(E_\alpha^{(N)}(X)),
  \qquad
  \mathbb{E}[W_N(Y)] = |\mathcal{I}_N|\,\mathbb{P}(E_\alpha^{(N)}(Y)).
\end{equation}
Combining with Eq.~\eqref{eq:random-upper-main} and Eq.~\eqref{eq:structured-lower-main},
\begin{equation}
  \mathbb{E}[W_N(Y)]
  = |\mathcal{I}_N|\,\mathbb{P}(E_\alpha^{(N)}(Y))
  \;\ge\; |\mathcal{I}_N|\,c_{\mathrm{str}}
  \;\ge\; \frac{c_{\mathrm{str}}}{C_{\mathrm{rand}}\,\epsilon_N^{\,d-m}}
          \,\mathbb{E}[W_N(X)],
\end{equation}
which is Eq.~\eqref{eq:expected-count-comparison-main}. The ratio tends to
$+\infty$ as $\epsilon_N\to 0$ since $c_{\mathrm{str}}>0$ and
$C_{\mathrm{rand}}<\infty$.
\end{proof}

\begin{corollary}[Structured-mixture dominance in the sparse regime]
\label{cor:comparison-sparse-main}
In the sparse random regime $\epsilon_N\asymp N^{-(m+2)/(d-m)}$,
\begin{equation}
  \mathbb{E}[W_N(X)] = O(1),
\end{equation}
whereas
\begin{equation}
  \mathbb{E}[W_N(Y)] \;\ge\; c_{\mathrm{str}}\binom{N}{m+2} \;\asymp\; N^{m+2}.
\end{equation}
Hence the structured expected count exceeds the random expected count by a
polynomial factor of order $N^{m+2}$.
\end{corollary}

\begin{proof}
From Eq.~\eqref{eq:random-upper-main} and $|\mathcal{I}_N|\asymp N^{m+2}$,
\begin{equation}
  \mathbb{E}[W_N(X)]
  = |\mathcal{I}_N|\,\mathbb{P}(E_\alpha^{(N)}(X))
  \;\le\; C_{\mathrm{rand}}\,|\mathcal{I}_N|\,\epsilon_N^{\,d-m}
  \;\asymp\; N^{m+2}\epsilon_N^{\,d-m},
\end{equation}
so under $\epsilon_N\asymp N^{-(m+2)/(d-m)}$, we obtain
$\mathbb{E}[W_N(X)]=O(1)$. By
Theorem~\ref{thm:comparison-random-vs-structured-main},
$\mathbb{P}(E_\alpha^{(N)}(Y))\ge c_{\mathrm{str}}$, hence
\begin{equation}
  \mathbb{E}[W_N(Y)]
  = |\mathcal{I}_N|\,\mathbb{P}(E_\alpha^{(N)}(Y))
  \;\ge\; c_{\mathrm{str}}\,|\mathcal{I}_N|
  = c_{\mathrm{str}}\binom{N}{m+2}
  \;\asymp\; N^{m+2}. \qedhere
\end{equation}
\end{proof}

\subsection{Noisy structured sampling}
\label{sec:noisy-structured}

The structured-mixture model above places structured points exactly on $M$,
so that minimal affine degeneracies occur with probability bounded below
independently of $\epsilon_N$. In acquired data, structured points carry
measurement noise. We therefore consider a noisy version of the model, in
which structured points lie within distance $\sigma$ of $M$, and show that the
amplification relative to ambient sampling is then of exact order
$\sigma^{-(d-m)}$.

Let $D_M$ denote the direction space of $M$ and $D_M^{\perp}$ its orthogonal
complement, of dimension $d-m$. Assume that $\nu$ has a density $g\le g_{\max}$
with respect to $m$-dimensional Hausdorff measure on $M\cap\Omega$. Let $V$ be
a random vector in $D_M^{\perp}$ with density $h$ with respect to
$(d-m)$-dimensional Lebesgue measure on $D_M^{\perp}$ such that
\begin{equation}
  h_{\min}\,\mathbf{1}_{\{|v|\le 1\}}\;\le\; h(v)\;\le\; h_{\max}\,\mathbf{1}_{\{|v|\le 1\}}
  \label{eq:noise-density}
\end{equation}
for constants $0<h_{\min}\le h_{\max}<\infty$. For $\sigma\in(0,1]$, let
$\nu_\sigma$ denote the law of $U+\sigma V$, where $U\sim\nu$ is independent of
$V$, and let $Y_1^\sigma,\dots,Y_N^\sigma$ be i.i.d.\ with law
\begin{equation}
  \varrho\,\nu_\sigma + (1-\varrho)\mu,
  \label{eq:noisy-mixture}
\end{equation}
where $\varrho\in(0,1]$ and $\mu$ has a density bounded by $f_{\max}$ on
$\Omega$. Points drawn from $\nu_\sigma$ may lie slightly outside $\Omega$; the
definitions in Eq.~\eqref{eq:comparison-anchored-event-main} apply verbatim to
points of $\mathbb{R}^d$. Finally, assume that there exist Borel sets
$B_0,\dots,B_m\subset M\cap[2\rho,1-2\rho]^d$ with $\nu(B_j)>0$ for each $j$,
such that $V_m(u_0,\dots,u_m)\ge 2\eta$ for every choice $u_j\in B_j$.

\begin{theorem}[Noisy structured sampling]
\label{thm:noisy-structured}
Under the assumptions above, there exist $\sigma_0\in(0,1]$ and constants
$0<c_{\mathrm{noisy}}\le C_{\mathrm{noisy}}<\infty$, independent of $N$,
$\sigma$ and $\epsilon_N$, such that, for every $\sigma\in(0,\sigma_0]$, every
$\epsilon_N\in(0,1]$ and every $\alpha\in\mathcal{I}_N$,
\begin{equation}
  \mathbb{P}\!\left(E_\alpha^{(N)}(Y^\sigma)\right)
  \;\le\; C_{\mathrm{noisy}}\Bigl(\frac{\epsilon_N}{\sigma}\Bigr)^{d-m},
  \label{eq:noisy-upper}
\end{equation}
and, if in addition $\epsilon_N\le\sigma/8$,
\begin{equation}
  \mathbb{P}\!\left(E_\alpha^{(N)}(Y^\sigma)\right)
  \;\ge\; c_{\mathrm{noisy}}\Bigl(\frac{\epsilon_N}{\sigma}\Bigr)^{d-m}.
  \label{eq:noisy-lower}
\end{equation}
Consequently, if the ambient density $f$ of Eq.~\eqref{eq:comparison-random-density-main}
also satisfies Eq.~\eqref{eq:density-bounds-main}, there exist constants
$0<c'\le C'<\infty$ such that, for all sufficiently large $N$ and all
$\sigma\in[8\epsilon_N,\sigma_0]$,
\begin{equation}
  c'\,\sigma^{-(d-m)}
  \;\le\;
  \frac{\mathbb{E}[W_N(Y^\sigma)]}{\mathbb{E}[W_N(X)]}
  \;\le\;
  C'\,\sigma^{-(d-m)}.
  \label{eq:noisy-ratio}
\end{equation}
\end{theorem}

\begin{proof}
\textbf{Step 1: Upper bound.}
Fix $\alpha$. The test point $Y^\sigma_{i_{m+1}}$ is independent of the
anchors. Writing $y=p+q$ with $p\in M$ and $q\in D_M^{\perp}$, the law
$\nu_\sigma$ has density $g(p)\,h(q/\sigma)\,\sigma^{-(d-m)}\le
g_{\max}h_{\max}\sigma^{-(d-m)}$, supported in $[-1,2]^d$ since $\sigma\le 1$.
Hence the law of $Y^\sigma_{i_{m+1}}$ has density at most
$(f_{\max}+g_{\max}h_{\max})\sigma^{-(d-m)}$, supported in $[-1,2]^d$. On
$G_\alpha(Y^\sigma)$, the affine hull $L_\alpha(Y^\sigma)$ has dimension $m$.
Applying Lemma~\ref{lem:tube-volume-upper-bound-main} after the affine map
$x\mapsto(x+(1,\dots,1))/3$, which sends $[-1,2]^d$ onto $\Omega$, gives
$\mathrm{Vol}(\{x\in[-1,2]^d:\operatorname{dist}(x,L)\le\epsilon\})
\le 3^d C_{\mathrm{tube}}\,\epsilon^{d-m}$ for every affine $m$-plane $L$ and
$\epsilon\in(0,1]$. Conditioning on the anchors yields
Eq.~\eqref{eq:noisy-upper} with
$C_{\mathrm{noisy}}:=3^dC_{\mathrm{tube}}(f_{\max}+g_{\max}h_{\max})$.

\medskip\noindent
\textbf{Step 2: Two geometric estimates.}
Let $V_{\max}$ denote the largest $m$-dimensional volume of a simplex with
vertices in $[-2,3]^d$, and set $K:=(m+1)V_{\max}/(2\eta)$ and
$\Theta:=2mV_{\max}/\eta$. Let $u_j\in B_j$ and $y_j\in\mathbb{R}^d$ with
$|y_j-u_j|\le\tau\le 1$ for $j=0,\dots,m$, and assume
$V_m(y_0,\dots,y_m)\ge\eta$. Write $L:=\operatorname{aff}(y_0,\dots,y_m)$ and
let $D_L$ denote its direction space. Then:
\begin{enumerate}
\item[(a)] $\operatorname{dist}(x,L)\le K\tau$ for every $x\in M\cap\Omega$;
\item[(b)] $|P_{D_L}v|\le\Theta\tau|v|$ for every $v\in D_M^{\perp}$, where
  $P_{D_L}$ denotes the orthogonal projection onto $D_L$.
\end{enumerate}
For (a), since $V_m(u_0,\dots,u_m)\ge 2\eta$, we have
$M=\operatorname{aff}(u_0,\dots,u_m)$, and $x=\sum_j\lambda_ju_j$ with
$\sum_j\lambda_j=1$, where $|\lambda_j|$ is the ratio of the $m$-dimensional
volume of the simplex obtained by replacing $u_j$ with $x$ to
$V_m(u_0,\dots,u_m)$. Hence $|\lambda_j|\le V_{\max}/(2\eta)$, and the point
$\sum_j\lambda_jy_j\in L$ lies within $\sum_j|\lambda_j|\tau\le K\tau$ of $x$.
For (b), let $w\in D_L$ be a unit vector. The same volume-ratio argument,
applied to the simplex $y_0,\dots,y_m$ and the point $y_0+w\in[-2,3]^d$, gives
$w=\sum_{j=1}^m b_j(y_j-y_0)$ with $|b_j|\le V_{\max}/\eta$. The vector
$\widetilde w:=\sum_{j=1}^m b_j(u_j-u_0)$ lies in $D_M$ and satisfies
$|w-\widetilde w|\le 2\tau\sum_j|b_j|\le\Theta\tau$. For $v\in D_M^{\perp}$,
this gives $\langle v,w\rangle=\langle v,w-\widetilde w\rangle\le\Theta\tau|v|$,
and taking the supremum over unit vectors $w\in D_L$ proves (b).

\medskip\noindent
\textbf{Step 3: Lower bound.}
Since $V_m$ is uniformly continuous on $([-1,2]^d)^{m+1}$, there exists
$\tau_0\in(0,1]$ such that $|V_m(y_0,\dots,y_m)-V_m(u_0,\dots,u_m)|\le\eta$
whenever $\max_j|y_j-u_j|\le\tau_0$. Set
$\kappa:=\min\{1,1/(8K),1/(2\Theta)\}$ and $\sigma_0:=\min\{1,\rho,\tau_0\}$.
Fix $\sigma\in(0,\sigma_0]$, $\epsilon_N\le\sigma/8$ and $\alpha$. Let
$F_\alpha$ be the event that, for $j=0,\dots,m$, the point $Y^\sigma_{i_j}$ is
drawn from the $\varrho\nu_\sigma$-component as $U_j+\sigma V_j$ with
$U_j\in B_j$ and $|V_j|\le\kappa$, and that $Y^\sigma_{i_{m+1}}$ is drawn from
the $\varrho\nu_\sigma$-component as $U_t+\sigma V_t$. By
Eq.~\eqref{eq:noise-density},
\begin{equation}
  \mathbb{P}(F_\alpha)\;\ge\;\varrho\prod_{j=0}^{m}
  \bigl(\varrho\,\nu(B_j)\,h_{\min}\,\omega_{d-m}\kappa^{d-m}\bigr).
\end{equation}
On $F_\alpha$, $\tau:=\kappa\sigma$ satisfies $\tau\le\min\{\rho,\tau_0\}$, so
the anchor points lie in $[\rho,1-\rho]^d$ and satisfy
$V_m\ge 2\eta-\eta=\eta$; thus $G_\alpha(Y^\sigma)$ holds. Let
$L:=L_\alpha(Y^\sigma)$, let $o$ denote the component of
$U_t-Y^\sigma_{i_0}$ orthogonal to $D_L$, and let
$A:D_M^{\perp}\to D_L^{\perp}$ denote the restriction of the orthogonal
projection onto $D_L^{\perp}$. Then
$\operatorname{dist}(Y^\sigma_{i_{m+1}},L)=|o+\sigma AV_t|$, and
$|o|=\operatorname{dist}(U_t,L)\le K\kappa\sigma\le\sigma/8$ by (a). By (b),
$|Av|\ge(1-\Theta\kappa\sigma)|v|\ge|v|/2$, so $A$ is invertible with
$\|A^{-1}\|\le 2$; moreover $|\det A|\le 1$, since $A$ is a restriction of an
orthogonal projection. Hence the set
\begin{equation}
  S:=\{v\in D_M^{\perp}:|o+\sigma Av|\le\epsilon_N\}
\end{equation}
is the preimage under $A$ of a ball of radius $\epsilon_N/\sigma$, so its
volume is at least $\omega_{d-m}(\epsilon_N/\sigma)^{d-m}$, and it is
contained in the ball of radius $2(|o|+\epsilon_N)/\sigma\le 1/2$. Since $V_t$
is independent of the anchors and of $U_t$, Eq.~\eqref{eq:noise-density}
gives $\mathbb{P}(V_t\in S\mid\text{anchors},U_t)\ge
h_{\min}\,\omega_{d-m}(\epsilon_N/\sigma)^{d-m}$ on $F_\alpha$. Therefore
Eq.~\eqref{eq:noisy-lower} holds with
$c_{\mathrm{noisy}}:=\varrho\,h_{\min}\,\omega_{d-m}\prod_{j=0}^{m}
(\varrho\,\nu(B_j)\,h_{\min}\,\omega_{d-m}\kappa^{d-m})$.

\medskip\noindent
\textbf{Step 4: Comparison.}
All tuples in $\mathcal{I}_N$ have the same probability under each i.i.d.\
model, so the ratio in Eq.~\eqref{eq:noisy-ratio} equals
$\mathbb{P}(E_\alpha^{(N)}(Y^\sigma))/\mathbb{P}(E_\alpha^{(N)}(X))$. By
Eq.~\eqref{eq:random-upper-main} and
Proposition~\ref{prop:A1_verification_main},
$c_1\epsilon_N^{d-m}\le\mathbb{P}(E_\alpha^{(N)}(X))\le
C_{\mathrm{rand}}\epsilon_N^{d-m}$ for all sufficiently large $N$. Combining
these bounds with Eqs.~\eqref{eq:noisy-upper} and~\eqref{eq:noisy-lower} gives
Eq.~\eqref{eq:noisy-ratio} with $c':=c_{\mathrm{noisy}}/C_{\mathrm{rand}}$ and
$C':=C_{\mathrm{noisy}}/c_1$.
\end{proof}

\begin{remark}[Interpretation of Theorem~\ref{thm:noisy-structured}]
\label{rem:noisy-structured}
The amplification factor in Eq.~\eqref{eq:noisy-ratio} is determined by the
noise level $\sigma$ and does not depend on the tolerance $\epsilon_N$. At
$\sigma=8\epsilon_N$, the bounds reproduce the order $\epsilon_N^{-(d-m)}$ of
Theorem~\ref{thm:comparison-random-vs-structured-main}, and for $\sigma$ of
order one they reduce to the order of the ambient baseline. The theorem thus
interpolates between exact structure and unstructured sampling. Bounded noise
is assumed for simplicity; it includes, for example, noise uniformly
distributed in a ball of radius $\sigma$ normal to $M$.
\end{remark}

\section{Quantization-Induced Exact Incidences}
\label{sec:quantization}

Under continuous sampling, exact collinearity and exact coplanarity have
probability zero, and Corollary~\ref{cor:3d-minimal-affine} gives the sparse
scaling of the corresponding approximate degeneracies in three dimensions.
This section shows that coordinatewise lattice quantization creates exact
incidences at polynomial rates. Section~\ref{sec:quantization-theorem} treats
collinear triples in two dimensions and determines their expected count with
a sharp constant, in agreement with the classical enumeration of Guy and
Kelly~\cite{GuyKelly1968}. Section~\ref{sec:quantization-3d-main} determines the
expected count of collinear triples in three dimensions with a sharp constant
and gives a lower bound for coplanar quadruples based on coordinate planes. A
sharp count for coplanar quadruples would require lattice-point estimates on
general plane sections and is not attempted here.

\subsection{Two-dimensional quantization}
\label{sec:quantization-theorem}
\label{sec:quantization-main}

We analyze a stochastic quantization model in two dimensions.

\paragraph{Setup.}
Let $M\ge 2$ be an integer, the number of grid cells per axis (unrelated to
the affine subspace $M$ of Sections~\ref{sec:definitions}--\ref{sec:comparison-main}),
set $\Delta:=1/M$, and let
\begin{equation}
  X_1,\dots,X_N \overset{\mathrm{i.i.d.}}{\sim} \mathrm{Unif}([0,1)^2).
\end{equation}
Define the coordinatewise quantization map
\begin{equation}
  Q_\Delta(x_1,x_2)
  := \bigl(\Delta\lfloor x_1/\Delta\rfloor,\,\Delta\lfloor x_2/\Delta\rfloor\bigr),
\end{equation}
and set $Y_i:=Q_\Delta(X_i)$. Define the strict quantized collinearity count
\begin{equation}
  W_{N,\mathrm{str}}^{(\Delta)}
  := \sum_{(i,j,k)\in\mathcal{J}_N}
      \mathbf{1}_{\{Y_i,Y_j,Y_k\text{ are pairwise distinct and exactly collinear}\}},
\end{equation}
and the anchored continuous $\epsilon$-collinearity count
\begin{equation}
  W_N^{\mathrm{cont}}(\epsilon)
  := \sum_{(i,j,k)\in\mathcal{J}_N}
     \mathbf{1}_{\{\operatorname{dist}(X_k,\operatorname{aff}(X_i,X_j))\le\epsilon\}},
\end{equation}
where $\mathcal{J}_N$ denotes the set of all ordered triples $(i,j,k)$ of
distinct indices.

\begin{theorem}[Quantization-Induced Collinearity]
\label{thm:quantization-2d-main}
Let $W_{N,\mathrm{str}}^{(\Delta)}$ denote the number of ordered triples
$(i,j,k)$ with distinct indices such that $Y_i,Y_j,Y_k$ are pairwise distinct
and exactly collinear. Then there exists a constant $c_{\mathrm{q}}>0$,
independent of $N$ and $\Delta$, such that for all $N\ge 3$ and all
sufficiently small $\Delta$,
\begin{equation}
  \mathbb{E}[W_{N,\mathrm{str}}^{(\Delta)}]
  \;\ge\; c_{\mathrm{q}}\,N^3\Delta^2\log(1/\Delta).
\end{equation}
Moreover, exact collinear triples occur with probability zero in the
underlying continuous model. If $W_N^{\mathrm{cont}}(\epsilon)$ denotes the
number of ordered anchored $\epsilon$-collinear triples among the unquantized points
$X_1,\dots,X_N$, then there exists $C_{\mathrm{cont}}<\infty$ such that
\begin{equation}
  \mathbb{E}[W_N^{\mathrm{cont}}(\epsilon)]
  \;\le\; C_{\mathrm{cont}}\,N^3\epsilon.
\end{equation}
Consequently,
\begin{equation}
  \frac{\mathbb{E}[W_{N,\mathrm{str}}^{(\Delta)}]}
       {\mathbb{E}[W_N^{\mathrm{cont}}(\epsilon)]}
  \;\ge\; \frac{c_{\mathrm{q}}}{C_{\mathrm{cont}}}\,
          \frac{\Delta^2\log(1/\Delta)}{\epsilon}.
\end{equation}
In particular, whenever $\epsilon\le\Delta^2$, stochastic quantization
amplifies collinear degeneracies by at least a logarithmic factor relative to
the continuous random model.
\end{theorem}

The proof uses two lemmas and the exact count of
Proposition~\ref{prop:quantization-2d-exact} below.

\begin{lemma}[Uniformity of quantized samples]
\label{lem:quantized-uniform-main}
Let $G_M:=\{0,1,\dots,M-1\}^2$. The scaled variable
$\widetilde{Y}_i:=\Delta^{-1}Y_i$ is uniformly distributed on $G_M$:
$\mathbb{P}(\widetilde{Y}_i=g) = M^{-2}$ for every $g\in G_M$.
\end{lemma}
\begin{proof}
For $g=(u,v)\in G_M$, $\{\widetilde{Y}_i=g\} = \{X_i\in[u/M,(u+1)/M)\times[v/M,(v+1)/M)\}$,
which has probability $M^{-2}$ under $X_i\sim\mathrm{Unif}([0,1)^2)$.
\end{proof}

\begin{lemma}[Totient sum lower bound]
\label{lem:totient-log-main}
There exist $c_\phi>0$ and $R_0\ge 2$ such that
$\sum_{n=1}^{R}\varphi(n)/n^2 \ge c_\phi\log R$ for all $R\ge R_0$.
\end{lemma}
\begin{proof}
Using $\varphi(n)/n=\sum_{d\mid n}\mu(d)/d$ and $\sum_{m\le x}1/m=\log x+O(1)$,
\begin{equation}
  \sum_{n\le R}\frac{\varphi(n)}{n^2}
  = \frac{1}{\zeta(2)}\log R + O(1),
\end{equation}
since $\sum_{d=1}^\infty\mu(d)/d^2=1/\zeta(2)=6/\pi^2>0$ and
$\sum_{d=1}^\infty(\log d)/d^2<\infty$. The bound follows for all sufficiently
large $R$.
\end{proof}

\begin{proof}[Proof of Theorem~\ref{thm:quantization-2d-main}]
By Lemma~\ref{lem:quantized-uniform-main}, each $\widetilde{Y}_i$ is uniform on
$G_M$ and $\widetilde{Y}_1,\dots,\widetilde{Y}_N$ are independent. For any
ordered triple $(g_1,g_2,g_3)\in G_M^3$ of distinct points,
$\mathbb{P}(\widetilde{Y}_i=g_1,\widetilde{Y}_j=g_2,\widetilde{Y}_k=g_3)=M^{-6}$.
Summing over the $T_M$ ordered collinear triples of pairwise distinct grid
points, and writing $(N)_r:=N(N-1)\cdots(N-r+1)$ for the falling factorial,
\begin{equation}
  \mathbb{E}[W_{N,\mathrm{str}}^{(\Delta)}]
  = (N)_3\,\frac{T_M}{M^6}.
  \label{eq:quantized-expectation-identity}
\end{equation}
By Eq.~\eqref{eq:TM-asymptotic} of Proposition~\ref{prop:quantization-2d-exact},
$T_M\ge(9/\pi^2)M^4\log M$ for all sufficiently large $M$. Since
$(N)_3\ge N^3/27$ for $N\ge 3$, substituting $M=1/\Delta$ and setting
$c_{\mathrm{q}}:=1/(3\pi^2)$ gives
$\mathbb{E}[W_{N,\mathrm{str}}^{(\Delta)}]\ge c_{\mathrm{q}}\,N^3\Delta^2\log(1/\Delta)$.
The upper bound $\mathbb{E}[W_N^{\mathrm{cont}}(\epsilon)]\le C_{\mathrm{cont}}\,N^3\epsilon$
follows since the $\epsilon$-tube of the line $\operatorname{aff}(X_i,X_j)$ in
$[0,1)^2$ has area at most $(2\sqrt{2}+\pi)\epsilon$, and exact collinearity in
the continuous model has probability zero. The ratio bound follows directly.
\end{proof}

The lower bound of Theorem~\ref{thm:quantization-2d-main} is sharp. The
following proposition evaluates $T_M$ exactly and identifies the limiting
constant.

\begin{proposition}[Exact lattice count and sharp constant]
\label{prop:quantization-2d-exact}
For integers $M\ge 2$ and $1\le d\le M-1$, set
\begin{equation}
  S_d:=\sum_{\substack{x\in d\mathbb{Z}\\ |x|<M}}(M-|x|).
\end{equation}
Then the number $T_M$ of ordered triples of distinct collinear points in
$G_M$ satisfies
\begin{equation}
  T_M = 3\sum_{d=2}^{M-1}\varphi(d)\,\bigl(S_d^2-M^2\bigr)
  \label{eq:TM-exact}
\end{equation}
and
\begin{equation}
  T_M = \frac{18}{\pi^2}\,M^4\log M + O(M^4)
  \qquad (M\to\infty).
  \label{eq:TM-asymptotic}
\end{equation}
Consequently, uniformly in $N\ge 3$,
\begin{equation}
  \mathbb{E}[W_{N,\mathrm{str}}^{(\Delta)}]
  = \frac{18}{\pi^2}\,(N)_3\,\Delta^2\log(1/\Delta)
    + O\bigl((N)_3\,\Delta^2\bigr)
  \qquad (\Delta\to 0).
  \label{eq:quantized-sharp-asymptotic}
\end{equation}
\end{proposition}

\begin{proof}
For $v=(v_1,v_2)\in\mathbb{Z}^2\setminus\{0\}$, write
$g(v):=\gcd(|v_1|,|v_2|)$ and
\begin{equation}
  w(v):=\max\{M-|v_1|,0\}\,\max\{M-|v_2|,0\}.
\end{equation}
Then $w(v)$ is the number of ordered pairs $(a,b)\in G_M^2$ with $b-a=v$, and the segment $[a,b]$
contains exactly $g(v)-1$ lattice points in its relative interior. Every set
of three distinct collinear points of $G_M$ consists of two extreme points
and one interior point of the segment joining them. Hence the number of such
sets is $\tfrac12\sum_{v\neq 0}w(v)\bigl(g(v)-1\bigr)$, and
\begin{equation}
  T_M = 3\sum_{v\neq 0} w(v)\bigl(g(v)-1\bigr).
  \label{eq:TM-gcd-sum}
\end{equation}
By $g(v)=\sum_{d\mid g(v)}\varphi(d)$, the equivalence
$d\mid g(v)\iff v\in d\mathbb{Z}^2$, and the fact that $w(v)=0$ for every
$v\in d\mathbb{Z}^2\setminus\{0\}$ with $d\ge M$,
\begin{equation}
  \sum_{v\neq 0}w(v)\,g(v)
  = \sum_{d=1}^{M-1}\varphi(d)\sum_{v\in d\mathbb{Z}^2\setminus\{0\}}w(v)
  = \sum_{d=1}^{M-1}\varphi(d)\bigl(S_d^2-M^2\bigr),
\end{equation}
since $w$ factorizes over the two coordinates and $w(0)=M^2$. Since
$S_1=M^2$, the term $d=1$ equals $\sum_{v\neq 0}w(v)=S_1^2-M^2$, and
Eq.~\eqref{eq:TM-exact} follows.

For the asymptotics, fix $1\le d\le M-1$ and write
$J:=\lfloor (M-1)/d\rfloor$ and $c:=M/d-J\in(0,1]$. A direct summation gives
\begin{equation}
  S_d = M+2\sum_{j=1}^{J}(M-jd) = \frac{M^2}{d}+d\,c\,(1-c),
\end{equation}
so that $0\le S_d-M^2/d\le d/4<M/4$. Hence $S_d^2-M^2=M^4/d^2+r_d$ with
$|r_d|\le M^2$, and
\begin{equation}
  T_M = 3M^4\sum_{d=2}^{M-1}\frac{\varphi(d)}{d^2}
        + 3\sum_{d=2}^{M-1}\varphi(d)\,r_d .
\end{equation}
The second sum is bounded in absolute value by
$3M^2\sum_{d<M}\varphi(d)\le \tfrac32 M^4$. The estimate established in the
proof of Lemma~\ref{lem:totient-log-main} gives
$\sum_{d\le R}\varphi(d)/d^2=(6/\pi^2)\log R+O(1)$; with $R=M-1$, this
yields Eq.~\eqref{eq:TM-asymptotic}. Finally, the identity
$\mathbb{E}[W_{N,\mathrm{str}}^{(\Delta)}]=(N)_3T_M/M^6$ of
Eq.~\eqref{eq:quantized-expectation-identity}, together with
Eq.~\eqref{eq:TM-asymptotic} and $M=1/\Delta$, gives
Eq.~\eqref{eq:quantized-sharp-asymptotic}.
\end{proof}

\begin{figure}[t]
\centering
\includegraphics[width=0.95\columnwidth]{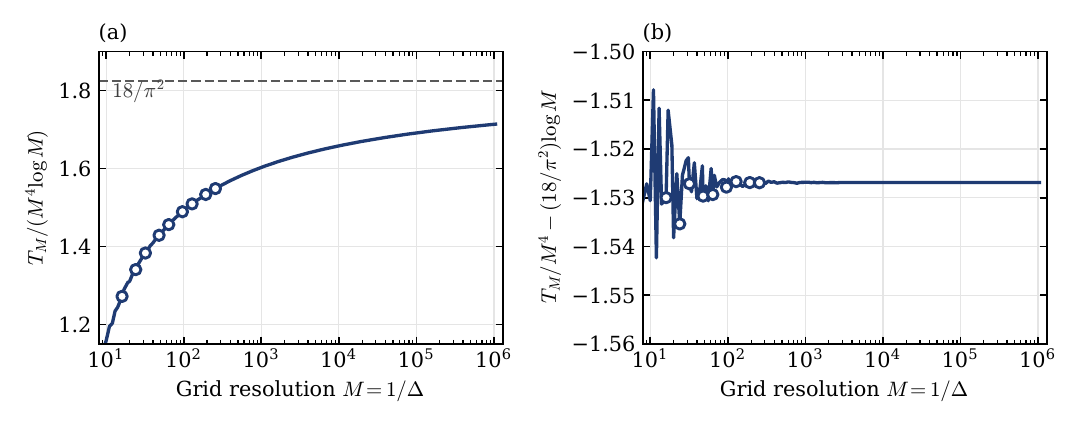}
\caption{Exact evaluation of the two-dimensional quantization count via
Eq.~\eqref{eq:TM-exact}. (a)~Normalized count
$T_M/(M^4\log M)=\mathbb{E}[W_{N,\mathrm{str}}^{(\Delta)}]/((N)_3\Delta^2\log(1/\Delta))$,
which is independent of $N$, as a function of $M=1/\Delta$. The dashed line
marks the limiting constant $18/\pi^2$ of
Proposition~\ref{prop:quantization-2d-exact}. (b)~Second-order term
$T_M/M^4-(18/\pi^2)\log M$, which settles near $-1.527$ after small
arithmetic fluctuations at small $M$; hence the approach in (a) occurs at
rate $1/\log M$. Open circles mark the grid sizes
$M\in\{16,24,32,48,64,96,128,192,256\}$ of the Monte Carlo cross-check in
Figure~\ref{fig:quantization-mc}.}
\label{fig:quantization-main}
\end{figure}

Proposition~\ref{prop:quantization-2d-exact} shows that the growth scale
$N^3\Delta^2\log(1/\Delta)$ of Theorem~\ref{thm:quantization-2d-main} is
sharp, with limiting constant $18/\pi^2$. This leading term agrees with the
classical result of Guy and Kelly~\cite{GuyKelly1968}, who showed that the
number $t_M=T_M/6$ of unordered collinear triples of distinct points in $G_M$
satisfies $t_M=(3/\pi^2)M^4\log M+O(M^4)$. Moreover, Eq.~\eqref{eq:TM-exact}
evaluates $\mathbb{E}[W_{N,\mathrm{str}}^{(\Delta)}]$ exactly, through a single
sum over $2\le d\le M-1$, for every $N$ and $M$. The expected count depends on $N$
only through the factor $(N)_3$, so the normalized quantity
\begin{equation}
  \frac{\mathbb{E}[W_{N,\mathrm{str}}^{(\Delta)}]}{(N)_3\,\Delta^2\log(1/\Delta)}
  = \frac{T_M}{M^4\log M}
\end{equation}
is a function of $M$ alone. Figure~\ref{fig:quantization-main}(a) shows this
quantity, computed exactly from Eq.~\eqref{eq:TM-exact}. It approaches
$18/\pi^2\approx 1.8238$ at the rate $1/\log M$, which accounts for the
gradual increase over moderate grid sizes. Figure~\ref{fig:quantization-main}(b)
shows that the second-order term $T_M/M^4-(18/\pi^2)\log M$ stabilizes near
$-1.527$. Exact values and a Monte Carlo cross-check are reported in
Appendix~\ref{sec:sm-numerics}.

\begin{remark}[Comparison at the quantization tolerance]
\label{rem:quantization-tolerance}
A comparison without a free tolerance is obtained as follows. Since
$X_i-Y_i\in[0,\Delta)^2$, if $Y_i,Y_j,Y_k$ lie on a line $\ell$, then
$\operatorname{dist}(X_r,\ell)<\sqrt2\,\Delta$ for $r\in\{i,j,k\}$. Hence every
exactly collinear quantized triple arises from a triple of unquantized points
that is intrinsically $\sqrt2\Delta$-collinear in the sense of
Appendix~\ref{SM:direct_poisson_unordered_2d}. By
Lemma~\ref{lem:single-event-asymptotics-unordered}, the expected number of
such unordered triples is
$\binom{N}{3}\bigl(12\sqrt2\,\mu_Q\Delta+O(\Delta^2)\bigr)$, where
$\mu_Q=\mathbb{E}\|X_1-X_2\|=(2+\sqrt2+5\log(1+\sqrt2))/15\approx 0.5214$
for independent uniform points in the unit square, which follows by integrating $\|u\|$
against the density $(1-|u_1|)(1-|u_2|)$ of $X_1-X_2$ on $[-1,1]^2$. By
Proposition~\ref{prop:quantization-2d-exact}, the expected number of
unordered triples whose quantized points are pairwise distinct and exactly
collinear is $\binom{N}{3}T_M/M^6$. The ratio of these two expectations is
\begin{equation}
  \frac{18}{12\sqrt2\,\pi^2\mu_Q}\,\Delta\log(1/\Delta)
  \bigl(1+O(1/\log(1/\Delta))\bigr)
  \;\approx\; 0.206\,\Delta\log(1/\Delta).
\end{equation}
Thus quantization turns a fraction of order $\Delta\log(1/\Delta)$ of the
triples that are near-collinear at the natural tolerance $\sqrt2\Delta$ into
exactly collinear ones, whereas before quantization this fraction is zero.
\end{remark}

\subsection{Three-dimensional quantization}
\label{sec:quantization-3d-main}

This subsection gives rigorous three-dimensional quantization results. For
exactly collinear triples, an exact lattice formula analogous to
Proposition~\ref{prop:quantization-2d-exact} determines the expected count and
its sharp order. For exactly coplanar quadruples, an explicit family of
coordinate planes yields a lower bound.

Let $M\ge 3$ be an integer and set $\Delta:=1/M$.
Let
\begin{equation}
X_1,\dots,X_N \overset{\mathrm{i.i.d.}}{\sim} \operatorname{Unif}([0,1)^3),
\end{equation}
and define the coordinatewise quantization map
\begin{equation}
Q_\Delta(x_1,x_2,x_3)
:=
\bigl(
\Delta\lfloor x_1/\Delta\rfloor,\,
\Delta\lfloor x_2/\Delta\rfloor,\,
\Delta\lfloor x_3/\Delta\rfloor
\bigr).
\end{equation}
Set
\begin{equation}
Y_i := Q_\Delta(X_i),
\qquad
\widetilde Y_i := \Delta^{-1}Y_i \in G_M,
\end{equation}
where
\begin{equation}
G_M := \{0,1,\dots,M-1\}^3.
\end{equation}
Then $\widetilde Y_1,\dots,\widetilde Y_N$ are i.i.d.\ uniform on $G_M$.

We write $W_{N,\mathrm{q}}^{(\Delta,\mathrm{col})}$ for the number of ordered
triples $(i,j,k)$ of distinct indices such that the quantized points
$Y_i,Y_j,Y_k$ are pairwise distinct and exactly collinear.
We write $W_{N,\mathrm{q}}^{(\Delta,\mathrm{cop})}$ for the number of ordered
quadruples $(i,j,k,\ell)$ of distinct indices such that the quantized points
$Y_i,Y_j,Y_k,Y_\ell$ are pairwise distinct and exactly coplanar, meaning that
they lie in a common affine plane and are not all collinear.

\begin{proposition}[Exact three-dimensional collinear count]
\label{prop:quantization-3d-collinear-exact}
Let $T_M^{\mathrm{col}}$ denote the number of ordered triples of pairwise
distinct, exactly collinear lattice points in $G_M$, and let $S_d$ be as in
Proposition~\ref{prop:quantization-2d-exact}. Then, for $M\ge 2$,
\begin{equation}
  T_M^{\mathrm{col}} = 3\sum_{d=2}^{M-1}\varphi(d)\,\bigl(S_d^3-M^3\bigr)
  \label{eq:TM-col-exact}
\end{equation}
and
\begin{equation}
  T_M^{\mathrm{col}} = 3\Bigl(\frac{\zeta(2)}{\zeta(3)}-1\Bigr)M^6 + O(M^5)
  \qquad (M\to\infty),
  \label{eq:TM-col-asymptotic}
\end{equation}
where $\zeta$ denotes the Riemann zeta function and
$3(\zeta(2)/\zeta(3)-1)\approx 1.1053$.
\end{proposition}

\begin{proof}
The first part of the proof of Proposition~\ref{prop:quantization-2d-exact}
applies verbatim in three dimensions, with $g(v):=\gcd(|v_1|,|v_2|,|v_3|)$ and
$w(v):=\prod_{i=1}^{3}\max\{M-|v_i|,0\}$ for $v\in\mathbb{Z}^3\setminus\{0\}$.
Since $w$ factorizes over the three coordinates and $w(0)=M^3$, it gives
$\sum_{v\in d\mathbb{Z}^3\setminus\{0\}}w(v)=S_d^3-M^3$, and hence
Eq.~\eqref{eq:TM-col-exact}.

For the asymptotics, the proof of Proposition~\ref{prop:quantization-2d-exact}
gives $\delta_d:=S_d-M^2/d\in[0,d/4]$. Expanding $S_d^3=(M^2/d+\delta_d)^3$
and using $d\le M$ gives
\begin{equation}
  S_d^3-M^3=\frac{M^6}{d^3}+r_d,
  \qquad |r_d|\le \frac{M^4}{d}+M^3 .
\end{equation}
Hence
\begin{equation}
  T_M^{\mathrm{col}} = 3M^6\sum_{d=2}^{M-1}\frac{\varphi(d)}{d^3}
        + 3\sum_{d=2}^{M-1}\varphi(d)\,r_d .
\end{equation}
Since $\varphi(d)\le d$, the second sum is bounded in absolute value by
$M^4\sum_{d<M}1+M^3\sum_{d<M}d\le \tfrac32 M^5$. Moreover,
$\sum_{d\ge 1}\varphi(d)/d^3=\zeta(2)/\zeta(3)$, and
$\sum_{d\ge M}\varphi(d)/d^3\le\sum_{d\ge M}d^{-2}\le 2/M$ for $M\ge 2$, so
the first term equals $3(\zeta(2)/\zeta(3)-1)M^6+O(M^5)$. This proves
Eq.~\eqref{eq:TM-col-asymptotic}.
\end{proof}
For $2\le M\le 14$, the values of $T_M^{\mathrm{col}}/6$ given by
Eq.~\eqref{eq:TM-col-exact} coincide with the independently enumerated
numbers of unordered collinear triples in the $M\times M\times M$ grid
recorded in sequence A157882 of the OEIS~\cite{OEIS_A157882}.

\begin{theorem}[Three-dimensional coplanar quantization lower bound]
\label{thm:quantization-3d-rigorous}
For all $M\ge 3$ and $N\ge 4$,
\begin{equation}
\mathbb{E}\!\left[W_{N,\mathrm{q}}^{(\Delta,\mathrm{cop})}\right]
\ge \frac{1}{12}\,N^4\,\Delta^3.
\label{eq:3d-quant-cop-bound}
\end{equation}
\end{theorem}

\begin{proof}
\medskip\noindent
\textbf{Step 1: Exact expectation identities on the grid.}

Let $T_M^{\mathrm{col}}$ be as in
Proposition~\ref{prop:quantization-3d-collinear-exact}, and let
$T_M^{\mathrm{cop}}$ denote the number of ordered quadruples of pairwise
distinct lattice points in $G_M$ that are exactly coplanar and not all
collinear.

Since each $\widetilde Y_i$ is uniform on $G_M$, every ordered $r$-tuple of
distinct indices maps to any fixed ordered $r$-tuple of lattice points with
probability $M^{-3r}$. Therefore
\begin{align}
\mathbb{E}\!\left[W_{N,\mathrm{q}}^{(\Delta,\mathrm{col})}\right]
&=
(N)_3 \,\frac{T_M^{\mathrm{col}}}{M^9},
&\qquad N &\ge 3,
\label{eq:grid-expectation-col}\\
\mathbb{E}\!\left[W_{N,\mathrm{q}}^{(\Delta,\mathrm{cop})}\right]
&=
(N)_4 \,\frac{T_M^{\mathrm{cop}}}{M^{12}},
&\qquad N &\ge 4.
\label{eq:grid-expectation-cop}
\end{align}
Thus it remains to prove a lower bound for $T_M^{\mathrm{cop}}$.

\medskip\noindent
\textbf{Step 2: Lower bound for exactly coplanar quadruples.}

We now count non-collinear quadruples lying in coordinate planes.

For each $t\in\{0,\dots,M-1\}$, define the coordinate planes
\begin{equation}
P_t^{(x)} := \{(t,u,v): 0\le u,v\le M-1\},
\end{equation}
\begin{equation}
P_t^{(y)} := \{(u,t,v): 0\le u,v\le M-1\},
\end{equation}
\begin{equation}
P_t^{(z)} := \{(u,v,t): 0\le u,v\le M-1\}.
\end{equation}
There are exactly $3M$ such planes, each containing exactly $M^2$ lattice
points.

Fix one such plane $P$, and let $U_M(P)$ denote the number of ordered
quadruples of pairwise distinct points in $P$ that are not collinear.
Since $P$ is an $M\times M$ lattice grid, the total number of ordered
quadruples of pairwise distinct points in $P$ is $(M^2)_4$.

We now bound from above the number of ordered collinear quadruples in $P$.
Choose the first two points of the quadruple in order.
There are $M^2(M^2-1)$ such choices.
These two points determine a unique line in the plane.
Any line in an $M\times M$ grid contains at most $M$ lattice points, so after
choosing the first two points there are at most $M-2$ choices for the third
point and at most $M-3$ choices for the fourth point.
Therefore the number of ordered collinear quadruples in $P$ is at most
\begin{equation}
C_M
:=
M^2(M^2-1)(M-2)(M-3).
\end{equation}
It follows that
\begin{equation}
U_M(P)\ge (M^2)_4-C_M.
\end{equation}
Since this bound is independent of the particular coordinate plane $P$, we
write simply
\begin{equation}
U_M := (M^2)_4-C_M.
\end{equation}

A direct computation gives
\begin{align*}
U_M
&=
M^2(M^2-1)\Bigl[(M^2-2)(M^2-3)-(M-2)(M-3)\Bigr]
\\
&=
M^2(M^2-1)\bigl(M^4-6M^2+5M\bigr).
\end{align*}
For $M\ge 3$, we have
\begin{equation}
M^2-1 \ge \frac{8}{9}M^2
\end{equation}
and
\begin{equation}
M^4-6M^2+5M \ge \frac{1}{3}M^4.
\end{equation}
Indeed, the second inequality is equivalent to
\begin{equation}
2M^4-18M^2+15M \ge 0,
\end{equation}
which holds for all $M\ge 3$.
Hence
\begin{equation}
U_M
\ge
M^2\cdot \frac{8}{9}M^2 \cdot \frac{1}{3}M^4
=
\frac{8}{27}M^8.
\label{eq:UM-lower}
\end{equation}

Now sum over all $3M$ coordinate planes.
Every ordered quadruple counted in this way is exactly coplanar by
construction and is not collinear.
Moreover, a quadruple of distinct non-collinear points determines a unique
affine plane, so no such quadruple can lie in two different coordinate planes.
Hence the contributions from the $3M$ coordinate planes are disjoint, and
therefore
\begin{equation}
T_M^{\mathrm{cop}}
\ge
3M\,U_M.
\end{equation}
Using Eq.~\eqref{eq:UM-lower},
\begin{equation}
T_M^{\mathrm{cop}}
\ge
3M\cdot \frac{8}{27}M^8
=
\frac{8}{9}M^9.
\label{eq:TM-cop-lower}
\end{equation}

Substituting Eq.~\eqref{eq:TM-cop-lower} into
Eq.~\eqref{eq:grid-expectation-cop} yields
\begin{equation}
\mathbb{E}\!\left[W_{N,\mathrm{q}}^{(\Delta,\mathrm{cop})}\right]
\ge
\frac{8}{9}(N)_4 M^{-3}.
\end{equation}
For $N\ge 4$,
\begin{equation}
(N)_4 = N(N-1)(N-2)(N-3)\ge \frac{3}{32}N^4,
\end{equation}
because the ratio
\begin{equation}
\frac{(N)_4}{N^4}
=
\left(1-\frac1N\right)
\left(1-\frac2N\right)
\left(1-\frac3N\right)
\end{equation}
is increasing for $N\ge 4$ and equals $3/32$ at $N=4$.
Therefore
\begin{equation}
\mathbb{E}\!\left[W_{N,\mathrm{q}}^{(\Delta,\mathrm{cop})}\right]
\ge
\frac{8}{9}\cdot \frac{3}{32}N^4 M^{-3}
=
\frac{1}{12}N^4\Delta^3,
\end{equation}
which proves Eq.~\eqref{eq:3d-quant-cop-bound}.
\end{proof}

\begin{remark}[Scope of Theorem~\ref{thm:quantization-3d-rigorous}]
\label{rem:scope-quantization-3d-rigorous}
For collinear triples, Proposition~\ref{prop:quantization-3d-collinear-exact}
and Eq.~\eqref{eq:grid-expectation-col} give the expected count with a sharp
constant:
\begin{equation}
\mathbb{E}\!\left[W_{N,\mathrm{q}}^{(\Delta,\mathrm{col})}\right]
= 3\Bigl(\frac{\zeta(2)}{\zeta(3)}-1\Bigr)(N)_3\,\Delta^3
  + O\bigl((N)_3\,\Delta^4\bigr)
\qquad (\Delta\to 0).
\end{equation}
In contrast with the two-dimensional case, no logarithmic factor arises,
because $\sum_{d}\varphi(d)/d^3$ converges. The coplanar bound is a lower
bound based on coordinate planes. Monte Carlo estimates of
$T_M^{\mathrm{cop}}/M^9$, obtained from $4\times 10^7$ random ordered
quadruples of lattice points for $M\in\{8,16,32\}$ and $1.2\times 10^8$ for
$M=64$, are $12.66\pm 0.01$, $19.71\pm 0.05$, $26.95\pm 0.15$ and
$34.54\pm 0.28$, respectively. The increments under doubling of $M$ are
$7.05$, $7.24$ and $7.59$; their increase lies within two standard errors, and
they indicate growth of order $M^9\log M$ and hence an expected coplanar
count of order $N^4\Delta^3\log(1/\Delta)$. This
is consistent with a heuristic count in which lattice planes with primitive
normal vector $n$ contribute of order $M^9\|n\|^{-3}$. A proof requires
uniform lattice-point counts on plane sections of the cube and is left open.
\end{remark}

\begin{remark}[Continuous counterpart]
\label{rem:continuous-counterpart-3d-quant}
Before quantization, exact collinearity of three i.i.d.\ continuous points in
$[0,1)^3$ and exact coplanarity of four i.i.d.\ continuous points in
$[0,1)^3$ both have probability zero.
Thus Proposition~\ref{prop:quantization-3d-collinear-exact} and
Theorem~\ref{thm:quantization-3d-rigorous} identify a genuinely
quantization-induced source of exact geometric degeneracy.
\end{remark}

\section{An Airborne LiDAR Example}
\label{sec:real-example}

This section examines the models of Sections~\ref{sec:comparison-main}
and~\ref{sec:quantization} on an acquired point cloud. The results of
Section~\ref{sec:comparison-main} bound the degeneracy probability of a single
anchored tuple for a fixed sample size, and the ratio of expected counts in
Eq.~\eqref{eq:noisy-ratio} equals the ratio of these probabilities. These
per-tuple statements, rather than the Poisson limits of
Section~\ref{sec:chen-stein}, are the quantities that a single point cloud can test.

\paragraph{Data and setting.}
The data are the classified airborne LiDAR tile \texttt{autzen-classified.laz} of
the PDAL data repository~\cite{PDALdata}, with $10{,}653{,}336$ points over Autzen
Stadium, Eugene, Oregon. The file stores every coordinate as an integer multiple of
$0.01$ file units, so the stored points lie on a cubic lattice with step
$\Delta=0.01$. We use a random subsample of $2\times10^{6}$ points and square
windows of side $H=100$ file units in the horizontal plane, each mapped to the unit
cube with the same scale on every axis. Degeneracy events are the anchored events
of Section~\ref{sec:chen-stein}, with $\rho=0.1$ and $\eta=0.02$, and tolerances
$\epsilon$ range from $0.02$ to $20$ file units ($\epsilon/H$ in the unit cube). A
\emph{ground window} is a window
with at least 800 ground points (ASPRS class~2) that form at least 90\% of its
points. The evaluation criteria of each test were fixed before the corresponding
computation.

\paragraph{Exact incidences.}
In the stored integer coordinates of 150 randomly selected windows, 37 triples of
distinct lattice points are exactly collinear at the native step $\Delta=0.01$.
When the lattice is coarsened, their number grows to $1.2\times10^{4}$ at
$\Delta'=0.1$ and to $8.0\times10^{6}$ at $\Delta'=1$. At every step, the count
exceeds the expectation for i.i.d.\ uniform lattice points in the same bounding
boxes, obtained by the argument of Proposition~\ref{prop:quantization-3d-collinear-exact}
for a rectangular box, by a factor between $10.6$ and $71.4$. Under continuous
sampling these configurations have probability zero.

\begin{figure}[t]
\centering
\includegraphics[width=\textwidth]{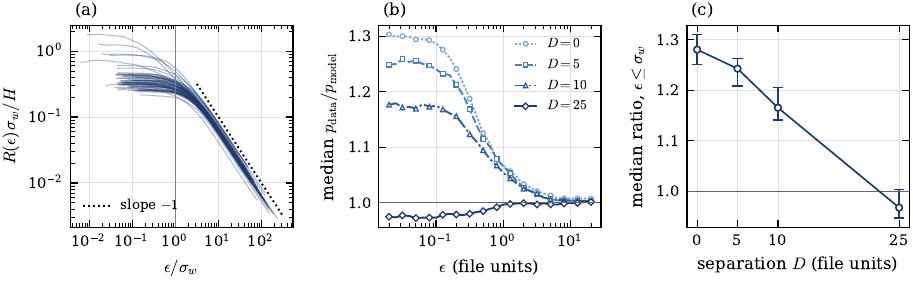}
\caption{Airborne LiDAR example (tolerances and separations in file units).
(a)~Amplification ratio $R(\epsilon)$ relative to i.i.d.\ uniform sampling,
rescaled by the noise level $\sigma_w$ and the window side $H$, for 60 ground
windows; the dotted line has slope $-1$, and its vertical position is arbitrary.
(b)~Median ratio of the observed near-coplanarity probability to that of the noisy
structured model fitted on an independent half of each window, for minimum pairwise
separations $D$, over 426 ground windows. (c)~Median ratio for
$\epsilon\le\sigma_w$ as a function of $D$, with 95\% bootstrap intervals; here
$\sigma_w$ is estimated from the model half.}
\label{fig:real-example}
\end{figure}

\paragraph{Noise-governed amplification.}
For 60 randomly selected ground windows, let $\sigma_w$
be the root-mean-square perpendicular residual of the least-squares plane through
the ground points of window $w$, and let $R(\epsilon)$ be the ratio of the anchored
$\epsilon$-coplanarity probability of these points to that of i.i.d.\ uniform
points in the unit cube. Then $R(\epsilon)\ge 2.19$ for all windows and tolerances,
with median $115$ at the smallest tolerance. For $\epsilon\le\sigma_w/8$, the
analogue of the condition $\epsilon_N\le\sigma/8$ of Theorem~\ref{thm:noisy-structured},
the median log--log slope of
$R(\epsilon)$ is $-0.008$, so the amplification does not depend on the tolerance.
For $\epsilon\ge4\sigma_w$ the structured probability saturates, consistent with
Theorem~\ref{thm:comparison-random-vs-structured-main}, and the median slope is
$-0.964$. Across windows, $\sigma_w$ varies by a factor of $37$, whereas
$R\,\sigma_w$ at the smallest tolerance varies by a factor of $8.2$; after
rescaling by $\sigma_w$ the curves collapse
(Figure~\ref{fig:real-example}(a)), in agreement with the order
$\sigma^{-(d-m)}=\sigma^{-1}$ of Eq.~\eqref{eq:noisy-ratio}.

\paragraph{Quantitative prediction and spatial correlation.}
To compare probabilities rather than orders of magnitude, the ground points of
each of the 426 ground windows are split at random into
halves A and B. Half A defines a model of the form of
Section~\ref{sec:noisy-structured}: a point is the sum of an in-plane position and
an independent perpendicular offset, both drawn from half A. The anchored
$\epsilon$-coplanarity probability of this model is compared with that of half~B.
Models without noise (exact plane) or without structure (uniform points) miss the
data by factors of 25.8 and 126, respectively (medians over windows of the
largest discrepancy across tolerances). The noisy
structured model is close to the data: for $\epsilon\le\sigma_w$, with $\sigma_w$
estimated from half~A, the median ratio of data to model is $1.28$ (95\% bootstrap
interval $[1.25,1.31]$). The criterion fixed in advance, agreement within $25\%$ at
every tolerance, holds for large tolerances and not for small ones, where the
median ratio reaches $1.31$. Randomly permuting the offsets
among the points of half~B reduces this ratio to $0.995$; the excess is therefore
due to the spatial arrangement of the offsets. The offsets of nearby points are
correlated, with median correlation $0.80$ below 2 file units, $0.57$ at 5--10,
$0.22$ at 10--25 and $-0.07$ at 25--50 file units. Restricting both data and model
to quadruples whose six pairwise in-plane distances are at least $D$, a pairwise
form of the separation condition of Remark~\ref{rem:scope-chen-stein}, gives median
ratios $1.28$, $1.24$, $1.17$ and $0.97$ at $\epsilon\le\sigma_w$ for $D=0,5,10$ and $25$ file units
(Figure~\ref{fig:real-example}(b),(c)). At $D=25$ the median ratio lies between
$0.972$ and $1.001$ at every tolerance.

The example supports the per-tuple statements of Section~\ref{sec:comparison-main}
on acquired data: the amplification is governed by the noise level, and the
i.i.d.\ noisy structured model is quantitatively accurate for configurations whose
points are farther apart than the correlation length of the surface relief. At
shorter separations, spatially correlated relief raises near-coplanarity
probabilities above the model prediction, which identifies dependence between
nearby points as the
main feature of acquired data outside the present models
(Section~\ref{sec:limitations}).

\section{Scope and Limitations of the Models}
\label{sec:limitations}
The theorems of Sections~\ref{sec:chen-stein}--\ref{sec:quantization}
characterize explicit sampling laws. This section states which features of
operational acquisition these laws represent and which lie outside their
scope; the distinction determines how the results transfer to measured point
clouds.

\paragraph{Independence.}
All models assume independent and identically distributed points. In scanned
data, neighboring points are correlated through the scan pattern, the sensor
trajectory, and the continuity of surfaces. The Chen--Stein bounds of
Section~\ref{sec:chen-stein} use the independence of indicators with disjoint
index sets, which gives $b_3=0$; under local dependence, an additional
dependence term enters, and the corresponding Poisson limits are not
established here.
Section~\ref{sec:real-example} quantifies this dependence in measured data:
the offsets of nearby ground points are correlated over about 10--25 file units,
which raises near-coplanarity probabilities at short separations.

\paragraph{Thickness and measurement noise.}
The exact structured-mixture model of Theorem~\ref{thm:comparison-random-vs-structured-main}
places structured points on the affine set itself. Theorem~\ref{thm:noisy-structured}
represents finite thickness through bounded noise normal to the structure and
identifies the resulting amplification. Noise with unbounded support, such as
Gaussian noise, is not covered by the present proof.

\paragraph{Shape and extent of the structure.}
The affine results concern structure supported on affine subspaces, and the
results of Appendix~\ref{SM:Near_Spherical} concern spheres. Curved surfaces,
edges of finite extent, intersecting planes, and piecewise structures are not
treated.

\paragraph{Sampling density.}
The continuous model assumes a density bounded above and below on the domain,
and the noisy structured model assumes densities bounded above. Range- and
angle-dependent density, as produced by LiDAR, remains within these
assumptions as long as the densities stay bounded away from zero and infinity
on the relevant regions; the orders of magnitude then hold, while the
constants depend on the density bounds and can be large for strongly
nonuniform acquisition.

\paragraph{Occlusion and missing data.}
Occlusion removes points from parts of the domain and corresponds to a density
that vanishes on those parts. Upper bounds on degeneracy probabilities remain
valid, since they use only the upper density bound. Lower bounds, and hence
the Poisson limits, use the lower density bound $f_{\min}>0$ of
Eq.~\eqref{eq:density-bounds-main}, which fails when parts of the domain are
occluded.

\paragraph{Registration and alignment.}
Point clouds assembled from several scans carry registration errors, which can
duplicate structures with small offsets. The resulting near-degenerate
configurations across scans are not represented in a single independent sample
and are not modeled here.

\paragraph{Quantization.}
The quantization results concern an axis-aligned coordinatewise grid applied
to uniformly distributed points. Sensors that quantize in range and angle, or
in floating-point representation, produce other lattices or nonuniform grids.
Point clouds stored in the LAS format lie on an axis-aligned coordinatewise
grid (Section~\ref{sec:real-example}).
The mechanism by which a lattice creates exact incidences does not depend on
the coordinatewise grid, but the counts and constants of
Section~\ref{sec:quantization} apply to that grid.

\paragraph{Numerical validation.}
The Monte Carlo simulations of Appendix~\ref{sec:sm-numerics} test the exact
two-dimensional quantization count, and Section~\ref{sec:real-example} examines
the structured-mixture and quantization results on a measured point cloud.
The Poisson limits concern independent points and are not examined on measured
data. Further acquisitions and sensors are natural next steps.

Within these limits, the results identify how the sampling law alone changes
the counting regime of geometric degeneracies; quantitative statements about
operational data require validation against measured point clouds, of which
Section~\ref{sec:real-example} provides a first instance.

\section{Conclusions}
\label{Conclusions}
This paper develops asymptotic laws for rare geometric events under three
acquisition laws: continuous random, structured-mixture, and quantized
sampling. Within these models, affine degeneracy is a phenomenon that depends
on the sampling law, and its asymptotic behavior changes from one law to
another.
Table~\ref{tab:results-summary} lists the results together with their status.

Under continuous sampling, Theorem~\ref{thm:conditional-chen-stein-main} gives
a Chen--Stein Poisson limit for the anchor-regular ordered count $W_N$ of
minimal affine degeneracies. The single-event scaling is proved in general,
and the aggregate-overlap condition~(A2$'$) enters as an explicit hypothesis,
which can hold only when $d(m+1)\le m(2m+3)$
(Proposition~\ref{prop:A2prime-obstruction}).
For the planar three-point case, (A2$'$) is verified, and the intrinsic
unordered count $W$ satisfies an unconditional Poisson limit
(Theorem~\ref{thm:direct-poisson-unordered-planar}).

Under the structured-mixture model,
Theorem~\ref{thm:comparison-random-vs-structured-main} shows that minimal
affine degeneracies occur with a probability that exceeds the ambient
probability by a factor of order at least $\epsilon_N^{-(d-m)}$. When the
structured points carry bounded measurement noise of level $\sigma$,
Theorem~\ref{thm:noisy-structured} shows that the amplification is of exact
order $\sigma^{-(d-m)}$, independently of the tolerance $\epsilon_N$.

Under coordinatewise lattice quantization, exact incidences that have
probability zero before discretization occur at polynomial rates. The
expected number of exact collinear triples is determined together with its
limiting constant: it is of order $N^3\Delta^2\log(1/\Delta)$ with constant
$18/\pi^2$ in two dimensions, in agreement with the classical enumeration of
Guy and Kelly~\cite{GuyKelly1968}, and of order $N^3\Delta^3$ with constant
$3(\zeta(2)/\zeta(3)-1)$ in three dimensions. The exact two-dimensional count
agrees with Monte Carlo estimates. For exactly coplanar quadruples in three
dimensions, the paper establishes a lower bound of order $N^4\Delta^3$; the
exact order of this count is not determined here. For near-spherical
degeneracies, the single-event scaling and a structured-mixture comparison
are established for the minimal case $k=d+2$.

On an airborne LiDAR point cloud, exact incidences occur in the stored integer
coordinates, the amplification follows the predicted dependence on the noise
level, and the noisy structured model reproduces the observed near-coplanarity
probabilities for point configurations separated beyond the correlation length
of the surface relief (Section~\ref{sec:real-example}).

These results concern explicit sampling models. They show that the sampling
law alone can change the counting regime of degeneracies by large factors,
which identifies the input model as a relevant quantity in the assessment of
geometric algorithms. The extent to which operational point clouds follow
these regimes depends on acquisition features beyond the present models, such
as spatial correlation between nearby points, registration error, occlusion,
and nonuniform sampling density, which are
discussed in Section~\ref{sec:limitations}.

Several questions remain open: the verification of (A2$'$) for coplanar
quadruples in $d=3$ and $d=4$; Poisson limits for collinear triples in
$d\ge 3$, for instance through the separation condition of
Remark~\ref{rem:scope-chen-stein}; the exact order of the coplanar quantization
count, which the Monte Carlo estimates reported in
Remark~\ref{rem:scope-quantization-3d-rigorous} indicate to be
$N^4\Delta^3\log(1/\Delta)$; a Poisson limit for near-spherical degeneracies;
structured models with unbounded noise, such as Gaussian noise; and structured
models with spatially correlated noise, which Section~\ref{sec:real-example}
identifies as the main departure of acquired data from the present models. More
broadly, the results support treating geometric degeneracy as a probabilistic
signature of the acquisition process, which connects stochastic geometry,
rare-event asymptotics, and the modeling of data acquisition.

\clearpage

\appendix
					  
\part*{Appendix}
\setcounter{section}{0}
\setcounter{equation}{0}
\setcounter{figure}{0}
\setcounter{table}{0}
\renewcommand{\theequation}{A\arabic{equation}}
\renewcommand{\thefigure}{A\arabic{figure}}
\renewcommand{\thetable}{A\arabic{table}}
\renewcommand{\thesection}{A\arabic{section}}
\renewcommand{\thesubsection}{\thesection.\arabic{subsection}}
\renewcommand{\theHequation}{app.eq.\arabic{equation}}
\renewcommand{\theHfigure}{app.fig.\arabic{figure}}
\renewcommand{\theHtable}{app.tab.\arabic{table}}
\renewcommand{\theHsection}{app.sec.\arabic{section}}
\renewcommand{\theHsubsection}{app.subsec.\arabic{section}.\arabic{subsection}}

\addcontentsline{toc}{section}{Appendix}
\label{app:Appendix}

\noindent\textbf{Note.} The Chen--Stein framework, the comparison theorem,
and the quantization theorems appear in the main text
(Sections~\ref{sec:chen-stein}, \ref{sec:comparison-main},
\ref{sec:quantization-theorem}, and \ref{sec:quantization-3d-main}). This
Appendix contains the verification of the aggregate overlap condition for
$d=2$, $m=1$ (Section~\ref{SM:A2prime_verification_2d}), a direct planar
Poisson theorem for the intrinsic unordered count
(Section~\ref{SM:direct_poisson_unordered_2d}), the exact evaluation and
numerical cross-check of the two-dimensional quantization count
(Section~\ref{sec:sm-numerics}), and the near-spherical degeneracy results
(Section~\ref{SM:Near_Spherical}).

\section{Verification of the Aggregate Overlap Condition for \texorpdfstring{$d=2$, $m=1$}{d=2, m=1}}
\label{SM:A2prime_verification_2d}

\subsection{Setup and goal}

We specialize to $d=2$, $m=1$, $k=3$. Each index-ordered triple
$\alpha=(i_0,i_1,i_2)$, $i_0<i_1<i_2$, has anchor pair $(X_{i_0},X_{i_1})$ defining the line
$L_\alpha=\operatorname{aff}(X_{i_0},X_{i_1})$, test point $X_{i_2}$, and
degeneracy event $E_\alpha^{(N)}$ as in Eq.~\eqref{eq:anchored-event-main}. We prove
that Assumption~(A2$'$) holds. Combined with the additional planar hypotheses
of Corollary~\ref{cor:unconditional-poisson-2d-main}, this yields an unconditional
planar Poisson limit for $W_N$.

\subsection{A dual tube lemma}

The proof requires a companion to Lemma~\ref{lem:tube-volume-upper-bound-main} in
which the roles of the fixed subspace and the random point are reversed.

\begin{lemma}[Dual tube bound]
\label{lem:dual-tube}
Let $x\in[0,1]^2$ be fixed and let $X_1,X_2$ be i.i.d.\ with density $f$
satisfying Eq.~\eqref{eq:density-bounds-main}. Then
\begin{equation}
  \mathbb{P}\!\bigl(\operatorname{dist}(x,\operatorname{aff}(X_1,X_2))\le\epsilon\bigr)
  \;\le\; C_{\mathrm{dual}}\,\epsilon
\end{equation}
for the constant
$C_{\mathrm{dual}} = 4\sqrt{2}\,\pi^2 f_{\max}^2+\pi f_{\max} < \infty$
and all sufficiently small $\epsilon>0$.
\end{lemma}

\begin{proof}
Set $\delta:=\epsilon$ and decompose on whether $X_1$ is close to $x$.

\medskip\noindent
\textbf{Case 1:} $|X_1-x|\ge\delta$.
For fixed $X_1$ with $|X_1-x|=r\ge\delta>0$, the condition
$\operatorname{dist}(x,\operatorname{aff}(X_1,X_2))\le\epsilon$ holds if and
only if $X_2$ lies in one of the two angular sectors of half-angle
$\arcsin(\epsilon/r)$ around the line $\operatorname{aff}(X_1,x)$ emanating
from $X_1$. Since $[0,1]^2\subset B(X_1,\sqrt{2})$, each sector intersected
with $[0,1]^2$ has area at most
\begin{equation}
  \tfrac{1}{2}\cdot 2\arcsin(\epsilon/r)\cdot(\sqrt{2})^2
  = 2\arcsin(\epsilon/r)
  \;\le\; \frac{\pi\epsilon}{r},
\end{equation}
using $\arcsin(t)\le\tfrac{\pi}{2}t$ for $t\in[0,1]$. Summing over both
sectors gives total area at most $2\cdot\pi\epsilon/r=2\pi\epsilon/r$, so
\begin{equation}
  \mathbb{P}\!\bigl(\operatorname{dist}(x,\operatorname{aff}(X_1,X_2))
  \le\epsilon\mid X_1\bigr)
  \;\le\; f_{\max}\cdot\frac{2\pi\epsilon}{|X_1-x|}.
\end{equation}
Integrating over $\{|X_1-x|\ge\delta\}$ in polar coordinates centered at $x$,
\begin{equation}
  \int_{|X_1-x|\ge\delta}
  \frac{2\pi f_{\max}\epsilon}{|X_1-x|}\,f(X_1)\,dX_1
  \;\le\;
  2\pi f_{\max}^2\epsilon\int_\delta^{\sqrt{2}}\!\int_0^{2\pi}dr\,d\theta
  \;=\; 4\pi^2 f_{\max}^2\epsilon\,(\sqrt{2}-\delta).
\end{equation}
Since $\sqrt{2}-\delta\le\sqrt{2}$, the Case~1 contribution is at most
$4\sqrt{2}\,\pi^2 f_{\max}^2\,\epsilon$.

\medskip\noindent
\textbf{Case 2:} $|X_1-x|<\delta=\epsilon$.
Using the trivial bound $1$ on the inner probability, this case contributes at
most $f_{\max}\pi\delta^2=f_{\max}\pi\epsilon^2\le f_{\max}\pi\epsilon$.

\medskip
Combining both cases,
\begin{equation}
  \mathbb{P}\!\bigl(\operatorname{dist}(x,\operatorname{aff}(X_1,X_2))\le\epsilon\bigr)
  \;\le\;
  \bigl(4\sqrt{2}\,\pi^2 f_{\max}^2+\pi f_{\max}\bigr)\epsilon
  =: C_{\mathrm{dual}}\,\epsilon. \qedhere
\end{equation}
\end{proof}

\subsection{Joint probability bound}

\begin{proposition}[Pairwise overlap bound]
\label{prop:pairwise-overlap-2d}
For $d=2$, $m=1$, there exist constants $C_*,C_{\mathrm{D}}<\infty$ such that,
for all $\epsilon_N\le e^{-1}$ and every pair of distinct triples
$\alpha,\beta\in\mathcal{I}_N$ with $\alpha\cap\beta\neq\varnothing$,
\begin{equation}
  \mathbb{P}\!\bigl(E_\alpha^{(N)}\cap E_\beta^{(N)}\bigr)
  \;\le\;
  \begin{cases}
    C_*^2\,\epsilon_N^2, & |\alpha\cap\beta|=1,\\[2pt]
    C_{\mathrm{D}}\,\epsilon_N^2\log(1/\epsilon_N), & |\alpha\cap\beta|=2.
  \end{cases}
  \label{eq:pairwise-overlap-bound}
\end{equation}
\end{proposition}

\begin{proof}
Set $C_*:=\max(f_{\max}C_{\mathrm{tube}},\,C_{\mathrm{dual}})$. We use the
shorthand $\alpha=(i_0,i_1,i_2)$ and $\beta=(j_0,j_1,j_2)$, where $i_0,i_1$
are the anchor indices of $\alpha$ and $i_2$ is its test index, and similarly
for $\beta$.
Since $\alpha$ and $\beta$ are distinct elements of $\mathcal{I}_N$, their
index sets are distinct, so $|\alpha\cap\beta|\in\{1,2\}$. In each triple the
test index is the largest index, and the two anchor positions play symmetric
roles; each case below is stated up to relabelling of the anchor positions
and up to interchanging $\alpha$ and $\beta$.

\medskip\noindent
\textbf{Case A: Shared test point}
($i_2=j_2=:s$, all anchor indices distinct from each other and from $s$).
Condition on $X_s=x$. Each event requires the random line through its
respective anchor pair to pass within $\epsilon_N$ of $x$. By
Lemma~\ref{lem:dual-tube}, each probability is at most
$C_{\mathrm{dual}}\epsilon_N\le C_*\epsilon_N$. Since the two anchor pairs
are disjoint and independent given $X_s$, the events are conditionally
independent:
\begin{equation}
  \mathbb{P}\!\bigl(E_\alpha^{(N)}\cap E_\beta^{(N)}\bigr)
  \;\le\; \mathbb{E}_x\!\bigl[(C_*\epsilon_N)^2\bigr]
  \;=\; C_*^2\epsilon_N^2.
\end{equation}

\medskip\noindent
\textbf{Case B: Test point of one triple is an anchor of the other}
(e.g.\ $i_2=j_0=:s$, all other indices distinct).
Condition on the anchor pair $\{X_{i_0},X_{i_1}\}$ of $\alpha$ and the anchor
$X_{j_1}$ of $\beta$. Given these, $X_s$ is independent. By
Lemma~\ref{lem:tube-volume-upper-bound-main},
$\mathbb{P}(\operatorname{dist}(X_{j_2},L_\beta)\le\epsilon_N\mid X_s,X_{j_1})
\le C_*\epsilon_N$. Therefore:
\begin{equation}
  \mathbb{P}\!\bigl(E_\alpha^{(N)}\cap E_\beta^{(N)}\bigr)
  \;\le\;
  C_*\epsilon_N\cdot\mathbb{P}\!\bigl(\operatorname{dist}(X_s,L_\alpha)
  \le\epsilon_N\bigr)
  \;\le\; C_*^2\epsilon_N^2.
\end{equation}

\medskip\noindent
\textbf{Case C: Shared anchor}
(e.g.\ $i_0=j_0=:s$, test points and remaining anchors all distinct).
Condition on $X_s$, $X_{i_1}$, and $X_{j_1}$. Given these, $X_{i_2}$ and
$X_{j_2}$ are independent; applying Lemma~\ref{lem:tube-volume-upper-bound-main}
to each gives $(C_*\epsilon_N)^2$.

\medskip\noindent
\textbf{Case D: Two shared indices} ($|\alpha\cap\beta|=2$, four distinct
indices in total).

\textit{D1: Both shared indices are anchors of both triples}
($i_0=j_0$, $i_1=j_1$; test points $X_{i_2}\neq X_{j_2}$ distinct).
Conditioning on the common anchor pair, $X_{i_2}$ and $X_{j_2}$ are
independent; apply Lemma~\ref{lem:tube-volume-upper-bound-main} to each, giving
$(C_*\epsilon_N)^2$.

\textit{D2: One shared anchor, other shared index is test point of $\alpha$
and anchor of $\beta$}
($i_0=j_0=:s$, $i_2=j_1=:t$, remaining indices distinct).
Condition on $X_s$ and $X_{i_1}$. Apply
Lemma~\ref{lem:tube-volume-upper-bound-main} to $X_{j_2}$ given $(X_s,X_t)$:
factor $\le C_*\epsilon_N$. Apply Lemma~\ref{lem:tube-volume-upper-bound-main} to
$X_t=X_{i_2}$ given $(X_s,X_{i_1})$: factor $\le C_*\epsilon_N$. Together:
$(C_*\epsilon_N)^2$.

\textit{D3: Shared test point and one shared anchor}
($i_2=j_2=:s$, $i_0=j_0=:u$, $i_1\neq j_1$, remaining indices distinct).
Condition on $X_s=x$ and $X_u=y$, and write $R:=\|x-y\|$. The anchor points
$X_{i_1}$ and $X_{j_1}$ are independent of $(X_s,X_u)$ and of each other.
For fixed $x\neq y$, the line $\operatorname{aff}(y,z)$ passes within
$\epsilon_N$ of $x$ only if $z$ lies in the double sector with apex $y$,
axis $x-y$, and half-angle $\arcsin(\epsilon_N/R)$. As in Case~1 of the
proof of Lemma~\ref{lem:dual-tube}, this gives
\begin{equation}
  \mathbb{P}\!\bigl(\operatorname{dist}(x,\operatorname{aff}(y,X_{i_1}))
  \le\epsilon_N\bigr)
  \;\le\; \min\Bigl\{1,\frac{a\,\epsilon_N}{R}\Bigr\},
  \qquad a:=2\pi f_{\max},
\end{equation}
and the same bound holds for $X_{j_1}$. By conditional independence,
\begin{align}
  \mathbb{P}\!\bigl(E_\alpha^{(N)}\cap E_\beta^{(N)}\bigr)
  &\le \mathbb{E}\Bigl[\min\Bigl\{1,\frac{a^2\epsilon_N^2}{R^2}\Bigr\}\Bigr]
  \notag\\
  &\le \mathbb{P}(R\le a\epsilon_N)
     + a^2\epsilon_N^2\,
       \mathbb{E}\bigl[R^{-2}\mathbf{1}_{\{R>a\epsilon_N\}}\bigr].
\end{align}
Since $X_u$ has density at most $f_{\max}$, we have
$\mathbb{P}(R\le a\epsilon_N)\le\pi f_{\max}a^2\epsilon_N^2$ and
\begin{equation}
  \mathbb{E}\bigl[R^{-2}\mathbf{1}_{\{R>a\epsilon_N\}}\bigr]
  \;\le\; f_{\max}\int_{a\epsilon_N<\|v\|\le\sqrt{2}}\frac{dv}{\|v\|^2}
  \;=\; 2\pi f_{\max}\log\frac{\sqrt{2}}{a\epsilon_N}
  \;\le\; 2\pi f_{\max}\log(1/\epsilon_N),
\end{equation}
where the last step uses $a\ge 2\pi>\sqrt{2}$, since $f_{\max}\ge 1$ for a
probability density on $[0,1]^2$. For $\epsilon_N\le e^{-1}$, we have
$\log(1/\epsilon_N)\ge 1$, and therefore
\begin{equation}
  \mathbb{P}\!\bigl(E_\alpha^{(N)}\cap E_\beta^{(N)}\bigr)
  \;\le\; 3\pi f_{\max}a^2\,\epsilon_N^2\log(1/\epsilon_N)
  \;\le\; C_{\mathrm{D}}\,\epsilon_N^2\log(1/\epsilon_N),
\end{equation}
where $C_{\mathrm{D}}:=\max\{C_*^2,\,12\pi^3 f_{\max}^3\}$.

\medskip
For $|\alpha\cap\beta|=1$, the shared index is the test index of both
triples (A), the test index of one triple and an anchor of the other (B), or
an anchor of both triples (C); Cases~A--C give the bound
$C_*^2\epsilon_N^2$. For $|\alpha\cap\beta|=2$, either both shared indices
are anchors of both triples (D1); or one shared index is an anchor of both
triples and the other is the test index of one triple and an anchor of the
other (D2); or one shared index is an anchor of both triples and the other
is the test index of both triples (D3). Since the test index is the largest
index of each triple, no further pattern occurs. Sub-cases D1 and D2 give
$C_*^2\epsilon_N^2\le C_{\mathrm{D}}\epsilon_N^2\log(1/\epsilon_N)$, and
sub-case D3 gives $C_{\mathrm{D}}\epsilon_N^2\log(1/\epsilon_N)$. This
proves Eq.~\eqref{eq:pairwise-overlap-bound}.
\end{proof}

\subsection{Verification of Assumption~\texorpdfstring{(A2$'$)}{(A2')}}

\begin{proposition}[Verification of (A2$'$) for $d=2$, $m=1$]
\label{prop:A2prime_2d}
Under the density bounds Eq.~\eqref{eq:density-bounds-main} and the sparse scaling
$\epsilon_N\asymp N^{-3}$ from Corollary~\ref{cor:sparse-scaling-main} (with
$d=2$, $m=1$), Assumption~(A2$'$) holds: there exists $C_{\mathrm{ov}}<\infty$
such that
\begin{equation}
  \sum_{\alpha\in\mathcal{I}_N}
  \sum_{\substack{\beta\in B_\alpha\\\beta\neq\alpha}}
  \mathbb{P}\!\bigl(E_\alpha^{(N)}\cap E_\beta^{(N)}\bigr)
  \;\le\; \frac{C_{\mathrm{ov}}}{N}
\end{equation}
for all sufficiently large $N$.
\end{proposition}

\begin{proof}
For fixed $\alpha\in\mathcal{I}_N$, at most $3N^2$ elements
$\beta\in\mathcal{I}_N$ satisfy $|\alpha\cap\beta|=1$, and at most $3N$
satisfy $|\alpha\cap\beta|=2$. Since $|\mathcal{I}_N|\le N^3$,
Proposition~\ref{prop:pairwise-overlap-2d} gives, for $\epsilon_N\le e^{-1}$,
\begin{equation}
  \sum_{\alpha}\sum_{\substack{\beta\in B_\alpha\\\beta\neq\alpha}}
  \mathbb{P}\!\bigl(E_\alpha^{(N)}\cap E_\beta^{(N)}\bigr)
  \;\le\; 3C_*^2\,N^5\epsilon_N^2
        + 3C_{\mathrm{D}}\,N^4\epsilon_N^2\log(1/\epsilon_N).
\end{equation}
Since $\epsilon_N\asymp N^{-3}$, the first term is $O(N^{-1})$ and the second
term is $O(N^{-2}\log N)$. Hence the double sum is at most $C_{\mathrm{ov}}/N$
for a suitable constant $C_{\mathrm{ov}}<\infty$ and all sufficiently large $N$.
\end{proof}

\begin{lemma}[Planar single-event asymptotic under uniform sampling]
\label{lem:pn-asymptotic-2d}
Assume $d=2$, $m=1$, and $X_1,\dots,X_N\overset{\mathrm{i.i.d.}}{\sim}
\mathrm{Unif}([0,1]^2)$. Let $\alpha=(i_0,i_1,i_2)$ be a fixed ordered triple
and $E_\alpha^{(N)}$ as in Eq.~\eqref{eq:anchored-event-main}. Then there exists
$c_{\mathrm{pl}}\in(0,\infty)$, independent of $N$, such that
\begin{equation}
  p_N = \mathbb{P}(E_\alpha^{(N)})
      = c_{\mathrm{pl}}\,\epsilon_N + O(\epsilon_N^2),
  \label{eq:pn-asymptotic-2d}
\end{equation}
where
\begin{equation}
  c_{\mathrm{pl}} := 2\,\mathbb{E}\!\left[\mathbf{1}_{G_\alpha}\,\ell_\alpha\right],
  \qquad
  \ell_\alpha := \mathcal{H}^1(L_\alpha\cap[0,1]^2).
  \label{eq:cpl-def}
\end{equation}
\end{lemma}

\begin{proof}
Write $Q:=[0,1]^2$ and condition on the anchor pair $(X_{i_0},X_{i_1})$.
Since $X_{i_2}$ is independent of the anchors and uniform on $Q$,
\begin{equation}
  p_N = \mathbb{E}\!\left[
    \mathbf{1}_{G_\alpha}\,
    \mathrm{Area}\!\bigl(T_{\epsilon_N}(L_\alpha)\cap Q\bigr)
  \right].
  \label{eq:pn-cond-area}
\end{equation}
For a line $L$ meeting $Q$, let $\ell(L):=\mathcal{H}^1(L\cap Q)$, let $n$
be a unit normal of $L$, and write $L+s:=\{x+sn:x\in L\}$. By Fubini's
theorem in coordinates along and across $L$,
\begin{equation}
  \mathrm{Area}\bigl(T_\epsilon(L)\cap Q\bigr)
  = \int_{-\epsilon}^{\epsilon}\ell(L+s)\,ds .
  \label{eq:strip-fubini}
\end{equation}
Now let $L$ pass through a point $p\in[\rho,1-\rho]^2$, as $L_\alpha$ does
on $G_\alpha$, and let $|s|\le\rho/2$. Parametrize $L+s$ as
$t\mapsto p+sn+tv$ with a unit direction vector $v$. The chord
$(L+s)\cap Q$ corresponds to an interval $[t_-(s),t_+(s)]\ni 0$ of length
at most $\sqrt2$. The endpoint $t_+(s)$ is the minimum, over the
coordinates $k$ with $v_k\neq 0$, of affine functions of $s$ with slopes
$-n_k/v_k$. If the minimum is attained at coordinate $k$, the $k$-th
coordinate of $p+sn$ lies at distance at least $\rho/2$ from the
corresponding face of $Q$, so that $|v_k|\,t_+(s)\ge\rho/2$; since
$t_+(s)\le\sqrt2$, this gives $|v_k|\ge\rho/(2\sqrt2)$. Hence $t_+$ is
Lipschitz on $[-\rho/2,\rho/2]$ with constant at most $2\sqrt2/\rho$, and
the same holds for $t_-$. Therefore
$|\ell(L+s)-\ell(L)|\le 4\sqrt2\,|s|/\rho$, and
Eq.~\eqref{eq:strip-fubini} gives, for $\epsilon\le\rho/2$,
\begin{equation}
  \bigl|\mathrm{Area}(T_\epsilon(L)\cap Q) - 2\epsilon\,\ell(L)\bigr|
  \;\le\; \frac{4\sqrt2}{\rho}\,\epsilon^2 .
  \label{eq:strip-asymptotic}
\end{equation}
The condition that $L$ passes through $[\rho,1-\rho]^2$ is essential: for
the line $\{y=0\}$, which contains an edge of $Q$, the left-hand side
equals $\epsilon$. Since $\epsilon_N\le\rho/2$ for all sufficiently large
$N$, applying Eq.~\eqref{eq:strip-asymptotic} with $L=L_\alpha$ on
$G_\alpha$ in Eq.~\eqref{eq:pn-cond-area},
\begin{equation}
  p_N = 2\epsilon_N\,\mathbb{E}\!\left[\mathbf{1}_{G_\alpha}\,\ell_\alpha\right]
        + O(\epsilon_N^2),
\end{equation}
which is Eq.~\eqref{eq:pn-asymptotic-2d}. Finiteness $c_{\mathrm{pl}}<\infty$
follows from $\ell_\alpha\le\sqrt{2}$. For the lower bound, on $G_\alpha$ the
anchor points lie in $[\rho,1-\rho]^2$ and satisfy $|X_{i_1}-X_{i_0}|\ge\eta$
(the $m=1$ simplex volume condition). The segment $[X_{i_0},X_{i_1}]$ is
contained in $L_\alpha\cap[0,1]^2$ since both endpoints lie in
$[\rho,1-\rho]^2\subset[0,1]^2$, so $\ell_\alpha\ge|X_{i_1}-X_{i_0}|\ge\eta$
on $G_\alpha$. Using $\mathbb{P}(G_\alpha)\ge g_0>0$,
\begin{equation}
  c_{\mathrm{pl}}
  = 2\,\mathbb{E}\!\bigl[\mathbf{1}_{G_\alpha}\,\ell_\alpha\bigr]
  \;\ge\; 2\eta\,\mathbb{P}(G_\alpha)
  \;\ge\; 2\eta g_0 > 0.
\end{equation}
\end{proof}

\section{Direct Poisson Limit for the Unordered Count in the Planar Minimal Case}
\label{SM:direct_poisson_unordered_2d}

In this section we prove the Poisson limit directly for the intrinsic
unordered count of $\epsilon_N$-collinear triples in the planar minimal case.
This argument does not pass through the ordered anchor-regular count $W_N$.

Let $Q:=[0,1]^2$, and let $X_1,\dots,X_N$ be i.i.d.\ random points,
uniformly distributed on $Q$.
For each unordered triple
\begin{equation}
S=\{i,j,k\}\in \binom{[N]}{3},
\end{equation}
define the indicator
\begin{equation}
I_S^{(N)}
:=
\mathbf{1}_{A_S^{(N)}},
\end{equation}
where $A_S^{(N)}$ is the intrinsic $\epsilon_N$-collinearity event:
there exists a line $L\subset\mathbb{R}^2$ such that
\begin{equation}
\max_{r\in S}\operatorname{dist}(X_r,L)\le \epsilon_N.
\end{equation}
The unordered count is
\begin{equation}
W
:=
\sum_{S\in\binom{[N]}{3}} I_S^{(N)}.
\end{equation}

We write
\begin{equation}
p(\epsilon)
:=
\mathbb{P}\!\left(A_{\{1,2,3\}}(\epsilon)\right),
\end{equation}
where $A_{\{1,2,3\}}(\epsilon)$ denotes the same event with tolerance
$\epsilon>0$.

\begin{lemma}[Longest-side characterization]
\label{lem:longest-side-characterization}
Let $x_1,x_2,x_3\in\mathbb{R}^2$ be three distinct non-collinear points,
and let $r_{ij}:=\|x_i-x_j\|$.
Let $r_{\mathrm{long}}:=\max\{r_{12},r_{13},r_{23}\}$, and let
$\{i,j\}$ be the unique pair for which $r_{ij}=r_{\mathrm{long}}$.
Then, for every $\epsilon>0$, the following are equivalent:
\begin{enumerate}
\item[(i)] There exists a line $L$ such that
\begin{equation}
\max_{\ell=1,2,3}\operatorname{dist}(x_\ell,L)\le \epsilon.
\end{equation}
\item[(ii)] If $k\in\{1,2,3\}\setminus\{i,j\}$ is the opposite vertex to the
longest side, then
\begin{equation}
\operatorname{dist}\!\bigl(x_k,\operatorname{aff}(x_i,x_j)\bigr)\le 2\epsilon.
\end{equation}
\end{enumerate}
\end{lemma}

\begin{proof}
Assume first that (ii) holds, and write
\begin{equation}
\delta
:=
\operatorname{dist}\!\bigl(x_k,\operatorname{aff}(x_i,x_j)\bigr)
\le 2\epsilon.
\end{equation}
Let $L_0:=\operatorname{aff}(x_i,x_j)$, and let $L$ be the line parallel to
$L_0$ obtained by shifting $L_0$ by distance $\delta/2$ toward $x_k$.
Then
\begin{equation}
\operatorname{dist}(x_i,L)=\operatorname{dist}(x_j,L)=\delta/2\le \epsilon,
\qquad
\operatorname{dist}(x_k,L)=\delta/2\le \epsilon,
\end{equation}
so (i) holds.

Conversely, assume (i). Then the three points lie in a strip of width
at most $2\epsilon$. The minimum strip width of a non-degenerate triangle
equals its smallest altitude. Since the altitude to a side of length $a$ is
$2A_{\triangle}/a$, where $A_{\triangle}$ is the area of the triangle, the smallest altitude
occurs at the longest side. Therefore the altitude to the unique longest side
is at most $2\epsilon$, which is exactly (ii).
\end{proof}

\begin{lemma}[Single-event asymptotics]
\label{lem:single-event-asymptotics-unordered}
Let
\begin{equation}
\mu_Q := \mathbb{E}\|X_1-X_2\|,
\end{equation}
where $X_1,X_2\overset{\mathrm{i.i.d.}}{\sim}\operatorname{Unif}(Q)$.
Then, as $\epsilon\downarrow 0$,
\begin{equation}
p(\epsilon)
=
12\mu_Q\,\epsilon + O(\epsilon^2).
\label{eq:p-eps-unordered-asymptotic}
\end{equation}
\end{lemma}

\begin{proof}
Because ties among the three side lengths occur with probability zero under the
absolutely continuous sampling law, the longest side is unique almost surely.
Let $B_{12}(\epsilon)$ be the event that:
\begin{enumerate}
\item[(a)] the side $\{1,2\}$ is the longest side of the triangle
$\{X_1,X_2,X_3\}$, and
\item[(b)] $\operatorname{dist}(X_3,\operatorname{aff}(X_1,X_2))\le 2\epsilon$.
\end{enumerate}
By Lemma~\ref{lem:longest-side-characterization}, the intrinsic event
$A_{\{1,2,3\}}(\epsilon)$ is the disjoint union of the three events
$B_{12}(\epsilon)$, $B_{13}(\epsilon)$, and $B_{23}(\epsilon)$.
By symmetry,
\begin{equation}
p(\epsilon)=3\,\mathbb{P}(B_{12}(\epsilon)).
\end{equation}

Fix $x,y\in Q$, write
\begin{equation}
r:=\|x-y\|,
\qquad
L_{xy}:=\operatorname{aff}(x,y),
\end{equation}
and define
\begin{equation}
A_\epsilon(x,y)
:=
\operatorname{Area}\!\left(
\left\{
z\in Q:
\|z-x\|\le r,\ \|z-y\|\le r,\ \operatorname{dist}(z,L_{xy})\le 2\epsilon
\right\}
\right).
\end{equation}
Then
\begin{equation}
\mathbb{P}(B_{12}(\epsilon)\mid X_1=x,X_2=y)=A_\epsilon(x,y),
\end{equation}
because the inequalities $\|z-x\|\le r$ and $\|z-y\|\le r$ are exactly the
condition that the side $\{x,y\}$ is at least as long as the other two sides.

We claim that
\begin{equation}
A_\epsilon(x,y)=4\epsilon\,\|x-y\| + O(\epsilon^2)
\label{eq:Aeps-pointwise}
\end{equation}
for almost every $(x,y)\in Q^2$, and that the $O(\epsilon^2)$ term is
uniformly integrable in $(x,y)$.

We split the proof into two parts.

\medskip
\noindent
\textbf{Part 1: Interior pairs.}
Let
\begin{equation}
Q_\epsilon:=[2\epsilon,1-2\epsilon]^2.
\end{equation}
If $x,y\in Q_\epsilon$, then by convexity the whole segment $[x,y]$ lies in
$Q_\epsilon$, so its distance from $\partial Q$ is at least $2\epsilon$.
Hence for such $(x,y)$ the square boundary does not affect the strip of width
$4\epsilon$ around the segment joining $x$ and $y$.

After a rigid motion, we may write
\begin{equation}
x=(0,0),\qquad y=(r,0),
\end{equation}
with $r=\|x-y\|$.
Then the admissible set is the intersection of the strip
$\{|u|\le 2\epsilon\}$ with the lens
\begin{equation}
D(x,r)\cap D(y,r),
\end{equation}
where $D(a,r)$ denotes the closed disk of radius $r$ centered at $a$.
If $r\le 4\epsilon$, then trivially
\begin{equation}
0\le A_\epsilon(x,y)\le \pi r^2\le 16\pi \epsilon^2,
\end{equation}
and also
\begin{equation}
4\epsilon r\le 16\epsilon^2,
\end{equation}
so
\begin{equation}
A_\epsilon(x,y)=4\epsilon r + O(\epsilon^2).
\end{equation}

Now suppose $r>4\epsilon$.
For every point $(t,u)$ with
\begin{equation}
2\epsilon\le t\le r-2\epsilon,
\qquad
|u|\le 2\epsilon,
\end{equation}
we have
\begin{equation}
t^2+u^2\le (r-2\epsilon)^2 + (2\epsilon)^2
= r^2-4r\epsilon+8\epsilon^2
\le r^2
\end{equation}
because $r\ge 2\epsilon$, and similarly
\begin{equation}
(r-t)^2+u^2\le r^2.
\end{equation}
Hence the rectangle
\begin{equation}
[2\epsilon,r-2\epsilon]\times[-2\epsilon,2\epsilon]
\end{equation}
is contained in the lens. Therefore
\begin{equation}
A_\epsilon(x,y)\ge 4\epsilon(r-4\epsilon).
\end{equation}
On the other hand, the lens is contained in the strip portion
\begin{equation}
[0,r]\times[-2\epsilon,2\epsilon],
\end{equation}
so
\begin{equation}
A_\epsilon(x,y)\le 4\epsilon r.
\end{equation}
Thus for all $x,y\in Q_\epsilon$,
\begin{equation}
A_\epsilon(x,y)=4\epsilon \|x-y\| + O(\epsilon^2),
\end{equation}
with a uniform constant.

\medskip
\noindent
\textbf{Part 2: Boundary pairs.}
If $(x,y)\notin Q_\epsilon^2$, then at least one of $x,y$ lies in the boundary
band of width $2\epsilon$, whose area is at most $8\epsilon$.
Hence
\begin{equation}
\operatorname{Area}(Q^2\setminus Q_\epsilon^2)=O(\epsilon).
\end{equation}
For every $(x,y)\in Q^2$ we also have the crude bound
\begin{equation}
A_\epsilon(x,y)\le 4\sqrt{2}\,\epsilon + 4\pi\epsilon^2 \le C\epsilon,
\end{equation}
since the relevant strip has width $4\epsilon$ and length at most
$\operatorname{diam}(Q)=\sqrt{2}$.
Therefore the total contribution of boundary pairs to the integral is
$O(\epsilon^2)$.

Combining the interior expansion with the boundary estimate gives
\begin{equation}
\mathbb{P}(B_{12}(\epsilon))
=
\iint_{Q^2} A_\epsilon(x,y)\,dx\,dy
=
4\epsilon \iint_{Q^2}\|x-y\|\,dx\,dy + O(\epsilon^2)
=
4\mu_Q\,\epsilon + O(\epsilon^2).
\end{equation}
Multiplying by $3$ yields
\begin{equation}
p(\epsilon)=12\mu_Q\,\epsilon + O(\epsilon^2),
\end{equation}
as claimed.
\end{proof}

\begin{lemma}[A fixed-point bound]
\label{lem:fixed-point-bound-unordered}
There exists a constant $C_1<\infty$ such that for every $x\in Q$ and every
$\epsilon\in(0,1]$,
\begin{equation}
q_1(x,\epsilon)
:=
\mathbb{P}\!\left(
\{x,X_1,X_2\}\ \text{is intrinsically $\epsilon$-collinear}
\right)
\le C_1\epsilon.
\end{equation}
\end{lemma}

\begin{proof}
If $\{x,X_1,X_2\}$ is intrinsically $\epsilon$-collinear, then by
Lemma~\ref{lem:longest-side-characterization} at least one of the following
three events occurs:
\begin{align*}
E_0&:=\left\{
\operatorname{dist}\!\bigl(x,\operatorname{aff}(X_1,X_2)\bigr)\le 2\epsilon
\right\},\\
E_1&:=\left\{
\operatorname{dist}\!\bigl(X_1,\operatorname{aff}(x,X_2)\bigr)\le 2\epsilon
\right\},\\
E_2&:=\left\{
\operatorname{dist}\!\bigl(X_2,\operatorname{aff}(x,X_1)\bigr)\le 2\epsilon
\right\}.
\end{align*}
Hence
\begin{equation}
q_1(x,\epsilon)\le \mathbb{P}(E_0)+\mathbb{P}(E_1)+\mathbb{P}(E_2).
\end{equation}

For $E_1$, condition on $X_2=z$. The line $\operatorname{aff}(x,z)$ is fixed,
and the set of points in $Q$ within distance $2\epsilon$ of that line has area
at most $C\epsilon$. Therefore
\begin{equation}
\mathbb{P}(E_1)\le C\epsilon,
\qquad
\mathbb{P}(E_2)\le C\epsilon.
\end{equation}

For $E_0$, condition on $X_1=y$, and write $r:=\|y-x\|$.
If $r\le 2\epsilon$, then
\begin{equation}
\mathbb{P}(r\le 2\epsilon)\le 4\pi\epsilon^2.
\end{equation}
If $r>2\epsilon$, then the condition
\begin{equation}
\operatorname{dist}\!\bigl(x,\operatorname{aff}(y,X_2)\bigr)\le 2\epsilon
\end{equation}
forces $X_2$ to lie in a double cone with apex $y$, axis $x-y$, and half-angle
$\arcsin(2\epsilon/r)$. Since $Q\subset B(y,\sqrt{2})$, the area of this double
cone inside $Q$ is at most
\begin{equation}
2\cdot \frac12 (\sqrt{2})^2 \cdot 2\arcsin(2\epsilon/r)
\le 2\pi\,\frac{2\epsilon}{r}
=
\frac{4\pi\epsilon}{r}.
\end{equation}
Integrating over $y\in Q$ gives
\begin{equation}
\mathbb{P}(E_0)
\le 4\pi\epsilon \int_Q \frac{1}{\|y-x\|}\,dy + O(\epsilon^2)
\le C\epsilon,
\end{equation}
because
\begin{equation}
\int_{Q}\frac{1}{\|y-x\|}\,dy
\le \int_{B(0,\sqrt{2})}\frac{1}{\|u\|}\,du
<\infty.
\end{equation}
Thus $\mathbb{P}(E_0)\le C\epsilon$, and therefore
\begin{equation}
q_1(x,\epsilon)\le C_1\epsilon.
\end{equation}
\end{proof}

\begin{lemma}[A fixed-pair bound]
\label{lem:fixed-pair-bound-unordered}
There exist constants $C_2,C_2'<\infty$ such that for every $x,y\in Q$ and every
$\epsilon\in(0,1]$,
\begin{equation}
q_2(x,y,\epsilon)
:=
\mathbb{P}\!\left(
\{x,y,X_1\}\ \text{is intrinsically $\epsilon$-collinear}
\right)
\end{equation}
satisfies
\begin{equation}
q_2(x,y,\epsilon)
\le
\mathbf{1}_{\{\|x-y\|\le 2\epsilon\}}
+
C_2\,\frac{\epsilon}{\|x-y\|}\,
\mathbf{1}_{\{\|x-y\|>2\epsilon\}}.
\label{eq:q2-bound}
\end{equation}
Consequently,
\begin{equation}
\mathbb{E}\!\left[q_2(X_1,X_2,\epsilon)^2\right]
\le
C_2'\,\epsilon^2\log(1/\epsilon)
\qquad
(\epsilon\downarrow 0).
\label{eq:q2-square-bound}
\end{equation}
\end{lemma}

\begin{proof}
Write $r:=\|x-y\|$.

If $r\le 2\epsilon$, then trivially $q_2(x,y,\epsilon)\le 1$.

Now assume $r>2\epsilon$.
If $\{x,y,X_1\}$ is intrinsically $\epsilon$-collinear, then by
Lemma~\ref{lem:longest-side-characterization} at least one of the following
events occurs:
\begin{align*}
F_0&:=\left\{
\operatorname{dist}\!\bigl(X_1,\operatorname{aff}(x,y)\bigr)\le 2\epsilon
\right\},\\
F_1&:=\left\{
\operatorname{dist}\!\bigl(y,\operatorname{aff}(x,X_1)\bigr)\le 2\epsilon
\right\},\\
F_2&:=\left\{
\operatorname{dist}\!\bigl(x,\operatorname{aff}(y,X_1)\bigr)\le 2\epsilon
\right\}.
\end{align*}
Hence
\begin{equation}
q_2(x,y,\epsilon)\le \mathbb{P}(F_0)+\mathbb{P}(F_1)+\mathbb{P}(F_2).
\end{equation}

For $F_0$, the admissible set of $X_1$ is the $2\epsilon$-tube around the
fixed line $\operatorname{aff}(x,y)$ inside $Q$, whose area is at most
$C\epsilon$.
Since $r\le \sqrt{2}$, this is bounded by $C\epsilon/r$.

For $F_1$, the condition
\begin{equation}
\operatorname{dist}\!\bigl(y,\operatorname{aff}(x,X_1)\bigr)\le 2\epsilon
\end{equation}
forces $X_1$ to lie in the same type of double cone with apex $x$, axis
$y-x$, and half-angle $\arcsin(2\epsilon/r)$.
As above, its area inside $Q$ is at most
\begin{equation}
C\frac{\epsilon}{r}.
\end{equation}
The same estimate holds for $F_2$.
Therefore, on $\{r>2\epsilon\}$,
\begin{equation}
q_2(x,y,\epsilon)\le C_2\,\frac{\epsilon}{r},
\end{equation}
which proves Eq.~\eqref{eq:q2-bound}.

To deduce Eq.~\eqref{eq:q2-square-bound}, write
\begin{equation}
R:=\|X_1-X_2\|.
\end{equation}
Then
\begin{equation}
\mathbb{E}[q_2(X_1,X_2,\epsilon)^2]
\le
\mathbb{P}(R\le 2\epsilon)
+
C\epsilon^2\,\mathbb{E}\!\left[\frac{1}{R^2}\mathbf{1}_{\{R>2\epsilon\}}\right].
\end{equation}
The first term is $O(\epsilon^2)$.
For the second term,
\begin{equation}
\mathbb{E}\!\left[\frac{1}{R^2}\mathbf{1}_{\{R>2\epsilon\}}\right]
=
\iint_{Q^2}\frac{\mathbf{1}_{\{\|x-y\|>2\epsilon\}}}{\|x-y\|^2}\,dx\,dy
\le
\int_{B(0,\sqrt{2})\setminus B(0,2\epsilon)}\frac{1}{\|u\|^2}\,du
\le
C\log(1/\epsilon).
\end{equation}
This proves Eq.~\eqref{eq:q2-square-bound}.
\end{proof}

\begin{theorem}[Poisson limit for the unordered count]
\label{thm:direct-poisson-unordered-planar}
Let $X_1,\dots,X_N$ be i.i.d.\ $\operatorname{Unif}([0,1]^2)$, let
$\epsilon_N\downarrow 0$, and assume
\begin{equation}
N^3\epsilon_N\to \tau\in(0,\infty).
\end{equation}
Let
\begin{equation}
W
=
\sum_{S\in\binom{[N]}{3}} I_S^{(N)}
\end{equation}
be the number of intrinsically $\epsilon_N$-collinear unordered triples.
Then
\begin{equation}
W \xrightarrow{d} \operatorname{Poisson}(\lambda),
\qquad
\lambda:=2\mu_Q\,\tau,
\end{equation}
where $\mu_Q=\mathbb{E}\|X_1-X_2\|$ for
$X_1,X_2\overset{\mathrm{i.i.d.}}{\sim}\operatorname{Unif}([0,1]^2)$.
Moreover, there exists $C<\infty$ such that, for all sufficiently large $N$,
\begin{equation}
d_{TV}\!\bigl(\mathcal{L}(W),\operatorname{Po}(\lambda_N)\bigr)\le\frac{C}{N},
\qquad
\lambda_N:=\mathbb{E}[W].
\end{equation}
\end{theorem}

\begin{proof}
Let
\begin{equation}
\Gamma:=\binom{[N]}{3},
\qquad
I_S:=I_S^{(N)},
\qquad
p_N:=\mathbb{E}[I_S]=p(\epsilon_N).
\end{equation}
By Lemma~\ref{lem:single-event-asymptotics-unordered},
\begin{equation}
p_N = 12\mu_Q\,\epsilon_N + O(\epsilon_N^2),
\end{equation}
and hence
\begin{equation}
\lambda_N
=
\binom{N}{3}p_N
=
\frac{N(N-1)(N-2)}{6}
\bigl(12\mu_Q\,\epsilon_N + O(\epsilon_N^2)\bigr).
\end{equation}
Since $N^3\epsilon_N\to\tau$ and $N^3\epsilon_N^2\to 0$, we obtain
\begin{equation}
\lambda_N\to 2\mu_Q\,\tau =: \lambda.
\end{equation}

We now apply the Arratia--Goldstein--Gordon Chen--Stein bound to
\begin{equation}
W=\sum_{S\in\Gamma} I_S
\end{equation}
with dependency neighborhood
\begin{equation}
B_S:=\{T\in\Gamma:\ T\cap S\neq \emptyset\}.
\end{equation}
If $T\cap S=\emptyset$, then $I_S$ and $I_T$ depend on disjoint sets of sample
points and are independent. Therefore the conditional term $b_3$ vanishes.

Thus
\begin{equation}
d_{TV}\!\bigl(\mathcal{L}(W),\operatorname{Po}(\lambda_N)\bigr)
\le
\min(1,\lambda_N^{-1})(b_1+b_2),
\end{equation}
where
\begin{align*}
b_1&:=\sum_{S\in\Gamma}\sum_{T\in B_S} p_N^2,\\
b_2&:=\sum_{S\in\Gamma}\sum_{\substack{T\in B_S\\T\neq S}}
\mathbb{E}[I_S I_T].
\end{align*}

\medskip
\noindent
\textbf{Step 1: bound on $b_1$.}
For each fixed $S\in\Gamma$, the number of $T\in\Gamma$ sharing at least one
index with $S$ is $O(N^2)$. Hence
\begin{equation}
b_1 \le C N^3 \cdot N^2 \cdot p_N^2.
\end{equation}
Since $p_N=O(\epsilon_N)$,
\begin{equation}
b_1 \le C N^5 \epsilon_N^2
=
C\,(N^3\epsilon_N)^2\,N^{-1}
\to 0.
\end{equation}

\medskip
\noindent
\textbf{Step 2: pairs sharing exactly one index.}
Write $b_2^{(1)}$ for the contribution of pairs $(S,T)$ with $|S\cap T|=1$.
For such a pair, by relabelling we may write
\begin{equation}
S=\{1,2,3\},
\qquad
T=\{1,4,5\}.
\end{equation}
Condition on $X_1=x$.
Then the events
\begin{equation}
\{\{x,X_2,X_3\}\ \text{is intrinsically $\epsilon_N$-collinear}\}
\end{equation}
and
\begin{equation}
\{\{x,X_4,X_5\}\ \text{is intrinsically $\epsilon_N$-collinear}\}
\end{equation}
are conditionally independent, because they involve disjoint sets of random
points beyond the shared point $x$.
Therefore, by Lemma~\ref{lem:fixed-point-bound-unordered},
\begin{equation}
\mathbb{E}[I_S I_T]
=
\mathbb{E}\!\left[q_1(X_1,\epsilon_N)^2\right]
\le
C\epsilon_N^2.
\end{equation}
The number of ordered pairs $(S,T)$ with $|S\cap T|=1$ is $O(N^5)$, so
\begin{equation}
b_2^{(1)}\le C N^5 \epsilon_N^2 \to 0.
\end{equation}

\medskip
\noindent
\textbf{Step 3: pairs sharing exactly two indices.}
Write $b_2^{(2)}$ for the contribution of pairs $(S,T)$ with $|S\cap T|=2$.
For such a pair, by relabelling we may write
\begin{equation}
S=\{1,2,3\},
\qquad
T=\{1,2,4\}.
\end{equation}
Condition on $(X_1,X_2)=(x,y)$.
Then the events
\begin{equation}
\{\{x,y,X_3\}\ \text{is intrinsically $\epsilon_N$-collinear}\}
\end{equation}
and
\begin{equation}
\{\{x,y,X_4\}\ \text{is intrinsically $\epsilon_N$-collinear}\}
\end{equation}
are conditionally independent, because $X_3$ and $X_4$ are independent given
$(x,y)$.
Hence, by Lemma~\ref{lem:fixed-pair-bound-unordered},
\begin{equation}
\mathbb{E}[I_S I_T]
=
\mathbb{E}\!\left[q_2(X_1,X_2,\epsilon_N)^2\right]
\le
C\epsilon_N^2\log(1/\epsilon_N).
\end{equation}
The number of ordered pairs $(S,T)$ with $|S\cap T|=2$ is $O(N^4)$, so
\begin{equation}
b_2^{(2)}
\le
C N^4 \epsilon_N^2\log(1/\epsilon_N).
\end{equation}
Under $N^3\epsilon_N\to\tau$, we have $\epsilon_N\asymp N^{-3}$, hence
\begin{equation}
N^4 \epsilon_N^2\log(1/\epsilon_N)
\asymp
N^{-2}\log N
\to 0.
\end{equation}
Combining the two overlap classes with Step~1, and using
$N^3\epsilon_N\to\tau$, we obtain $b_1=O(N^{-1})$, $b_2^{(1)}=O(N^{-1})$ and
$b_2^{(2)}=O(N^{-2}\log N)$. Since $\min(1,\lambda_N^{-1})\le 1$,
\begin{equation}
d_{TV}\!\bigl(\mathcal{L}(W),\operatorname{Po}(\lambda_N)\bigr)
\le b_1+b_2^{(1)}+b_2^{(2)}\le\frac{C}{N}
\end{equation}
for some $C<\infty$ and all sufficiently large $N$.

Finally, since $\lambda_N\to\lambda$, the Poisson laws
$\operatorname{Po}(\lambda_N)$ converge to $\operatorname{Po}(\lambda)$.
Hence
\begin{equation}
W\xrightarrow{d}\operatorname{Poisson}(\lambda).
\end{equation}
\end{proof}

\begin{remark}[Consequence for the role of $W_N$]
\label{rem:WN-no-longer-central}
Theorem~\ref{thm:direct-poisson-unordered-planar} proves the sparse-regime
Poisson law directly for the intrinsic unordered count $W$ in the planar
minimal case. Consequently, no transfer argument from the anchor-regular
ordered count $W_N$ is needed in this case.
\end{remark}

\section{Exact Evaluation of the Quantization Count}
\label{SM:Quantization_2D}

\subsection{Exact values and Monte Carlo cross-check}
\label{sec:sm-numerics}

By Eq.~\eqref{eq:quantized-expectation-identity},
$\mathbb{E}[W_{N,\mathrm{str}}^{(\Delta)}]=(N)_3T_M/M^6$ for all $N\ge 3$ and
$M\ge 2$. The expected count therefore depends on $N$ only through the factor
$(N)_3$ and is determined by the lattice quantity $T_M$. We evaluated $T_M$
exactly from Eq.~\eqref{eq:TM-exact}, computing $\varphi$ by a sieve. The
implementation was checked against direct enumeration of all ordered triples
of $G_M$ for $2\le M\le 8$, and against Eq.~\eqref{eq:TM-gcd-sum} for
$M\in\{16,64,256\}$. Table~\ref{tab:TM-exact} lists representative values.

\begin{table}[h!]
\centering
\caption{Exact values of the two-dimensional lattice count $T_M$ from
Eq.~\eqref{eq:TM-exact}. The third column equals
$\mathbb{E}[W_{N,\mathrm{str}}^{(\Delta)}]/((N)_3\Delta^2\log(1/\Delta))$
for every $N\ge 3$.}
\label{tab:TM-exact}
\begin{tabular}{rrcc}
\toprule
$M$ & $T_M$ & $T_M/(M^4\log M)$ & $T_M/M^4-(18/\pi^2)\log M$ \\
\midrule
16      & 231\,120            & 1.2720 & $-1.5300$ \\
32      & 5\,026\,464         & 1.3831 & $-1.5271$ \\
64      & 101\,595\,120       & 1.4560 & $-1.5294$ \\
128     & 1\,965\,576\,096    & 1.5091 & $-1.5267$ \\
256     & 36\,877\,716\,768   & 1.5484 & $-1.5269$ \\
$2^{10}$ & ---                & 1.6035 & $-1.5270$ \\
$2^{12}$ & ---                & 1.6402 & $-1.5269$ \\
$2^{16}$ & ---                & 1.6861 & $-1.5269$ \\
$2^{20}$ & ---                & 1.7136 & $-1.5269$ \\
\bottomrule
\end{tabular}
\end{table}

The normalized count approaches $18/\pi^2\approx 1.8238$ at the rate
$1/\log M$. A least-squares fit of $T_M/(M^4\log M)$ to $A+B/\log M$ over
$M\in\{2^{10},2^{11},2^{12},2^{14},2^{16},2^{18},2^{20}\}$ gives
$A=1.8238$ and $B=-1.5270$, in agreement with
Eq.~\eqref{eq:TM-asymptotic}. The second-order term
$T_M/M^4-(18/\pi^2)\log M$ lies within $3\times 10^{-3}$ of $-1.527$ for all
$100\le M\le 3000$. The gradual increase of the normalized count over
moderate grid sizes is therefore a second-order effect of known form.

\begin{figure}[h!]
\centering
\includegraphics[width=0.7\columnwidth]{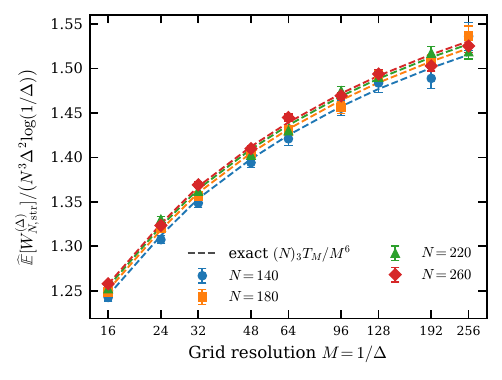}
\caption{Monte Carlo cross-check of the two-dimensional quantization count.
Markers show the Monte Carlo estimate
$\widehat{\mathbb{E}}[W_{N,\mathrm{str}}^{(\Delta)}]/(N^3\Delta^2\log(1/\Delta))$
from 300 independent repetitions per pair $(N,M)$; error bars show one Monte
Carlo standard error. Dashed lines show the exact values of the same
normalized quantity, $((N)_3/N^3)\,T_M/(M^4\log M)$, computed from
Eq.~\eqref{eq:TM-exact}, in the color of the corresponding $N$. The small
vertical offsets between the dashed lines reflect the factor $(N)_3/N^3$.}
\label{fig:quantization-mc}
\end{figure}

As an independent check of the sampling model and of the counting code, we
also estimated $\mathbb{E}[W_{N,\mathrm{str}}^{(\Delta)}]$ by Monte Carlo
simulation for $N=60,100,\dots,260$ (in steps of $40$) and for the nine grid
sizes $M$ marked in Figure~\ref{fig:quantization-main}(a), with 300 independent
repetitions per pair $(N,M)$ and fixed pseudo-random seed 123456.
Figure~\ref{fig:quantization-mc} compares the Monte Carlo means with the exact
values for $N\in\{140,180,220,260\}$. Over all 54 pairs $(N,M)$, the
standardized differences between the Monte Carlo means and the exact values
$(N)_3T_M/M^6$ have mean $-0.06$ and standard deviation $0.99$, and their sum
of squares is $52.2$ on $54$ degrees of freedom ($p=0.54$). The simulations
therefore agree with the exact values to within Monte Carlo error.

\paragraph{Counting algorithm.}
In each repetition, the $N$ sample points are mapped to their grid cells, and
the occupied cells are recorded together with their occupancies, that is, the
numbers of sample points in each cell. For every pair of distinct occupied
cells, the lattice line through them is stored under a canonical integer
representation $ax+by=e$ with $\gcd(a,b)=1$ and either $a>0$, or $a=0$ and
$b>0$; each line containing at least three occupied cells is thereby
identified exactly. For such a line with cell occupancies $n_1,\dots,n_L$, the
number of ordered triples of sample indices in pairwise distinct cells on the
line equals $s_1^3-3s_1s_2+2s_3$, where $s_r:=\sum_{j=1}^{L}n_j^r$. Since three
distinct collinear cells lie on exactly one line, summing over lines gives
$W_{N,\mathrm{str}}^{(\Delta)}$ without double counting. All quantities are
integers, so the collinearity test involves no rounding. The code implementation writes the
Monte Carlo mean and standard error of $W_{N,\mathrm{str}}^{(\Delta)}$ for each
pair $(N,M)$ to its output CSV file; the standardized differences and the
$\chi^2$ statistic quoted above follow from these values and the exact values
$(N)_3T_M/M^6$.

\paragraph{Software.}
The exact evaluation and the Monte Carlo cross-check are implemented in Python
with NumPy, and the figures are produced with Matplotlib. The scripts, together
with the random seed and all parameter values, are available in the repository
given in the Data Availability statement. The script for the exact evaluation
repeats the checks of Eq.~\eqref{eq:TM-exact} described above before producing
Figure~\ref{fig:quantization-main}. These simulations test the exact identity
for the two-dimensional quantized model; the scope of the numerical
validation is summarized in Section~\ref{sec:limitations}.

\section{Near-Spherical Degeneracies: Single-Event Scaling and
Structured-Mixture Comparison}
\label{SM:Near_Spherical}

\subsection{Setup and spherical anchor-regularity}

Fix integer $d\ge 2$ and set $k:=d+2$ (the minimal non-trivial near-spherical
case). Let $X_1,\dots,X_N$ be i.i.d.\ in $\Omega=[0,1]^d$ with density $f$
satisfying Eq.~\eqref{eq:density-bounds-main}. As in
Section~\ref{sec:chen-stein}, let $\mathcal{I}_N^{\mathrm{sph}}$ denote the set
of index-ordered $(d+2)$-tuples
\begin{equation}
  \alpha = (i_0,\dots,i_{d+1}), \qquad i_0<i_1<\dots<i_{d+1},
\end{equation}
so that $|\mathcal{I}_N^{\mathrm{sph}}|=\binom{N}{d+2}$ and each
$(d+2)$-subset of $\{1,\dots,N\}$ is counted once, with its largest index as
the test index. For $\alpha\in\mathcal{I}_N^{\mathrm{sph}}$,
the $d+1$ anchor points $X_{i_0},\dots,X_{i_d}$ generically determine a unique
$(d-1)$-sphere in $\mathbb{R}^d$; denote its center and radius by $c_\alpha$
and $r_\alpha$ respectively. Fix $\rho\in(0,\tfrac{1}{5})$,
$0<r_{\min}<r_{\max}<\rho/2$, and $\eta\in(0,\eta_0^{\mathrm{sph}})$, where
$\eta_0^{\mathrm{sph}}=\eta_0^{\mathrm{sph}}(d,r_{\max})>0$ denotes the
$d$-dimensional volume of a regular $d$-simplex inscribed in a sphere of
radius $r_{\max}$, and define the spherical anchor-regularity
event
\begin{equation}
  \begin{aligned}
  G_\alpha^{\mathrm{sph}} := {} 
  &\bigl\{V_d(X_{i_0},\dots,X_{i_d})\ge\eta\bigr\} 
   \cap \bigl\{X_{i_0},\dots,X_{i_d}\in[2\rho,1-2\rho]^d\bigr\} \\
  &\cap \bigl\{r_\alpha\in[r_{\min},r_{\max}]\bigr\}
   \cap \bigl\{c_\alpha\in[\rho,1-\rho]^d\bigr\}.
  \end{aligned}
  \label{eq:Galpha-sph}
\end{equation}

The conditions $r_{\max}<\rho/2$ and $c_\alpha\in[\rho,1-\rho]^d$ together
ensure that the spherical shell 
\[
\mathrm{Shell}(c_\alpha,r_\alpha,\delta_N):=\{x:|\|x-c_\alpha\|-r_\alpha|\le\delta_N\}
\] 
lies entirely inside $\Omega$
for all $\delta_N<r_{\min}/2$.
The set of anchor configurations satisfying all conditions in
Eq.~\eqref{eq:Galpha-sph} has strictly positive Lebesgue measure. Indeed,
since $\eta<\eta_0^{\mathrm{sph}}$, there exists $r\in(r_{\min},r_{\max})$
such that the regular $d$-simplex inscribed in the sphere of radius $r$
centered at $(\tfrac12,\dots,\tfrac12)$ has volume larger than $\eta$. Its
vertices lie in the interior of $[2\rho,1-2\rho]^d$, because $r<\rho/2$ and
$\rho<\tfrac15$, so all four conditions in Eq.~\eqref{eq:Galpha-sph} hold
strictly at this configuration. Since the simplex volume, circumcenter and
circumradius depend continuously on non-degenerate anchor configurations,
the four conditions persist on a neighborhood of it. Hence, under the
density lower bound in
Eq.~\eqref{eq:density-bounds-main}, there exists $g_0^{\mathrm{sph}}>0$, independent of
$N$ and $\alpha$, such that
\begin{equation}
  \mathbb{P}(G_\alpha^{\mathrm{sph}}) \;\ge\; g_0^{\mathrm{sph}}.
  \label{eq:Gsph-lower}
\end{equation}

Define the anchored near-spherical event
\begin{equation}
  E_\alpha^{(N),\mathrm{sph}}
  := G_\alpha^{\mathrm{sph}}
     \cap
     \bigl\{|\|X_{i_{d+1}}-c_\alpha\|-r_\alpha|\le\delta_N\bigr\},
  \label{eq:E-alpha-sph}
\end{equation}
and set $p_N^{\mathrm{sph}} := \mathbb{P}(E_\alpha^{(N),\mathrm{sph}})$.

\subsection{Spherical shell volume lemma}

\begin{lemma}[Spherical shell volume bounds]
\label{lem:spherical-shell-volume}
For fixed $c\in[\rho,1-\rho]^d$ and $r\in[r_{\min},r_{\max}]$ with
$r_{\max}<\rho/2$, let
$\mathrm{Shell}(c,r,\delta):=\{x\in\mathbb{R}^d:|\|x-c\|-r|\le\delta\}$.
Then for all $\delta\in(0,r_{\min}/2]$,
\begin{equation}
  \mathrm{Vol}\!\bigl(\mathrm{Shell}(c,r,\delta)\cap\Omega\bigr)
  = \omega_d\!\bigl[(r+\delta)^d-(r-\delta)^d\bigr]
  \;\le\; C_{\mathrm{sph}}\,\delta,
  \label{eq:sph-shell-upper}
\end{equation}
and
\begin{equation}
  \mathrm{Vol}\!\bigl(\mathrm{Shell}(c,r,\delta)\cap\Omega\bigr)
  \;\ge\; c_{\mathrm{sph}}\,\delta,
  \label{eq:sph-shell-lower}
\end{equation}
where
$C_{\mathrm{sph}} := 2d\,\omega_d\,(r_{\max}+1)^{d-1}$
and
$c_{\mathrm{sph}} := d\,\omega_d\,r_{\min}^{d-1}\,2^{2-d}$.
\end{lemma}

\begin{proof}
Since $r_{\max}<\rho/2$ and $c\in[\rho,1-\rho]^d$, the ball
$B(c,r_{\max}+\delta)\subset B(c,\rho)\subset\Omega$ for all
$\delta\le r_{\min}/2<\rho/2$, so no boundary clipping occurs and
$\mathrm{Vol}(\mathrm{Shell}(c,r,\delta)\cap\Omega)
=\omega_d[(r+\delta)^d-(r-\delta)^d]$.

By the mean-value theorem, $(r+\delta)^d-(r-\delta)^d = 2\delta\cdot d\xi^{d-1}$
for some $\xi\in(r-\delta,r+\delta)$. \textit{Upper bound:}
$\xi<r+\delta\le r_{\max}+1$, giving
$(r+\delta)^d-(r-\delta)^d\le 2d(r_{\max}+1)^{d-1}\delta$, which is
Eq.~\eqref{eq:sph-shell-upper}. \textit{Lower bound:} $\xi>r-\delta\ge r_{\min}/2$
(since $\delta\le r_{\min}/2$), giving
$(r+\delta)^d-(r-\delta)^d\ge 2d(r_{\min}/2)^{d-1}\delta
= d\,r_{\min}^{d-1}\,2^{2-d}\,\delta$,
which is Eq.~\eqref{eq:sph-shell-lower}.
\end{proof}

\subsection{Single-event scaling for minimal near-sphericity}

\begin{proposition}[Single-event scaling for near-sphericity]
\label{prop:spherical-single-event}
Under the density bounds Eq.~\eqref{eq:density-bounds-main} and the anchor-regularity
conditions of Eq.~\eqref{eq:Galpha-sph}, there exist constants
$0<c_1^{\mathrm{sph}}\le c_2^{\mathrm{sph}}<\infty$ depending only on $d$,
$f_{\min}$, $f_{\max}$, $\eta$, $\rho$, $r_{\min}$, $r_{\max}$, such that for
all sufficiently large $N$,
\begin{equation}
  c_1^{\mathrm{sph}}\,\delta_N
  \;\le\; p_N^{\mathrm{sph}}
  \;\le\; c_2^{\mathrm{sph}}\,\delta_N.
  \label{eq:sph-single-event}
\end{equation}
In particular, the sparse nontrivial regime
$\lambda_N^{\mathrm{sph}}:=|\mathcal{I}_N^{\mathrm{sph}}|p_N^{\mathrm{sph}}
\asymp 1$ requires $\delta_N\asymp N^{-(d+2)}$.
\end{proposition}

\begin{proof}
Condition on the anchor points $X_{i_0},\dots,X_{i_d}$. On
$G_\alpha^{\mathrm{sph}}$, these determine the circumsphere with center
$c_\alpha$ and radius $r_\alpha$, both satisfying the bounds in
Eq.~\eqref{eq:Galpha-sph}. By independence of $X_{i_{d+1}}$ from the anchors,
\begin{equation}
  \mathbb{P}\!\bigl(E_\alpha^{(N),\mathrm{sph}}\mid X_{i_0},\dots,X_{i_d}\bigr)
  = \mathbf{1}_{G_\alpha^{\mathrm{sph}}}
    \int_{\mathrm{Shell}(c_\alpha,r_\alpha,\delta_N)\cap\Omega} f(x)\,dx.
\end{equation}
Using Eq.~\eqref{eq:density-bounds-main} and Lemma~\ref{lem:spherical-shell-volume},
\begin{align}
  f_{\min}\,c_{\mathrm{sph}}\,\delta_N
  &\;\le\;
  \int_{\mathrm{Shell}(c_\alpha,r_\alpha,\delta_N)\cap\Omega} f(x)\,dx
  \;\le\;
  f_{\max}\,C_{\mathrm{sph}}\,\delta_N.
\end{align}
Taking expectations and using Eq.~\eqref{eq:Gsph-lower},
\begin{equation}
  g_0^{\mathrm{sph}}\,f_{\min}\,c_{\mathrm{sph}}\,\delta_N
  \;\le\; p_N^{\mathrm{sph}}
  \;\le\; f_{\max}\,C_{\mathrm{sph}}\,\delta_N,
\end{equation}
which is Eq.~\eqref{eq:sph-single-event} with
$c_1^{\mathrm{sph}}:=g_0^{\mathrm{sph}}f_{\min}c_{\mathrm{sph}}$ and
$c_2^{\mathrm{sph}}:=f_{\max}C_{\mathrm{sph}}$.
For the sparse regime: $|\mathcal{I}_N^{\mathrm{sph}}|=\binom{N}{d+2}\asymp N^{d+2}$,
so $\lambda_N^{\mathrm{sph}}\asymp N^{d+2}\delta_N\asymp 1$ iff
$\delta_N\asymp N^{-(d+2)}$.
\end{proof}

\subsection{Spherical structured-mixture comparison theorem}

\begin{theorem}[Spherical structured-mixture comparison]
\label{thm:spherical-comparison}
Fix a sphere $\mathbb{S}:=\mathbb{S}^{d-1}(c_0,r_0)$ with
$c_0\in[2\rho,1-2\rho]^d$ and $r_0\in[r_{\min},r_{\max}]$. Let
$Y_1,\dots,Y_N$ be i.i.d.\ with law $\varrho\,\nu+(1-\varrho)\,\mu$, where
$\nu$ is supported on $\mathbb{S}\cap\Omega$, $\mu$ is an arbitrary probability
measure on $\Omega$, and $\varrho\in(0,1]$. Assume there exist Borel sets
$B_0,\dots,B_d\subset\mathbb{S}\cap[2\rho,1-2\rho]^d$ with $\nu(B_j)>0$ for each $j$,
such that for every choice $u_j\in B_j$,
\begin{equation}
  V_d(u_0,\dots,u_d)\ge\eta.
  \label{eq:sph-anchor-sep}
\end{equation}
Let $X_1,\dots,X_N$ be i.i.d.\ with density $f$ satisfying
Eq.~\eqref{eq:density-bounds-main}, and let
$W_N^{\mathrm{sph}}(Z):=\sum_\alpha\mathbf{1}_{E_\alpha^{(N),\mathrm{sph}}(Z)}$.
Then there exist $C_{\mathrm{rand}}^{\mathrm{sph}}<\infty$ and
$c_{\mathrm{str}}^{\mathrm{sph}}>0$ such that for all sufficiently large $N$ and all
$\alpha\in\mathcal{I}_N^{\mathrm{sph}}$,
\begin{align}
  \mathbb{P}\!\bigl(E_\alpha^{(N),\mathrm{sph}}(X)\bigr)
    &\;\le\; C_{\mathrm{rand}}^{\mathrm{sph}}\,\delta_N,
    \label{eq:sph-rand-upper}\\
  \mathbb{P}\!\bigl(E_\alpha^{(N),\mathrm{sph}}(Y)\bigr)
    &\;\ge\; c_{\mathrm{str}}^{\mathrm{sph}}.
    \label{eq:sph-str-lower}
\end{align}
Consequently,
\begin{equation}
  \frac{\mathbb{E}[W_N^{\mathrm{sph}}(Y)]}
       {\mathbb{E}[W_N^{\mathrm{sph}}(X)]}
  \;\ge\;
  \frac{c_{\mathrm{str}}^{\mathrm{sph}}}
       {C_{\mathrm{rand}}^{\mathrm{sph}}\,\delta_N}
  \;\to\; \infty
  \qquad\text{as }\delta_N\to 0.
  \label{eq:sph-ratio}
\end{equation}
\end{theorem}

\begin{proof}
\textbf{Step 1: Random upper bound.}
Bound Eq.~\eqref{eq:sph-rand-upper} follows from
Proposition~\ref{prop:spherical-single-event} with
$C_{\mathrm{rand}}^{\mathrm{sph}}:=c_2^{\mathrm{sph}}$.

\textbf{Step 2: Structured lower bound.}
Define
\begin{equation}
  F_\alpha :=
  \{Y_{i_j}\in B_j\text{ via }\varrho\nu\text{-component},\;j=0,\dots,d\}
  \cap
  \{Y_{i_{d+1}}\in\mathbb{S}\cap\Omega\text{ via }\varrho\nu\text{-component}\}.
\end{equation}
By i.i.d.\ sampling,
$\mathbb{P}(F_\alpha)=\varrho^{d+2}\prod_{j=0}^d\nu(B_j)
=:c_{\mathrm{str}}^{\mathrm{sph}}>0$.
On $F_\alpha$, the anchor points lie in $\mathbb{S}\cap[2\rho,1-2\rho]^d$ and
satisfy $V_d(Y_{i_0},\dots,Y_{i_d})\ge\eta$ by Eq.~\eqref{eq:sph-anchor-sep},
so their circumsphere is exactly $\mathbb{S}$ (a non-degenerate $d$-simplex
inscribed in a sphere determines it uniquely in $\mathbb{R}^d$). Hence
$r_\alpha=r_0\in[r_{\min},r_{\max}]$ and
$c_\alpha=c_0\in[2\rho,1-2\rho]^d\subset[\rho,1-\rho]^d$, so all four
conditions in Eq.~\eqref{eq:Galpha-sph} hold. Moreover,
$Y_{i_{d+1}}\in\mathbb{S}$, so $|\|Y_{i_{d+1}}-c_0\|-r_0|=0\le\delta_N$.
Therefore $F_\alpha\subset E_\alpha^{(N),\mathrm{sph}}(Y)$, giving
Eq.~\eqref{eq:sph-str-lower}.

\textbf{Step 3: Comparison.}
Since all index-ordered $(d+2)$-tuples are exchangeable under each i.i.d.\ model,
\begin{equation}
  \frac{\mathbb{E}[W_N^{\mathrm{sph}}(Y)]}
       {\mathbb{E}[W_N^{\mathrm{sph}}(X)]}
  =
  \frac{\mathbb{P}(E_\alpha^{(N),\mathrm{sph}}(Y))}
       {\mathbb{P}(E_\alpha^{(N),\mathrm{sph}}(X))}
  \;\ge\;
  \frac{c_{\mathrm{str}}^{\mathrm{sph}}}
       {C_{\mathrm{rand}}^{\mathrm{sph}}\,\delta_N}
  \;\to\;\infty,
\end{equation}
proving Eq.~\eqref{eq:sph-ratio}.
\end{proof}

\begin{remark}[Scope of the near-spherical results]
\label{rem:sph-scope}
Proposition~\ref{prop:spherical-single-event} and
Theorem~\ref{thm:spherical-comparison} establish for near-spherical
degeneracies the same two rigorous elements proved for affine degeneracies in
Secs.~\ref{sec:chen-stein} and~\ref{sec:comparison-main}:
a two-sided single-event probability scaling and a structured-mixture dominance
theorem. The Poisson limit theorem for the near-spherical count is not
established here. The missing ingredient is the analogue of the aggregate
overlap verification of Sec.~\ref{SM:A2prime_verification_2d}: one would need
to bound $\mathbb{P}(\mathrm{dist}(x,\mathrm{circumsphere}(X_1,\dots,X_d))
\le\delta)$ for a fixed $x$ and $d$ random anchor points, a nonlinear
conditioning problem not addressed in this paper.
\end{remark}

\section*{Funding}
This research received no external funding.

\section*{Conflicts of Interest}
The author declares no conflicts of interest.

\section*{Data Availability}
The airborne LiDAR point cloud of Section~\ref{sec:real-example} is the file
\texttt{autzen-classified.laz} of the PDAL data repository~\cite{PDALdata},
available under the CC~BY~4.0 licence. Code for the exact lattice counts, the Monte Carlo
cross-check and the real-data analyses, together with the evaluation criteria
and the complete results, is publicly available at
\url{https://github.com/nmbuhtig/2401_13oct26.git} with no access restrictions.

\printbibliography[heading=bibintoc]

\end{document}